\documentclass[11pt]{amsart}

\usepackage{amsthm, amsfonts, amssymb,pinlabel,graphicx}
\usepackage[usenames,dvipsnames]{xcolor}
\usepackage{pinlabel}
\usepackage{bbm}
\usepackage{tikz-cd}
\usepackage{tikz}
\usepackage[pdftex,%
  final,%
  colorlinks=true,%
  linkcolor=NavyBlue,%
  citecolor=NavyBlue,%
  filecolor=NavyBlue,%
  menucolor=NavyBlue,%
  urlcolor=NavyBlue,%
  bookmarks=true,%
  bookmarksdepth=3,%
  bookmarksnumbered=true,%
  bookmarksopen=true,%
  bookmarksopenlevel=2,%
]{hyperref}
\usepackage{enumitem}
\usepackage{soul} %for strikethrough command \st{}

\numberwithin{equation}{section}
\graphicspath{{Figures/}}

\theoremstyle{plain}
\newtheorem{thm}{Theorem}[section]
\newtheorem{cor}[thm]{Corollary}
\newtheorem{lem}[thm]{Lemma}

\newtheorem{prop}[thm]{Proposition}

\theoremstyle{definition}
\newtheorem{defn}[thm]{Definition}
\newtheorem{assump}{Assumption}

\theoremstyle{remark}
\newtheorem{rem}[thm]{Remark}
\newtheorem{ex}[thm]{Example}

\newcommand{\cc}{\ensuremath{\mathbb{C}}}
\newcommand{\rr}{\ensuremath{\mathbb{R}}}
\newcommand{\zz}{\ensuremath{\mathbb{Z}}}

\newcommand{\pp}{\ensuremath{\mathbb{P}}}
\newcommand{\nn}{\ensuremath{\mathbb{N}}}
\newcommand{\ff}{\ensuremath{\mathbb{F}}}
\newcommand{\dd}{\ensuremath{\mathbb{D}}}
\newcommand{\bbid}{\ensuremath{\mathbbm{1}}}
\newcommand{\ii}{\ensuremath{\mathrm{i}}}

\newcommand{\cB}{\ensuremath{\mathcal{B}}}

\newcommand{\cH}{\ensuremath{\mathcal{H}}}

\newcommand{\dfn}[1]{{\textbf {#1}}}        % Definition

\DeclareMathOperator{\im}{im}

\DeclareMathOperator{\sgn}{sgn}
\DeclareMathOperator{\coker}{coker}
\DeclareMathOperator{\lk}{lk}
\DeclareMathOperator{\osc}{osc}
\DeclareMathOperator{\ule}{ul}
\DeclareMathOperator{\Ham}{Ham}
\DeclareMathOperator{\ind}{Ind}
\DeclareMathOperator{\supp}{supp}
\DeclareMathOperator{\cone}{Cone}

\newcommand{\isxn}{\ensuremath{\mathcal{I}}}
\newcommand{\isxni}{\ensuremath{\isxn^\circ}}
\newcommand{\isxnb}{\ensuremath{\isxn^\partial}}
\newcommand{\isxns}{\ensuremath{\isxn^s}}
\newcommand{\isxnu}{\ensuremath{\isxn^u}}

\newcommand{\grs}[1]{\ensuremath{|#1|_\Sigma}}
\newcommand{\grn}[1]{\ensuremath{|#1|_\nu}}

\newcommand{\pspace}{\ensuremath{\Omega}} % Path space
\newcommand{\pipath}{\ensuremath{\Pi}} % homotopy group of path space
\newcommand{\rng}{R} % group ring of pi_1(path space)

\newcommand{\tbcc}{\ensuremath{\overline{\underline{\cc}}}} % Cut-off complex numbers

\newcommand{\df}{\ensuremath{\partial}}     % Differential
\newcommand{\bdf}{\ensuremath{\bar{\df}}}   % Boundary diff'l
\newcommand{\udf}{\ensuremath{\hat{\df}}}   % unstable diff'l
\newcommand{\sdf}{\ensuremath{\check{\df}}} % stable diff'l
\newcommand{\bC}{\ensuremath{\bar{C}}}
\newcommand{\uC}{\ensuremath{\hat{C}}}
\newcommand{\sC}{\ensuremath{\check{C}}}

\newcommand{\bdy}{\ensuremath{b}} % Pre-boundary maps
\newcommand{\Bdy}{\ensuremath{B}}

\newcommand{\delbar}{\ensuremath{\overline{\df}}}
\newcommand{\dbar}{\ensuremath{\bar{\partial}}}

\newcommand{\bcode}{\ensuremath{\mathcal{B}}}

\newcommand{\ms}{\ensuremath{\mathcal{M}}}  % Moduli space of unparametrized strips
\newcommand{\bms}{\ensuremath{\ms^+}} % moduli space of broken unparam'd strips
\newcommand{\pms}{\ensuremath{\widetilde{\ms}}}%moduli space of parametrized strips
\newcommand{\pbms}{\ensuremath{\pms^+}} % moduli space of param'd broken strips
\newcommand{\msb}{\ensuremath{\ms_\partial}}

\newcommand{\msl}{\ensuremath{\ms_{\text{lune}}}}  % Lune Moduli space in surface \Sigma

\newcommand{\gnbhd}{\ensuremath{\mathcal{G}}}%G-nbhd in moduli space
\newcommand{\dgnbhd}{\ensuremath{\mathcal{G}_\epsilon^\star}}%deleted G-nbhd in moduli space

\newcommand{\action}{\ensuremath{\mathfrak{a}}}    % Action

\newcommand{\acs}{\ensuremath{\mathcal{J}}}
\newcommand{\pacs}{\ensuremath{\mathcal{PJ}}}
\newcommand{\pacsstd}{\ensuremath{\pacs_{\text{std}}}}
\newcommand{\pacsstdreg}{\ensuremath{\pacsstd^{\text{reg}}}}

\newcommand{\banach}{\ensuremath{\mathcal{B}}}
\newcommand{\bundle}{\ensuremath{\mathcal{E}}}

\newcommand{\br}{\ensuremath{\mathbf{R}}}
\newcommand{\bpsi}{\ensuremath{\boldsymbol{\psi}}}
\newcommand{\os}{\ensuremath{\mathfrak{s}}} %obstruction section
\newcommand{\ob}{\ensuremath{\mathcal{O}}}  %obstruction bundle
\newcommand{\forget}{\ensuremath{f}}%forgetful map from preglued curve to gluing parameters
\newcommand{\scn}{\ensuremath{\delta}}%obstruction section composed with forgetful map ++
\newcommand{\pt}{\ensuremath{\mathbb{P}}}%parallel transport

\begin{document}

\title[Lagrangian Tangles]{Lagrangian Tangles: Floer Theory, Persistence, and Quantitative Invariants} 

\begin{abstract}
Lagrangian cobordism links are cobordisms between smooth manifolds that generalize both the classical Arnol’d theory of Lagrangian cobordism and the theory of Lagrangian cobordisms between Legendrian links. In this paper, we explore the symplectic geometry of Lagrangian cobordism links in the product of a symplectic manifold with the complex plane. The main tool is a novel Floer theory, which is inspired by Morse theory for manifolds with gradient field tangent to the boundary, for a related object called a Lagrangian tangle. This tool yields quantitative obstructions to the existence of Lagrangian cobordism links and to the ``unlinking energy'' of Lagrangian tangles.
\end{abstract}

\date{\today}

\author[I. Datta]{Ipsita Datta} 
\address{ETH Z\"urich} \email{ipsita.datta@math.ethz.ch} 

\author[J.M. Sabloff]{Joshua M. Sabloff} \address{Haverford College} \email{jsabloff@haverford.edu}

\maketitle
\setcounter{tocdepth}{2}
\tableofcontents

% *******************
\section{Introduction}
\label{sec:intro}

% **********
\subsection{Motivation}
\label{ssec:motivation}

The purpose of this paper is twofold. First, we examine the geometry of links of Lagrangian cobordisms.  The cobordisms we consider are different from (and, in a sense, more general than) the more commonly studied Lagrangian cobordisms between Lagrangians first defined by Arnol'd \cite{arnold:cobordism-1, arnold:cobordism-2} and from Lagrangian cobordisms between Legendrians \cite{chantraine, ehk:leg-knot-lagr-cob,egh}.  While the more commonly studied types of cobordisms define relations between lower-dimensional Lagrangians or Legendrians, the cobordisms studied in this paper are better adapted to examining slices of existing Lagrangians.

The second purpose of the paper is to introduce a novel Lagrangian intersection Floer theory for Lagrangian tangles, which are objects closely related to links of Lagrangian cobordisms. This Floer theory is inspired by Morse theory for manifolds where the gradient flow is tangent to the boundary. Said another way, standard formulations of Lagrangian intersection Floer theory arise from Morse theory for the action functional on the space of paths from one Lagrangian to another; the theory presented in this paper allows the path space to have boundary.  This new Floer theory requires new results in compactness (carried out in \cite{ipsita:thesis}), gluing, and algebraic structure (both carried out in this paper).

% **********
\subsection{Lagrangian Cobordism Links}
\label{ssec:geom-results}

The Lagrangians under consideration lie in the manifold $\Sigma \times (\rr \times \ii[y_-, y_+]) \subset \Sigma \times \cc$, which we denote by $\Sigma \times \tbcc$, or $\Sigma \times \tbcc_{[y_-,y_+]}$ when necessary.  We assume that $(\Sigma, \omega_\Sigma)$ is a symplectic manifold, and we endow  $\Sigma \times \tbcc$ with the symplectic form $\omega = \omega_\Sigma \oplus dx \wedge dy$. For most of the examples in this paper, $\Sigma$ will be a surface. 

\begin{defn} \label{defn:cobordism}
    Let $L^\pm$ be submanifolds of $\Sigma \times \rr$.  A \dfn{Lagrangian cobordism} $L$ with boundary $L^- \sqcup L^+$ is a compact, connected, properly embedded Lagrangian submanifold of $\Sigma \times \tbcc$ that intersects $\Sigma \times \partial \tbcc$ transversely, with $L \cap (\Sigma \times \partial \tbcc) = L^\pm$.
\end{defn}

\begin{figure}
\labellist
\small\hair 2pt
 \pinlabel {$A^-$} [ ] at 49 18
 \pinlabel {$A^-$} [ ] at 77 18
 \pinlabel {$A^+$} [ ] at 35 67
 \pinlabel {$A^+$} [ ] at 92 67
 \pinlabel {$y_-$} [ ] at 180 9
 \pinlabel {$y_+$} [ ] at 180 81
 \pinlabel {$L$} [c] at 63 43
 \pinlabel {$\pi_{\tbcc}(L)$} at 220 27
\endlabellist

\begin{center}
\includegraphics{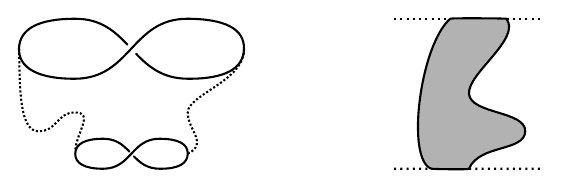}
\end{center}

\caption{A schematic figure of a Lagrangian cobordism $L \subset \Sigma \times \tbcc$ (left).  The top and bottom of the cobordism are shown projected to $\Sigma$, with crossings indicating the $x$ direction, while moving from bottom to top shows the $y$ direction.  The projection to $\tbcc$ is shown on the right.}
\label{fig:cartoon-cob}
\end{figure}

See Figure~\ref{fig:cartoon-cob} for a schematic picture of a Lagrangian cobordism.  

Such cobordisms have previously been considered by Lin \cite{lin:lagr-cap} and Guadagni \cite{guadagni_2026}, who developed combinatorial constructions for $\Sigma = \rr^2$, by the second author and Traynor \cite{josh-lisa:cap}, who used generating family homology to investigate the geometry of Lagrangian cobordisms for $\Sigma = \rr^{2n}$ (see also \cite{arnold-paper}), and by the first author \cite{ipsita:thesis}, who investigated similar questions for $\Sigma = \rr^2$ using hands-on methods with $J$-holomorphic curves. 

Questions about the geometry of Lagrangian cobordisms tend to fit into the following schema:
\begin{enumerate}
\item \label{q1} What does the existence of a Lagrangian cobordism $L$ imply about measurements at the ends?
\item \label{q2} How do measurements at the ends restrict the geometry of $L$?
\end{enumerate}

For example, the following result was proven in both \cite{ipsita:thesis} and \cite{josh-lisa:cap}: suppose both $L^-$ and $L^+$ are figure 8 curves in $\rr^3$ whose central crossing is depicted in Figure~\ref{fig:cartoon-cob}(a) and where the area of the lobe enclosed on either side of the crossing is $A^\pm$.  If there exists a Lagrangian cobordism from $L^-$ to $L^+$, then $A^-<A^+$.  If the crossing were switched, then $A^+ < A^-$.  Note that such cobordisms exist as slices of the Whitney immersion above and below the level of the self-intersection point.  Related geometric results for Arnold-type cobordisms appear in \cite{bc:cobordism-1, bcs:shadows, cs:cobordism-metric}, among others, while geometric results about Lagrangian cobordisms between Legendrians appear in \cite{drs:capacity, drs:persistence1, drs:persistence2, josh-lisa:cob-length, josh-lisa:rel-gr-width}, again among others.

In this paper, we investigate pairs of Lagrangians $(L_0,L_1)$ in $\Sigma \times \tbcc$ that intersect transversely in their interiors;  our examples do not intersect at all.  We assume that $L_0$ and $L_1$ satisfy some technical assumptions (orientability, weak exactness, and triviality of $\omega$ on the fundamental group of the path space) that prevent bubbling of $J$-holomorphic curves and let us define a relative action; see Assumption~\ref{as:technical} in Section~\ref{ssec:cobordism-tangle} for details. We call such pairs \dfn{Lagrangian cobordism links}. 

To address questions of type~\eqref{q1}, we investigate the following example, as well as others introduced in Section~\ref{ssec:cobordism-tangle}.  See the end of Section~\ref{ssec:floer-intro}, below, for a discussion of questions of type~\eqref{q2}.

\begin{figure}
\labellist
\small\hair 2pt
 \pinlabel {$\Sigma_-$} [ ] at 163 46
 \pinlabel {$\Sigma_+$} [ ] at 163 134
 \pinlabel {$A^-$} [ ] at 82 46
 \pinlabel {$A^+$} [ ] at 82 134
 \pinlabel {$L_1^-$} [ ] at 56 20
 \pinlabel {$L_0^-$} [ ] at 107 20
 \pinlabel {$L_1^+$} [ ] at 56 109
 \pinlabel {$L_0^+$} [ ] at 107 109
 \pinlabel {$p_a^+$} [ ] at 82 160
 \pinlabel {$p_b^+$} [ ] at 82 110
 \pinlabel {$p_a^-$} [] at 82 67
 \pinlabel {$p_b^-$} [] at 82 25
\endlabellist
    \centering
    \includegraphics{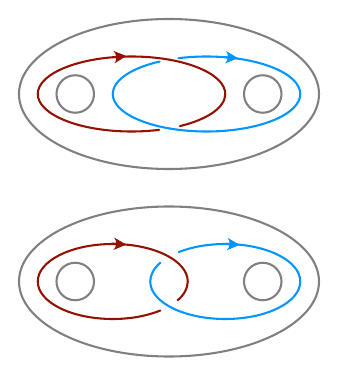}
    \caption{The positive and negative slices of a Lagrangian cobordism link $(L_0,L_1)$ in $\Sigma \times \tbcc$ for $\Sigma$ a pair of pants.  The  central area expands from bottom to top, i.e.\ $A^-<A^+$.}
    \label{fig:basic-ex}
\end{figure}

\begin{ex} \label{ex:basic}
    We will prove that for any disjoint Lagrangian cobordism link of cylinders with the boundary given in Figure~\ref{fig:basic-ex}, the area bounded by the ends of the tangle expands from bottom to top, i.e. that $A^+>A^-$. That a cobordism link with this boundary exists follows from using the combinatorial $R_0$ move in Section 2.5 of \cite{ipsita:thesis}, which is a translation to our conventions of Lin's work \cite{lin:lagr-cap}.

    If we reverse the crossings at both top and bottom, the area will shrink from bottom to top.
\end{ex}

\begin{rem}
    Thinking of $\Sigma \times \tbcc$ as a trivial symplectic fibration over the complex surface with boundary $\tbcc$, we can generalize, without change, the theory in this paper to properly embedded compact Lagrangians in trivial symplectic fibrations over any complex surface with boundary.  We stick with the cobordism language due to its resemblance to prior work, though we note the potential to generalize the theory contained herein to Lagrangians in Lefschetz fibrations over the disk.
\end{rem}

% **********
\subsection{Floer Homology with Boundary}
\label{ssec:floer-intro}

\begin{figure}
\begin{center}
\includegraphics[width=\textwidth]{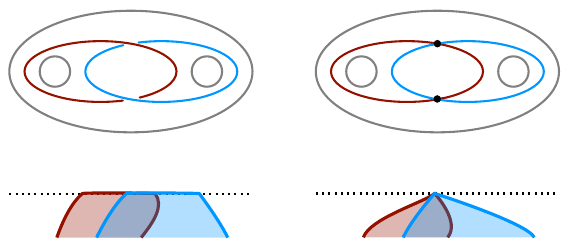}
\end{center}
\caption{A comparison between a Lagrangian cobordism link (left) and a Lagrangian tangle (right) near the top boundary.}
\label{fig:tangle-defn}
\end{figure}

The Floer theory introduced in this paper involves objects closely related to Lagrangian cobordism links.  A \dfn{Lagrangian tangle} is a pair of transversely intersecting Lagrangian cobordisms $(L_0,L_1)$ whose boundaries lie in $\Sigma \times \{0+\ii y_\pm\}$, i.e.\ the boundaries are flattened into the zero section of $\Sigma \times \rr$; see Figure~\ref{fig:tangle-defn} for a schematic picture. We will, at times, abuse notation by thinking of the boundaries $(L_0^\pm, L_1^\pm)$ as Lagrangians in $\Sigma$ rather than as submanifolds of $\Sigma \times \{ \ii y_\pm\}$. We call each of the $L_i$ a \dfn{component} of the tangle.  Notice that if we restrict a Lagrangian tangle to $y$ values in $[y_- + \epsilon, y_+ - \epsilon]$, we recover a Lagrangian cobordism link.  The results in this paper will follow a dichotomy:  geometric results will be stated for Lagrangian cobordism links, while the Floer theory used to prove them will apply to Lagrangian tangles.

To argue for the necessity of a novel Floer theory for Lagrangian tangles, we first recall the basic formulation of the Lagrangian intersection Floer theory for a generic pair $(L_0,L_1)$ of Lagrangian submanifolds as in \cite{floer:lagr}; see \cite{auroux:fukaya-intro, fooo1, oh:floer-book-1} for more recent expositions. The chain complex is generated by the intersections $L_0 \cap L_1$.  The differential $\partial$ is defined by counting rigid $J$-holomorphic strips with boundary on $L_0 \cup L_1$ that connect intersection points in the path space $\pspace(L_0,L_1)$.  We express the rigidity of such strips by noting that the Fredholm index of the associated linearized $\dbar$ operator is $1$. The positivity of the symplectic area of a $J$-holomorphic strip, combined with an action functional on the path space, yields a \emph{filtered} chain complex. 

\begin{figure}
\labellist
\small\hair 2pt
 \pinlabel {$(a)$} [t] at 63 3
 \pinlabel {$(b)$} [t] at 208 3
 \pinlabel {$(c)$} [t] at 351 3
 \pinlabel {$1$} [ ] at 36 80
 \pinlabel {$1$} [ ] at 63 35
 \pinlabel {$2$} [ ] at 208 126
 \pinlabel {$1$} [ ] at 326 79
 \pinlabel {$1$} [ ] at 376 79
 \pinlabel {$0$} [ ] at 351 35
\endlabellist
\centerline{\includegraphics[width=\textwidth]{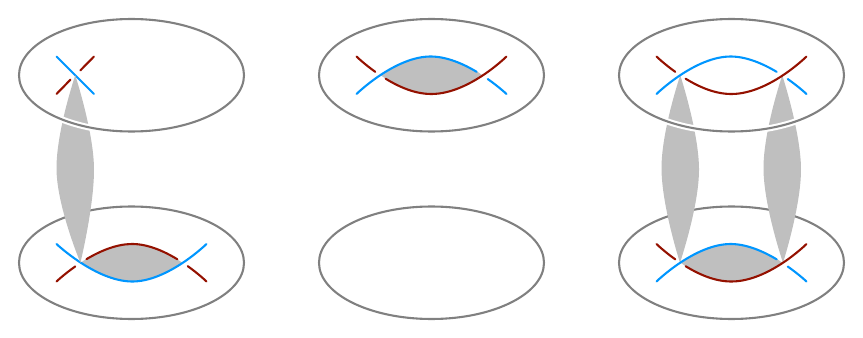}}
\caption{(a) A standard broken strip; (b) An index $2$ strip in $\partial(\Sigma \times \tbcc)$ that has only index $1$ with respect to $\partial(\Sigma \times \tbcc)$; (c) a broken triple of strips of index $1$, index $0$, and index $1$ again.}
\label{fig:d2}
\end{figure}

The proof that the differential squares to $0$ follows from examining the ends of one-dimensional (i.e.\ index $2$) moduli spaces of $J$-holomorphic strips.  Under assumptions that prevent the bubbling of disks, these ends are ``broken strips'' consisting of a pair of rigid strips that meet at an intersection point; see Figure~\ref{fig:d2}(a).  Broken strips represent terms in $\partial^2$, and hence such terms are paired as ends of one-dimensional moduli spaces.

The need for new framework for Lagrangian tangles arises from new types of ends of one-dimensional moduli spaces of $J$-holomorphic strips; these were discovered in \cite{ipsita:thesis}.  The first of these new ends is a single $J$-holomorphic strip that lies in $\Sigma \times \partial \tbcc$, has index $2$ with respect to $\Sigma \times \tbcc$ but only index $1$ with respect to $\Sigma \times \partial \tbcc$; see Figure~\ref{fig:d2}(b).  The second of these new ends is a triple of $J$-holomorphic strips, two of index $1$ lying in $\Sigma \times \tbcc$ and one lying in $\Sigma \times \partial \tbcc$ that has index $0$ in $\Sigma \times \tbcc$, but index $1$ in $\Sigma \times \partial \tbcc$; see Figure~\ref{fig:d2}(c).

To capture these new ends, we take inspiration from Morse theory for a manifold $M$ where the gradient flow is tangent to $\partial M$ as formulated in \cite{km:monopole-book}; see also \cite{bloom:morse-boundary}.  Rather than try to define a single chain complex, we will define three chain complexes that fit into a long exact sequence analogous to the long exact sequence of the pair $(M, \partial M)$.  As we want to use this Floer theory to make symplectic measurements, we will pay close attention to the action filtration for both the differentials and the maps involved in the long exact sequence.

\begin{thm} \label{thm:floer-complex}
    Given a Lagrangian tangle $(L_0,L_1)$ satisfying Assumption~\ref{as:technical}, there exist three filtered chain complexes:  the boundary complex $(\bC, \bdf)$, the stable complex $(\sC, \sdf)$, and the unstable complex $(\uC, \udf)$.  These fit together into a long exact sequence in homology
    \[\begin{tikzcd}
    \cdots \ar[r] & H_k(\bC, \bdf) \ar[r] & H_k(\sC, \sdf) \ar[r] & H_k(\uC, \udf) \ar[r,"{[1]}"] & \cdots
    \end{tikzcd}\]
    whose maps are all filtered maps.
\end{thm}

The proof will be contained in those of Theorem~\ref{thm:complexes}, Corollary~\ref{cor:complexes}, and Theorem~\ref{thm:les}.  The new underlying compactness results for moduli spaces of $J$-holomorphic strips were developed in \cite{ipsita:thesis}; the new necessary gluing theorems will be proven in Appendix~\ref{sec:gluing}.  Gluing is made difficult by the fact that the disks in the boundary are not generic with respect to $\Sigma \times \tbcc$, and hence we must adapt the obstruction bundle gluing of \cite{ht:gluing-1, ht:gluing-2}.

A key point in the application of this theorem will be that when $\Sigma$ is a surface, the boundary complex is combinatorially computable, as, for the most part, it matches the complex in \cite{dsrs:lunes}.  The long exact sequence will allow us to deduce (pieces of) the differentials of the stable and unstable complexes --- and, in particular, to establish the existence of $J$-holomorphic disks --- from knowledge of the boundary.

In fact, the filtered complexes and the filtered long exact sequence yield a long exact sequence of persistence modules; see Corollary~\ref{cor:tangle-persistent-les}.  The persistence module structure allows us to address questions of type~\eqref{q2} by estimating the energy it takes to unlink a Lagrangian tangle using a Hamiltonian diffeomorphism that appropriately preserves the boundary.  In particular, we will see in Section~\ref{ssec:unlinking-energy} that this ``unlinking energy'' is bounded below by the boundary depth of the persistence module associated to the boundary complex. This will allow us to prove that the Lagrangian tangle associated to the Lagrangian cobordism link in Figure~\ref{fig:basic-ex} has unlinking energy at least $A^+$.

% **********
\subsection{Plan of the Paper}
\label{ssec:plan}

The paper is organized as follows:  we begin by exploring the definitions of Lagrangian cobordism links and tangles in Section~\ref{sec:tangle}, including the technical Assumption~\ref{as:technical}, the index and action of intersection points, and combinatorial considerations in dimension $2+2$.  We then describe moduli spaces of $J$-holomorphic strips with boundary on a Lagrangian tangle, including statements of the compactness and gluing theorems, in Section~\ref{sec:moduli-space}; we delay the highly technical proof of the gluing theorem to Appendix~\ref{sec:gluing}. In  Section~\ref{sec:tangle-alg}, we use these moduli spaces to define filtered chain complexes for a Lagrangian tangle, including a proof of Theorem~\ref{thm:floer-complex} and its application to Examples~\ref{ex:basic}, \ref{ex:torus-link}, and \ref{ex:exact}.  Finally, we develop the theory of persistence modules in Section~\ref{sec:persistent} and apply it to find a lower bound on the unlinking energy.

% *********
\subsection*{Acknowledgements}

We thank Yasha Eliashberg, Tom Mrowka, Hiro Lee Tanaka, Lisa Traynor, Katrin Wehrheim, Chris Wendl, and (in memorium) Dietmar Salamon for enlightening conversations during the development of this paper.  We also thank the Institute for Advanced Study, Haverford College, and the Institute for Mathematical Research (FIM) at ETH Z\"urich for hosting collaborations between the authors during the preparation of this paper.

% **********
\subsection*{AI Declaration}

Large language models (LLMs) were not used in the production of this paper, neither in the research itself nor in the writing, with the exception of the code used to produce the diagram in Section~\ref{ssec:interior-complex}.

% *******************
\section{Lagrangian Cobordism Links and Tangles}
\label{sec:tangle}

In this section, we discuss the smooth and symplectic topology of Lagrangian cobordism links and Lagrangian tangles.  Specifically, in Section~\ref{ssec:cobordism-tangle}, we relate Lagrangian cobordism links to Lagrangian tangles, and then we set down the technical assumptions that Lagrangian tangles must satisfy in Section~\ref{ssec:tangle-assumptions}.  The next two subsections introduce important quantities associated to the intersection points of a Lagrangian tangle: their action (Section~\ref{ssec:intersection-pts-action}) and their grading (Section~\ref{ssec:intersection-pts-gr}). Finally, in Section~\ref{ssec:link-topology}, we specialize to the $(2+2)$-dimensional case to develop combinatorial tools and to discuss the linking of smooth cobordisms in $\Sigma \times \tbcc$.  

% *********
\subsection{Cobordism Links and Tangles}
\label{ssec:cobordism-tangle}

We noted in the introduction that cutting off small neighborhoods of the boundary components of a Lagrangian tangle yields a Lagrangian cobordism link.  On the other hand, we can produce a Lagrangian tangle from a Lagrangian cobordism link by attaching collars that shrink the real components at the ends.  More precisely, we have:

\begin{lem}[Extension of {\cite[Lemma 2.5]{ipsita:thesis}}] \label{lem:cobordism-to-tangle}
    Let $L$ be a Lagrangian cobordism in $\Sigma \times \tbcc_{[y_-,y_+]}$ so that the Lagrangian submanifolds $\pi_\Sigma(L^\pm)$ are embedded.  For any $\epsilon>0$, there exists a Lagrangian cobordism $\tilde{L}$ in $\Sigma \times \tbcc_{[y_--\epsilon,y_+ + \epsilon]}$  so that the boundaries $\tilde{L}^\pm$ lie in $\Sigma \times \{0+\ii y_\pm\}$ and so that $L = \tilde{L} \cap \left(\Sigma \times \tbcc_{[y_-,y_+]}\right)$.  Further, the projections of the boundaries $\pi_\Sigma(L^\pm)$ and $\pi_\Sigma(\tilde{L}^\pm)$ can be made arbitrarily close with respect to the $C^1$ norm.
\end{lem}

See Figure~\ref{fig:tangle-defn}. The proof follows that of Lemma 2.5 in \cite{ipsita:thesis}, though with a generalization from $\rr^2$ to arbitrary base manifold $\Sigma$, and with more care taken to obtain the claim about $C^1$ closeness of the projections at the boundary.  

\begin{proof}
    It suffices to collar the positive end of a Lagrangian cobordism $L$ whose upper boundary $L^+$ lies at $y=0$.  For notational convenience, denote by $\ell$ the projection $\pi_\Sigma(L^+)$. Let $\iota: T^*\ell \hookrightarrow \Sigma$ be a Weinstein neighborhood of $\ell$, and denote the zero section of $T^*\ell$ by $\mathbf{0}_\ell$.  The $x$ coordinates of the points in $L^+$ yield a function $f: \ell \to \rr$, i.e. $(\iota|_{\mathbf{0}_\ell}, f+0\ii)$ parametrizes $L^+$.  Extend $f$ to a function $\tilde{f}: T^*\ell \to \rr$ by extending $f$ as a constant along each fiber until some radius $\delta$ (with respect to some metric) and then smoothly cutting off so that $\tilde{f}$ is supported on a neighborhood of radius $2\delta$ of $\mathbf{0}_\ell$.

    Continuing the setup, choose $\epsilon < \frac{\delta}{\|f\|_{C^2}}$.  Let $\beta: [0,\epsilon] \to [0,1]$ be a smooth function such that $\beta(t) = 1$ for $t$ in a small neighborhood of $0$, $\beta(\epsilon)=0$, and $\beta(t)>0$ for $t<\epsilon$.  Finally, let $\tilde{f}_t: T^*\ell \to \rr$ for $t \in [0,\epsilon]$ be the time-dependent Hamiltonian function defined by 
    \[\tilde{f}_t(x) = \beta(t) \tilde{f}(x).\]
    Let $\phi_t$ denote the Hamiltonian flow of $\tilde{f}_t$ on $T^*\ell$.  
    
    We are now ready to construct the collar of $L^+$.  Define a map $G: \mathbf{0}_\ell \times [0,\epsilon] \to T^*\ell \times \cc$ given by 
    \[G(s,t) = (\iota \circ \phi_t(s), \tilde{f}_t(\phi_t(s)) + \ii t).\]
    It is straightforward to check, as in the proof of \cite[Lemma 2.5]{ipsita:thesis}, that $G$ is a Lagrangian embedding that matches $L^+$ at $t=0$.  Thus, we may attach the image of $G$ to $L$ at $L^+$ to obtain $\tilde{L}$, maintaining relative exactness since $\tilde{L}$ deformation retracts onto $L$.  

    The last item to check is that $\ell$ and $\tilde{\ell}$ are $C^1$-close. Since the fiber derivative of the Hamiltonian $\tilde{f}_t$ vanishes near the zero section, the Hamiltonian vector field is a scaling by $\beta$ of the derivative of $f$ (which is independent of $t$) in the fiber direction.  Since our choice of $\epsilon$ means that $\|\beta\|_{L^1}<\epsilon$, we see that $\tilde{\ell}$ is an $\epsilon$-small scaling of the graph of $df$ in Weinstein coordinates.    
\end{proof}

We call the Langrangian tangle $\tilde{L}$ in Lemma~\ref{lem:cobordism-to-tangle} a tangle \dfn{associated to} the Lagrangian cobordism link $L$.  When it will not cause confusion, we will drop the tilde from the notation.

\begin{rem} \label{rem:link-tangle-areas}
    The final claim in Lemma~\ref{lem:cobordism-to-tangle} about $C^1$ closeness of the projections of the boundaries means that, in the dimension $2+2$ case, the areas in the diagrams of the ends of a cobordism link and at the ends of its associated tangle can be made arbitrarily close. Thus, in order to prove that $A^+>A^-$ in Example~\ref{ex:basic} and others to come, we can use areas in the diagrams of the ends of the associated tangle.  In fact, we will label the areas for the tangle using the same notation as for the areas for the cobordism link.
\end{rem}

% *********
\subsection{Standing Assumptions about Tangles}
\label{ssec:tangle-assumptions}

In order to develop a Floer theory for Lagrangian tangles, we need to introduce some technical assumptions. Most of these assumptions can almost certainly be loosened at the expense of using a more sophisticated Floer-theoretic framework.

\begin{assump} \label{as:technical}
We make the following technical assumptions on Lagrangian tangles $L=(L_0,L_1)$:
\begin{enumerate}
\item Each constituent Lagrangian cobordism is connected and oriented, and $\pi_\Sigma(L_i^\pm)$ are embedded,
\item \label{a:weak-exact} Each constituent Lagrangian cobordism $L_i$ is weakly exact, i.e.\ $\omega$ vanishes on $\pi_2(\Sigma \times \tbcc, L_i)$, and
\item \label{a:pi-1-loop} Denoting the space of paths from $L_0$ to $L_1$ by $\pspace(L_0,L_1)$, we assume that $\omega$ vanishes on $\pi_1(\pspace(L_0,L_1);\ell_0)$ for any base path $\ell_0$.
\end{enumerate}
\end{assump}

\begin{ex} \label{ex:basic-verify}
    We verify that a tangle associated to the cobordism link in Example~\ref{ex:basic} satisfies Assumption~\ref{as:technical}. That the first  assumption is satisfied is clear from the construction. Let $L$ be a component of the tangle. Assumption~\ref{as:technical}(\ref{a:weak-exact}) follows from the fact that $\pi_2(\Sigma \times \tbcc,L)$ is trivial.  To see this, first note that since $\Sigma \neq S^2$, we conclude that $\pi_2(\Sigma)$ is trivial. Assuming that the base path lies in the positive slice, consider the long exact sequences in homotopy groups for the pairs $(\Sigma, L^+)$ and $(\Sigma \times \tbcc,L)$, where the vertical arrows are induced by inclusion:

    \begin{center}
    \begin{tikzcd}
        0 \ar[r] & \pi_2(\Sigma, L^+) \ar[r] \ar[d] & \pi_1(L^+) \ar[r] \ar[d,"\simeq"]  & \pi_1(\Sigma) \ar[d,"\simeq"] \\
        0 \ar[r] & \pi_2(\Sigma \times \tbcc,L) \ar[r] & \pi_1(L) \ar[r] & \pi_1(\Sigma \times \tbcc)
    \end{tikzcd}
    \end{center}

    On the top row, the fact that $L^+$ is essential shows that the rightmost map is injective, and hence $\pi_2(\Sigma,L^+)$ is trivial.  Next, since  the two rightmost vertical arrows are isomorphisms, the Five Lemma implies that the leftmost vertical arrow is as well.  Thus, as claimed, $\pi_2(\Sigma)$ is trivial and hence $(\Sigma \times \tbcc,L)$ is weakly exact.

    Finally, we prove that  Assumption~\ref{as:technical}(\ref{a:pi-1-loop}) holds by showing that the group $\pi_1(\pspace(L_0,L_1), \ell_0)$ is trivial for any component of the path space $\pspace(L_0,L_1)$.  Assume, without loss of generality, that the base path $\ell_0$ is a constant path at an intersection point in the positive boundary.  Let $u$ be a representative of an element of $\pi_1(\pspace(L_0,L_1),\ell_0)$.  We may think of $u$ as a map from $[0,1]^2$ to $W$ with 
    \begin{align*}
        u(s,0) &\in L_0 & u(0,t) &= \ell_0(t)\\
        u(s,1) &\in L_1 & u(1,t) &= \ell_0(t)
    \end{align*}
    Since the inclusion $i: L_j^+ \hookrightarrow L_j$ ($j=0,1$) is injective on $\pi_1$, we may homotope the loops $u(s,0)$ and $u(s,1)$ to loops in $L_j^+$. Using cutoff functions, we may extend these homotopies to the domain of $u$, thus showing that $u$ is homotopic to a  path $u'$ in $W$ between paths in $\Sigma \times \{0 +\ii y_+\}$.  We may then homotope $u'$ to an element $u'' \in \pspace(L_0^+,L_1^+)$ using the projection of $\Sigma \times \tbcc$ to $\Sigma \times \{0 +\ii y_+\}$.  Since $\pspace(L_0^+,L_1^+)$ is simply connected by \cite[Appendix A]{dsrs:lunes}, it follows that $u$ itself is homotopically trivial, thus proving the initial claim.
\end{ex}

To solidify the definition of Lagrangian cobordism links and tangles, we introduce two further examples that display different features of the theory beyond those of Example~\ref{ex:basic}.

\begin{figure}
\labellist
\small\hair 2pt
 \pinlabel {$\Sigma \times \{i\,y_-\}$} [l] at 120 16
 \pinlabel {$\Sigma  \times \{i\,y_+\}$} [l] at 120 142
 \pinlabel {$L_1^-$} [l] at 65 16
 \pinlabel {$L_0^-$} [ ] at 20 72
 \pinlabel {$L_1^+$} [l] at 65 142
 \pinlabel {$L_0^+$} [] at 20 196
 \pinlabel {$A^+$} [ ] at 81 171
 \pinlabel {$B^+$} [ ] at 53 208
 \pinlabel {$p_c^+$} [r] at 64 233
 \pinlabel {$p_b^+$} [l] at 65 198
 \pinlabel {$p_a^+$} [r] at 64 165
 \pinlabel {$p_a^-$} [l] at 65 57
\endlabellist
    \centering
    \includegraphics{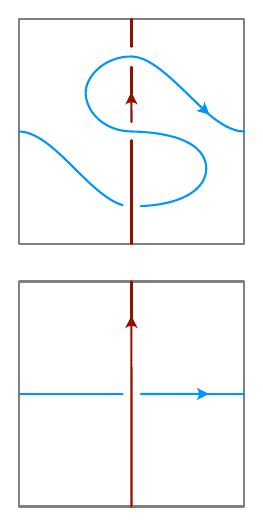} 
    \caption{An example of slices of a Lagrangian cobordism link $(L_0,L_1)$ in $T^2 \times \tbcc$. The areas $A^+$ and $B^+$ must satisfy $A^+ > B^+$.}
    \label{fig:torus-ex}
\end{figure}

\begin{ex} \label{ex:torus-link}
    In Figure~\ref{fig:torus-ex}, we describe slices of a disjoint Lagrangian cobordism link of cylinders in $T^2 \times \tbcc$.  We will prove that the areas bounded at the upper slice must satisfy $A^+>B^+$. Once again, Lin's moves in \cite[\S2.5]{ipsita:thesis} guarantee that such cobordism links exist.  Further, the proof that an associated tangle satisfies Assumption~\ref{as:technical} is identical to the previous argument.
\end{ex}

\begin{figure}
\labellist
\small\hair 2pt
 \pinlabel {$\Sigma_-$} [l] at 230 47
 \pinlabel {$\Sigma_+$} [l] at 230 135
 \pinlabel {$L_0^-$} [ ] at 36 47
 \pinlabel {$L_0^+$} [ ] at 36 135
 \pinlabel {$L_1^-$} [ ] at 70 47
 \pinlabel {$L_1^+$} [ ] at 84 135
 \pinlabel {$A^-$} [ ] at 175 47
 \pinlabel {$A^+$} [ ] at 200 135
 \pinlabel {$p_a^+$} [t] at 130 160
 \pinlabel {$p_b^+$} [b] at 125 110
\pinlabel {$p_a^-$} [t] at 130 70
 \pinlabel {$p_b^-$} [b] at 125 20
\endlabellist
    \centering
    \includegraphics{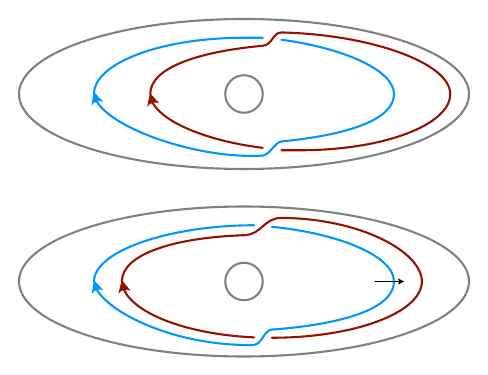}
    \caption{The positive and negative slices of an exact Lagrangian cobordism link $(L_0,L_1)$ over an annulus. The area $A^+$ must be larger than the area $A^-$.}
    \label{fig:exact-ex}
\end{figure}

\begin{ex} \label{ex:exact}
    Let $\Sigma$ be $T^*S^1$ with its canonical symplectic form.  The zero section $C$ is exact in $\Sigma$, and hence the product Lagrangian $L_0 = C \times \ii\rr$ is exact in $\Sigma \times \cc$.  Let $H: \Sigma \times \cc \to \rr$ be a Hamiltonian function that satisfies the following properties:
    \begin{enumerate}
        \item $H$ is independent of $x$ for $y$ in a neighborhood of $\{y_-,y_+\}$,
        \item $H|_{L_0}$ has no critical points, and
        \item The restriction $H|_{L_0^\pm}$ has two critical points $c_1$ and $c_2$, with  $\partial_yH(c_1)>0$ and $\partial_y H(c_2)<0$.  
    \end{enumerate}
    For example, one may take $H(q,p, x,y) = y f(q)$, where $f:S^1 \to \rr$ is the standard height function.

    Let $L_1$ be a small push off of $L_0$ using the Hamiltonian isotopy defined by $H$; see Figure~\ref{fig:exact-ex}.  In later sections, we will prove that the areas $A^-$ of the lunes bounded by $L_0^-$ and $L_1^-$ are smaller than the areas $A^+$ bounded by $L_0^+$ and $L_1^+$.

    While the proof that a tangle associated to the cobordism link satisfies the first two standing assumptions is the same as for the previous two examples, we require a different argument for the final standing assumption since, unlike in the previous examples, the path space $\pspace(L_0,L_1)$ is no longer simply connected. In fact, using the techniques of \cite[Appendix A]{dsrs:lunes}, it is straightforward to prove that, for any base path $\ell_0$, $\pi_1(\pspace(L_0^\pm,L_1^\pm),\ell_0) \simeq \zz$.  The proof in Example~\ref{ex:basic-verify}, above, shows that $\pi_1(\pspace(L_0,L_1),\ell_0) \simeq \zz$ as well.
    
    Even though the path components of $\pspace(L_0,L_1)$ are not simply connected, the fact that the Lagrangians are exact implies that $\omega$ vanishes on any loop in $\pspace(L_0,L_1)$ based at an intersection point.
\end{ex}

% **********
\subsection{Capping Paths and Actions}
\label{ssec:intersection-pts-action}

To each intersection point of a Lagrangian tangle $(L_0,L_1)$, we associate a capping path in $\pspace(L_0,L_1)$ and an action. To begin the process, in each component of $\pspace(L_0,L_1)$ that contains a constant path (i.e.\ an intersection point), choose a base path $\gamma$.   For any intersection point $p$ in the component containing $\gamma$, choose a \dfn{capping path} $w: [0,1] \to \pspace(L_0,L_1)$ to be a path from $\gamma$ to $p$.  We may think of $w$ as a map from $[0,1]^2$ to $\Sigma \times \tbcc$ with 
\begin{align*}
    w(s,0) &\in L_0 & w(0,t) &= \gamma(t)\\
    w(s,1) &\in L_1 & w(1,t) &= p.
\end{align*}

After fixing a set of base paths, we denote by $\isxni$ the set of pairs $(p,[w])$ of intersection points in $L_0 \cap L_1$ that lie in the interior of $\Sigma \times \tbcc$ together with a homotopy class of capping paths.  Similarly, let $\isxnb$ be the set of such pairs with the intersection point on the boundary. We define $\isxn = \isxni \cup \isxnb$.  Note that $\pi_1(\pspace(L_0,L_1), \gamma)$ acts on $\isxn$ by concatenation of paths.  We denote such a concatenation by $u \# w$.

\begin{defn} \label{defn:action}
    The \dfn{action} of a pair $(p,[w]) \in \isxn$ is defined by 
    \[\action(p) = -\int w^*\omega.\]
\end{defn}

Under Assumption \ref{as:technical}(\ref{a:pi-1-loop}), the action is independent of the choice of the capping path $w$, hence justifying the notation $\action(p)$ instead of something of the form $\action(p,[w])$. Nevertheless, such capping paths will play a role in defining chain complexes in Section~\ref{sec:tangle-alg}. Without Assumption \ref{as:technical}(\ref{a:pi-1-loop}), the action of an intersection point would no longer be well-defined, and we would need to use Novikov coefficients.  See, for example, \cite[\S2]{fooo1} or \cite{hs:novikov}.

Changing the base path results in an overall shift of actions of intersection points in the same component of $\pspace(L_0,L_1)$.  Thus, while the action depends on the base path, the \emph{relative} action  $\action(p_a,p_b) = \action(p_a)-\action(p_b)$ between two intersection points in the same component of $\pspace(L_0,L_1)$ is well-defined.

\begin{rem} \label{rem:link-tangle-areas2}
    Given a Lagrangian cobordism link $(L_0,L_1)$ and its associated tangle $(\tilde{L}_0,\tilde{L}_1)$, we may generalize Remark~\ref{rem:link-tangle-areas} using relative actions. Suppose that $p$ is an intersection point of $\pi_\Sigma(L_0^+) \cap \pi_\Sigma(L_1^+)$, and that $\eta(t)$ is the ``vertical'' path from the bottom to the top of the corresponding crossing in the diagram of $(L_0^+, L_1^+)$.  Let $p$ be the (boundary) intersection point of the associated tangle. By choosing the collar to be arbitrarily thin, we may make the relative action $|\action(\eta)-\action(p)|$ arbitrarily small.
\end{rem}

\begin{ex} \label{ex:basic-ex-action}
    Continuing Example~\ref{ex:basic} (see Figure~\ref{fig:basic-ex}), choose the base path to be the constant path at $p_b^+$. To determine $\action(p_a^+)$, define the capping path $w_a$ from $p_b^+$ to $p_a^+$ to cover the region labeled $A^+$.  Since $L_0$ is on the left of the region, the map $w_a$ reverses orientation, and hence once we take into account the negative sign in Definition~\ref{defn:action}, we obtain $\action(p_a^+) = A^+$. 

    We do not --- yet --- have enough information to determine the action for the $p_a^-$ relative to $p_b^+$, though we can use the same technique as above to compute the relative action to be $\action(p_a^-, p_b^-) = A^-$.
\end{ex}

\begin{ex} \label{ex:torus-ex-action}
    Continuing Example~\ref{ex:torus-link} (see Figure~\ref{fig:torus-ex}), choose the base path to be at $p_b^+$.  As above, we may compute the actions $\action(p_a^+) = B^+$ and $\action(p_c^+) = A^+$.
\end{ex}

\begin{ex} \label{ex:exact-ex-action}
    Finally, consider Example~\ref{ex:exact} (see Figure~\ref{fig:exact-ex}).  As in Example~\ref{ex:basic-ex-action}, if we place the base path at $p_b^+$, then we obtain $\action(p_a^+) = A^+$ and $\action(p_a^-,p_b^-) = A^-$.
\end{ex}

% **********
\subsection{Gradings}
\label{ssec:intersection-pts-gr}

To each $(p,[w]) \in \isxn$, we associate an overall mod $2$ grading $|p|$; as the mod $2$ grading does not depend on the capping path $w$, we omit $[w]$ from the grading notation.  If $p$ lies on the boundary, we define two further gradings:  a boundary grading $\grs{p}$, and a normal grading $\grn{p}$. 

% *****
\subsubsection{Three Gradings}
\label{ssec:3-gradings}

We begin with the (overall) grading of an intersection point.  The tangent spaces $T_p (\Sigma \times \tbcc)$, $T_{\pi_\Sigma(p)} \Sigma$, and $T_{\pi_\cc(p)} \cc$ are all oriented by their symplectic forms. Further, recall that the $L_i$ are oriented. We denote the sign of an orientation $\sigma$ for any of these tangent spaces by $\sgn \sigma$.

\begin{defn} \label{defn:grading}
    The mod $2$ \dfn{tangle grading} $|p|$ of an intersection point $(p,[w]) \in \isxn$ is defined by $(-1)^{|p|} = \sgn (T_p L_0 \oplus T_p L_1)$.  
\end{defn}

It will prove useful to introduce two more gradings for an intersection point on the boundary.  To do so, suppose that the orientation of $T_p L_i$ is defined by an ordered basis $\langle w_i^1, \ldots, w_i^{n-1}, \nu_i \rangle$, where the $w_i^j$ lie in $T_{\pi_\Sigma(p)} \partial L_i$ and $\nu_i$ points outwards from the manifold and hence has non-trivial projection to $\cc$. 

The first additional grading works with the tangent vectors to $\Sigma$.

\begin{defn} \label{defn:bdry-grading}
    The \dfn{boundary grading} $\grs{p}$ of an intersection point $(p,[w]) \in \isxnb$ is defined by $(-1)^{\grs{p}} = \sgn \langle w_0^1, \ldots, w_0^{n-1}, w_1^1, \ldots, w_1^{n-1} \rangle$.
\end{defn}

The second additional grading works with the normal vectors.

\begin{defn} \label{defn:normal-grading}
    The \dfn{normal grading} $\grn{p}$ of an intersection point $(p,[w]) \in \isxnb$ is defined by $(-1)^{\grn{p}} = (-1)^{n-1}\sgn\langle \pi_\cc(\nu_0), \pi_\cc(\nu_1) \rangle$.
\end{defn}

Using the normal grading, we split the sets of intersection points further.  

\begin{defn} \label{defn:stable-unstable}
    An intersection point $(p,[w]) \in \isxnb$ is \dfn{stable} if $\grn{p}=0$, and is \dfn{unstable} otherwise.  Denote the set of stable (resp.\ unstable) pairs $(p,[w])$ by $\isxns$ (resp.\ $\isxnu$).
\end{defn}

The three gradings are related by the following lemma, whose proof is a straightforward computation using ordered bases.

\begin{lem} \label{lem:grading-compute}
    The tangle grading of an intersection point $(p,[w]) \in \isxnb$ may be computed using
    \[|p| \equiv \grs{p} + \grn{p}  \mod 2.\]
\end{lem}

% *****
\subsubsection{$(2+2)$-Dimensional Grading Computations}

The three gradings may be computed combinatorially when $\Sigma$ is a surface. The boundary grading can be read off the usual sign of an intersection of two oriented curves in an oriented surface. The normal grading also has a combinatorial characterization when the tangle is associated to a cobordism link.

\begin{figure}
\labellist
\small\hair 2pt
 \pinlabel {(a)} [ ] at 45 6
 \pinlabel {(b)} [ ] at 153 6
 \pinlabel {$L_1$} [l] at 47 85
 \pinlabel {$L_0$} [b] at 74 56
 \pinlabel {$L_1$} [l] at 156 85
 \pinlabel {$L_0$} [b] at 180 56
\endlabellist
    \centering
   \includegraphics{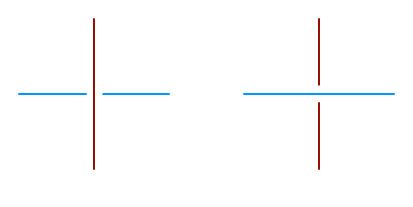}
    \caption{If $p$ is an intersection point in the upper boundary of a tangle associated to the cobordism link $(L_0,L_1)$, then (a) if the $x$ value of $L_1$ is higher than that of $L_0$, we have $\grn{p}=1$, and (b) if the $x$ value of $L_0$ is higher than that of $L_1$, we have $\grn{p}=0$.}
    \label{fig:tangle-sign}
\end{figure}

\begin{prop} \label{prop:height-normal-grading}
   Given a tangle $(\tilde{L}_0,\tilde{L}_1)$ associated to a cobordism link $(L_0,L_1)$,  suppose $(p,[w]) \in \isxnb$ lies in the upper boundary of $\Sigma \times \tbcc$. The normal grading of $p$ is $1$ if the $x$ coordinate of $L_1$ is higher than that of $L_0$, and $0$ otherwise.  The opposite convention holds for $p$ in the lower boundary. See Figure~\ref{fig:tangle-sign}.  
\end{prop}

\begin{proof}
    Suppose $p$ is an intersection point of $\tilde{L}_0 \cap \tilde{L}_1$ in the upper boundary with $L_1$ having greater $x$ coordinate than $L_0$ near $p$.  In forming the tangle from the cobordism link, the $x$ coordinate of $\nu_1$ must be more negative than the $x$ coordinate of $\nu_0$.  Since both $y$ coordinates of the $\nu_i$ are positive, we see that $\sgn\langle \nu_0, \nu_1 \rangle = 1$.  Since $n-1=1$, we conclude that $\grn{p} = 1$.  If $L_0$ lies above $L_1$ near $p$, the orientation of $\langle \nu_0, \nu_1 \rangle$ is reversed.

    The $y$ coordinates --- but not the $x$ coordinates --- are reversed at the negative boundary, so the orientation calculations are opposite there.
\end{proof}

\begin{ex} \label{ex:basic-grading}
    We compute the gradings of the intersections of the Lagrangian tangle link in Example~\ref{ex:basic}. 

    In the upper slice, we have $|p_a^+|_\nu = 1$, while $|p_a^+|_\Sigma = 1$.  Thus, by Lemma~\ref{lem:grading-compute}, we have $|p_a^+| = 0$.  For $p_b^+$, the normal grading is $0$ while the boundary grading is $1$, and hence $|p_b^+| = 1$.

    In the lower slice, we have $|p_a^-|_\nu = 0$ while $|p_a^-|_\Sigma = 1$.  Thus, we have $|p_a^-| = 1$.  For $p_b^-$, the normal grading is $1$ while the boundary grading is $1$, and hence $|p_b^-| = 0$.

    Note that $p_b^+$ and $p_a^-$ are stable, while $p_b^-$ and $p_a^+$ are unstable.
\end{ex}

\begin{ex} \label{ex:torus-link-grading}
    We compute the gradings of the intersections of the Lagrangian tangle link in Example~\ref{ex:torus-link}.   
    
    In the lower slice, we have $\grn{p_a^-} = 0$ and $\grs{p_a^-}=0$.  Hence, by Lemma~\ref{lem:grading-compute}, we have $|p_a^-| = 0$.

    In the upper slice, we see that the boundary gradings alternate from bottom to top, with the odd-indexed intersection points getting boundary grading $0$ and the even-indexed points getting boundary grading $1$.  We have
    $\grn{p_a^+}=1$, while $\grn{p_b^+} = 0 = \grn{p_c^+}$.  Thus, Lemma~\ref{lem:grading-compute} gives us
    \begin{equation}
    \begin{aligned}
        |p_a^+| &= 1, & |p_b^+| &= 1, &|p_c^+| &= 0.
    \end{aligned}
    \end{equation}
\end{ex}

\begin{ex} \label{ex:exact-grading}
    Carrying out similar computations to those just above, for the generators in Example~\ref{ex:exact} we obtain
    \begin{align*}
        |p_a^+| &= 0, & |p_a^-| &= 1, \\
        |p_b^+| &= 0, & |p_b^-| &= 1 .
    \end{align*}
\end{ex}

% **********
\subsection{Smooth Linking}
\label{ssec:link-topology}

We end this section by exploring some topological considerations dimensions: linking at the ends and the invariance of that linking under cobordism. We work with the smooth manifolds underlying Lagrangian cobordism links and the links at their ends. We also assume that the cobordism links have disjoint components.  In particular, we consider \dfn{smooth cobordism links}, which consist of a pair of compact, connected, disjoint, oriented properly embedded smooth surfaces in $\Sigma \times \tbcc$ that intersect $\Sigma \times \partial \tbcc$ transversely.  

We begin by adapting the notion of an unlink to cobordism links.

\begin{defn} \label{defn:unlinked}
    A smooth cobordism link $(L_0,L_1)$ is \dfn{unlinked} if there exist disjoint submanifolds $\Sigma_0$ and $\Sigma_1$ of $\Sigma$ so that $L_i \subset \Sigma_i \times \tbcc$ for $i=0,1$.
\end{defn}

We now specialize to $2+2$ dimensions.  To develop techniques for detecting linking in smooth cobordism links, we  review Cimasoni and Turaev's \cite{ct:linking} definition of the linking number of two oriented disjoint knots $J$ and $K$ in $\Sigma \times I$, where $I=[0,1]$.  Let $\pi_0: \Sigma \times I \to \Sigma \times \{0\}$ be the projection. Further, let $B$ be a 2-chain in $\Sigma \times I$ with $\partial B = K - \pi_0(K)$.  We then define the \dfn{linking number} of $J$ and $K$ using the oriented intersection number:
\[\lk(J,K) = J \cdot B.\]
As noted in \cite{ct:linking}, the linking number does not depend on the choice of $2$-chain $B$. Further, the linking number in $\Sigma \times I$ is not symmetric, though the discrepancy is straightforward to quantify:
\[\lk(J,K) - \lk (K,J) = \pi_0(J) \cdot \pi_0(K).\]
For example, we note that in Figure~\ref{fig:torus-ex}(a), we may compute the linking numbers $\lk(L_0^-, L_1^-) = 1$ and $\lk(L_1^-, L_0^-) = 0$, which differ precisely by $\pi_0(L_0^-) \cdot \pi_0(L_1^-) = 1$. 

We note two alternative definitions of the linking number.  The first is combinatorial in a diagram of $J \cup K$ in $\Sigma \times \{0\}$:  $\lk(J,K)$ is the signed count of the crossings (with respect to the blackboard framing) where $J$ crosses under $K$ \cite{ct:linking}. For example, for the slices at the top of Figure~\ref{fig:basic-ex}, we have $\lk(L_0^+,L_1^+) = 1$.  

The second alternative definition relies on the following computation of the homology of the complement of $J$ in $\Sigma \times I$.

\begin{lem}[Proposition 7.1 of \cite{bghnw:virtual}] \label{lem:3d-complement-homology}
    The relative homology group $H_1(\Sigma \times I \setminus J, \Sigma \times \{0\})$ is infinite cyclic and generated by a meridian $\mu$ of the oriented knot $J$.
\end{lem}

Using Lemma~\ref{lem:3d-complement-homology}, we write the homology class of $K$ in $H_1(\Sigma \times I \setminus J, \Sigma \times \{0\})$ as $[K] = k\mu$.  We then see that $\lk(J,K) = k$ \cite{bghnw:virtual}.

With the alternative definitions of linking number in hand, we extend the classical invariance of the linking number under isotopy to invariance under cobordism.

\begin{prop} \label{prop:linking}
    If $(F,G)$ is a smooth cobordism link with connected ends, then 
    \[\lk(F^+, G^+) = \lk(F^-, G^-).\]
\end{prop}

\begin{proof}
    We begin by extending Lemma~\ref{lem:3d-complement-homology} to a computation of the homology group $H_1(\Sigma \times I^2 \setminus F, \Sigma \times \{0\} \times I)$.  We decompose the pair $(\Sigma \times I^2, \Sigma \times \{0\} \times I)$ into 
    \[(N(F), \emptyset) \cup (\Sigma \times I^2 \setminus F, \Sigma \times \{0\} \times I),\]
    where $N(F)$ is a small normal neighborhood of $F$.  The relative homology $H_*(\Sigma \times I^2, \Sigma \times \{0\} \times I)$ vanishes, and hence a relative Mayer-Vietoris sequence yields an isomorphism induced by inclusions:
    \[i_*: H_1(\partial N(F)) \to H_1(\Sigma \times I^2 \setminus F, \Sigma \times \{0\} \times I) \oplus H_1(F).\]
    Since $F$ has boundary, its normal bundle is trivial and $H_1(\partial N(F))$ decomposes as $H_1(F) \oplus \langle \mu \rangle$, where $\mu$ is a meridian of $F$.  Using this decomposition, it is straightforward to conclude that, as in Lemma~\ref{lem:3d-complement-homology}, the group $H_1(\Sigma \times I^2 \setminus F, \Sigma \times \{0\} \times I)$ is infinite cyclic and generated by a meridian of $F$.

    The existence of the cobordism $G$ shows that $G^+$ and $G^-$ are homologous in $H_1(\Sigma \times I^2 \setminus F, \Sigma \times \{0\} \times I)$.  Further, the argument above shows that the inclusions of $(\Sigma \times I \setminus F^\pm, \Sigma \times \{0\})$ into the ends of $(\Sigma \times I^2 \setminus F, \Sigma \times \{0\} \times I)$ are both isomorphisms on homology, mapping meridian to meridian.  The proposition follows.
\end{proof}

\begin{rem}
The alternative definitions of the linking number may also be used to prove Proposition~\ref{prop:linking}. As with the usual linking number in $S^3$, the original definition may be extended to intersections between $2$-chains in $\Sigma \times I^2$ joining $J \subset \Sigma \times I \times \{1\}$ to its projection $\pi_1(J) \subset \Sigma \times I \times \{0\}$ and $K$ to its projection  $\pi_0(K) \subset \Sigma \times I \times \{0\}$. The proof of Proposition~\ref{prop:linking} would then simply attach the link cobordism at the top, which would not change the intersection number.  

The combinatorial definition can be used along with a decomposition of $F \cup G$ into Reidemeister moves and Morse critical points, and then proving the invariance of the linking number under these changes in the diagrams.
\end{rem}

% *******************
\section{Moduli Spaces of Holomorphic Strips in Lagrangian Tangles}
\label{sec:moduli-space}

The novel Floer theory with boundary at the heart of this paper is founded on a study of $J$-holomorphic strips with boundary in a Lagrangian tangle link.  In this section, we start by specifying the $J$-holomorphic strips appropriately adapted to the tangle setting, then defining moduli spaces of such strips, differentiating between strips in the interior of $\Sigma \times \tbcc$ and ``horizontal'' strips that lie in the boundary.  We proceed to discuss the index of the associated linearized Cauchy-Riemann operators, again paying special attention to horizontal strips.  Finally, we end by stating the fundamental compactness and gluing theorems that characterize the topology of the moduli spaces. These theorems differ from those in standard Floer homology but have their precedents in spaces of flowlines in Morse theory for manifolds with boundary. The bulk of the proof of the compactness theorem has already appeared in \cite{ipsita:thesis}, while the proof of the gluing theorem is delayed to Appendix~\ref{sec:gluing}.

% **********
\subsection{$J$-Holomorphic Strips in Lagrangian Tangles}
\label{ssec:j-holo-strips}

In order to define the differential for a Floer theory for Lagrangian tangles, we need to specify moduli spaces of $J$-holomorphic strips. The material in this section is mostly a straightforward adaptation of standard language; see \cite{auroux:fukaya-intro, floer:lagr, oh:floer-book-1, oh:floer-book-2, seidel:fukaya}, for example.

We begin by specifying the almost complex structures on $\Sigma \times \tbcc$ used in the definition of the Floer moduli spaces.  To set notation, let $\acs$ denote the space of almost complex structures on $\Sigma \times \tbcc$ that are compatible with the symplectic structure $\omega$, and let $\pacs$ denote the space  $C^\infty([0,1], \acs)$ of $1$-parameter families of compatible almost complex structures.

We restrict to almost complex structures on $\Sigma \times \tbcc$ that are products near the boundary. 

\begin{defn} \label{defn:acs}
    A family of almost complex structures $J_t \in \pacs$ is \dfn{standard at the ends} if there exist families of almost complex structures $j^\pm_t$ on $\Sigma$ such that
    \begin{equation*}
        J_t = j^\pm_t \oplus \ii
    \end{equation*}
    in a neighborhood of $\Sigma \times \partial^\pm \tbcc$. The space of all $\omega$-compatible families of almost complex structures that are standard at the ends is denoted $\pacs_{\text{std}}$.
\end{defn}

The next step in the definition of the moduli spaces is to specify the appropriate $J$-holomorphic maps for some $J\in \pacs_{std}$. Let $S := \rr \times [0,1] $ denote the infinite strip in the complex plane. Consider the Banach manifold 
\[\banach = \{u \in W^{k,p}(S, \Sigma \times \tbcc)\,:\, u(\rr \times {m}) \subset L_m, m = 0,1\},\]
for  $k\geq 1$ and $p> 2$.  Let $\bundle$ be the Banach bundle over $\banach$ with fiber $W^{k-1,p}(S,u^*T(\Sigma \times \tbcc))$ at $u \in \banach$. The Cauchy-Riemann equations for maps $u: \dd \to \Sigma \times \tbcc$ take the form
\begin{equation} \label{eq:cr}
    \dbar_J u = \partial_s u + J_t \partial_t u = 0,
\end{equation}
which we think of as the zero set of a section $\dbar_J: \banach \to \bundle$. As the strip $S$ is contractible, the constant vector field $\partial_s$ trivializes $\bundle$.  Hence, for a function on $S$ to be $J$-holomorphic, is it sufficient to check that it satisfies $\delbar_J(u)\partial_s = 0$. Hence, we abuse notation and denote $\delbar_J(u)\partial_s$ again by $\delbar_J(u)$.

\begin{defn} \label{defn:J-strip}
    A \dfn{$J$-holomorphic strip for the tangle $(L_0,L_1)$} is a map $u \in \banach$ that satisfies the Cauchy-Riemann equations \eqref{eq:cr} on the interior of $S$ and is continuous on $S$.
    \end{defn}

    Recall that the \dfn{energy} of a $J$-holomorphic strip is defined to be 
\begin{equation*}
    E(u): = \int_S u^*\omega = \int_S |\partial_s u|^2.
\end{equation*}
We restrict ourselves in this paper to $J$-holomorphic strips that have finite energy. A $J$-holomorphic strip with finite energy has good asymptotic properties.  In particular, the limits
\begin{equation} \label{eq:asymptotics}
    \lim_{s\to \pm\infty} u(s,t) \quad \text{and} \quad  \lim_{s\to \pm \infty} \partial_s u(s,t)
\end{equation}
exist uniformly in $t$; notice that the second limit is zero \cite{robbin-salamon:hol}.  We refer to $u(-\infty) = \lim_{s \to -\infty} u(s,t)$ as the \dfn{starting point} of $u$ and $u(+\infty) = \lim_{s \to \infty} u(s,t)$ as the \dfn{ending point}. The boundary condition implies that  $u(\pm \infty)$ both lie in $\isxn$.  

A $J$-holomorphic strip can be viewed as a path in the path space $\pspace(L_0, L_1)$ and therefore defines a homotopy class of paths in $\pspace(L_0, L_1)$. By choosing a base path $\gamma \in \pspace(L_0, L_1)$ and capping paths for any point $p \in \isxn$ we can complete $u$ to give an element of $\pi_1(\pspace(L_0, L_1))$; see Section~\ref{ssec:intersection-pts-action}.

Strips can be divided into two types: a $J$-holomorphic strip is called \dfn{horizontal} if its image lies entirely in $\Sigma \times \{\ii y_\pm\}$ and \dfn{non-horizontal} otherwise.  A horizontal $J$-holomorphic strip is itself a $j$-holomorphic strip in $\Sigma \times \{\ii y_\pm\}$ with boundary on $\partial L_0 \cup \partial L_1$.  In particular, a horizontal strip satisfies the Cauchy-Riemann equation $\dbar_j u = 0$. Additionally, note that Hopf maximum principle for the imaginary part of $\pi_\cc \circ u$, which is harmonic, implies that no non-horizontal strip can intersect $\Sigma \times \partial \tbcc$; see \cite[Lemma~6.8]{ipsita:thesis}.

A key feature of Floer theory for Lagrangian tangles is that the behavior at the ends of a non-horizontal $J$-holomorphic strip is related to the normal grading of the starting and ending points.  In contrast, the starting and ending points for a horizontal strip are not restricted in their normal gradings. The following lemma justifies the usage of the terms stable and unstable for the intersection points in Definition~\ref{defn:stable-unstable}.

\begin{lem}[cf.\ {\cite[Lemma 6.14]{ipsita:thesis}}] \label{lem:disk-ends}
    Let $u$ be a non-horizontal $J$-holomorphic strip for the tangle $(L_0,L_1)$. The starting point of $u$ is unstable and the ending point is stable. 
\end{lem}

\begin{rem}
    To translate the statement of \cite[Lemma 6.14]{ipsita:thesis} into the language of the current paper, we note that a sign $+1$ at the positive boundary and $-1$ at the negative boundary in the sense of \cite{ipsita:thesis} correspond to unstable intersection points. Even though \cite[Lemma 6.14]{ipsita:thesis} is stated for only $\rr^4$, the proof only depends on the projection $\pi_\cc \circ u$ and carries over to our higher dimensional setting.
\end{rem}

% **********
\subsection{Moduli Spaces of $J$-Holomorphic Strips}
\label{ssec:moduli-spaces}

Having introduced the appropriate $J$-holomorphic strips and their properties, we are ready to define moduli spaces of such strips.  Two $J$-holomorphic strips $u_1$ and $u_2$ are said to be \dfn{equivalent}, denoted by $u_1 \sim u_2$, if there exists a translation $\tau: \rr \to \rr $ such that  $u_1(\tau(s), t) = u_2(s,t)$. 

\begin{defn}
    The \dfn{space of parametrized $J$-holomorphic strips} $\pms(p_a, p_b; L_0, L_1, J)$ consists of $J$-holomorphic strips for the tangle $(L_0, L_1)$ with finite energy that start at $p_a$ and end at $p_b$. 
    
    The \dfn{moduli space of $J$-holomorphic strips} is defined to be the quotient
    \begin{equation*}
    \ms(p_a,p_b;L_0,L_1,J) = \pms(p_a,p_b;L_0,L_1,J) / \sim.
    \end{equation*}
    If all of the (representative) $J$-holomorphic strips disks are horizontal, then we label the moduli space $\msb(p_a,p_b;L_0,L_1,J)$ and call it \dfn{horizontal}. We may drop the Lagrangians and the almost complex structure from the notation when there is no danger of ambiguity.
\end{defn}

We want these moduli spaces to be manifolds whose dimensions are predictable by index formulae, but assuming transversality for all the moduli spaces turns out to be too restrictive in the tangle setting. Instead, we work with a relaxation of the standard transversality condition (cf.\ \cite{floer:lagr}, for example), which allows some of the linearizations of the $\dbar_J$ operator to have a $1$-dimensional cokernel. Specifically, we define the desired almost complex structures to satisfy the following condition.

\begin{defn} \label{defn:regular-acs}
    An almost complex structure $J \in \pacsstd$ is \dfn{$\partial$-regular} for the tangle $(L_0,L_1)$ if, at each $J$-holomorphic strip $u \in \pms(p_a,p_b;L_0, L_1, J)$, the linearization $D_u$ of the $\dbar_J$ operator  is Fredholm and surjective when $\pms(p_a,p_b;L_0, L_1, J)$ is not horizontal, and the linearization of $d_u$ of the $\dbar_j$ operator is Fredholm and surjective when $\pms(p_a,p_b;L_0, L_1, J)$ is horizontal.
\end{defn}

As we will see in the next subsection, the loosening from regular to $\partial$-regular almost complex structures will allow us to examine moduli spaces of horizontal $J$-holomorphic curves that have negative expected dimension, but generically appear in the boundary of the tangle.  On these moduli spaces, the linearization of the $\dbar_J$ operator will have nontrivial cokernel, even though the linearization of the $\dbar_j$ operator along the boundary will be surjective.

\begin{prop} \label{prop:regular-J}
    For each tangle $(L_0,L_1)$, there is a open dense subset $\pacsstdreg(L_0,L_1) \subset \pacsstd(L_0,L_1)$ consisting of $\partial$-regular almost complex structures. For almost complex structures $J \in \pacsstdreg(L_0,L_1)$, a non-horizontal moduli space $\ms(p_a,p_b;L_0,L_1,J)$ containing $[u]$ is a manifold of dimension $\ind D_u - 1$, while a horizontal moduli space $\msb(p_a,p_b;L_0,L_1,J)$ containing $[u]$ is a manifold of dimension $\ind d_u - 1$.
\end{prop}

The proof of this proposition is a small extension of standard genericity arguments for regular almost complex structures. In particular, it is a relative version of \cite[Theorem~4.48]{wendl_2014_lecturesholomorphiccurvessymplectic}. We refer to \cite{floer:lagr} for the closed Lagrangian case.

\begin{rem} \label{rem:reg-J-2+2}
    As discussed in \cite[\S4.2]{ipsita:thesis}, if $\Sigma$ is a surface and hence $\Sigma \times \tbcc$ is $4$-dimensional, then the automatic transversality of \cite{hls:auto-transv} holds.  Thus, in this case, we take the almost complex structure $J$ to be the direct sum of a choice of (constant) complex structure $j$ on $\Sigma$ with the standard complex structure on $\cc$.
\end{rem}

% **********
\subsection{Index Computations}
\label{ssec:index}

As is standard, the indices of the linearized operators $D_u$ and $d_u$ may be computed using the Maslov index of a completion of the path of Lagrangian subspaces around the boundary of $u$.  More specifically, following \cite{floer:lagr} or \cite{fooo1}, suppose $u \in \pms(p_a,p_b;L_0,L_1,J)$ for $J \in \pacsstdreg(L_0,L_1)$.  Note that $S$ is conformally equivalent to the unit disk $\dd$ with $\pm 1$ removed.  We deform the line bundle as in \cite[Section~5.2.2]{ipsita:thesis} using the canonical short paths in the Lagrangian Grassmanian to get a continuous extension to all of $\dd$. In more detail, since $\dd$ is contractible, there is a symplectic trivialization $\Phi: u^*T(\Sigma \times \tbcc) \to \dd \times \cc^{n+1}$; assume further that at $\pm 1$, we have $\ii\Phi(u^*T_{u(\pm 1)} L_0) = \Phi(T_{u(\pm 1)} L_1)$.  For $i=0,1$, view $(u|_{\partial \dd})^* TL_i$ as a path $\ell_i$ in the Lagrangian Grassmanian $\Lambda(\cc^{n+1})$ (with the parameter going from $-1$ to $1$).  We also define $\gamma_a$ to be the canonical short path that rotates $\Phi(T_{p_a} L_0)$ to $\Phi(T_{p_a} L_1)$ counterclockwise, i.e.\ $\gamma_a(\tau) = e^{i \pi \tau/2}T_{p_a} L_0$, and similarly for $\gamma_b$.  Finally, let $\ell_u$ be the composition $\ell_0 * \gamma_b * -\ell_1 * -\gamma_a$, which is a closed loop in $\Lambda(\cc^{n+1})$.  We denote by $\mu(u)$ the \dfn{Maslov index} of the loop $\ell_u$. It is well known that the Maslov index depends only on the class $[u] \in \ms(p_a, p_b;L_0, L_1, J)$.

If $u$ is a horizontal strip, we may carry out the same procedure as above with the bundle $u^*T\Sigma$ and the boundaries $\partial L_i$ in place of $L_i$.  The construction above then yields a loop $\ell^\partial_u$ in the Lagrangian Grassmanian $\Lambda(\cc^n)$ and a \dfn{boundary Maslov index} $\mu^\partial(u)$.

An important feature of the tangle setting is the relationship between the indices of $\mu(u)$ and $\mu^\partial(u)$ for a horizontal strip $u$. This relationship can be captured by the geometry of the tangle near the boundary, and, in fact, by the normal gradings of the intersection points involved. Following \cite[\S5.1]{ipsita:thesis}, we note that for a horizontal strip, the bundle pairs $(u^*T(\Sigma \times \tbcc), u^*TL_i)$ split into $(u^*T\Sigma, u^*\pi_\Sigma(TL_i)) \oplus (\cc, u^*\pi_\cc(TL_i))$.  Thus, the loop $\ell_u$ splits into $\ell_u^\partial \oplus \ell_u^\nu$, and we call the index of $\ell_u^\nu$ the \dfn{normal Maslov index} $\mu^\nu$ of $u$. By the additivity of the Maslov index \cite{robbin-salamon:maslov}, we obtain:
\begin{equation}
\label{eq:split-index}
\mu(u) = \mu^\partial(u) + \mu^\nu(u).
\end{equation}

\begin{prop} \label{prop:index}
    For $J \in \pacsstdreg(L_0,L_1)$, the (boundary) Maslov index computes the index of the linearized $\dbar_J$ operator (at the boundary).  That is, a non-horizontal moduli space $\ms(p_a,p_b;L_0,L_1,J)$ containing $[u]$ has dimension $\mu(u) -1$, while a horizontal moduli space has dimension $\mu^\partial(u) -1$.  
\end{prop}

This proposition follows from \cite[Theorem 1]{floer:morse-index}, which gives us the dimension of the moduli space of parametrized strips.

A computation of $\mu^\nu$ in terms of the normal grading of the intersection points yields the following proposition.

\begin{prop} \label{prop:horiz-index}
    Suppose $J \in \pacsstdreg$ and $[u] \in \ms_\partial(p_a,p_b;L_0,L_1,J)$ is a horizontal disk.
    \begin{enumerate}
    \item \label{case:us} If $p_a$ is unstable and $p_b$ is stable, then $\mu^\nu(u) = 1$.
    \item \label{case:same} If $p_a, p_b$ are both stable or both unstable, then $\mu^\nu(u) = 0$.
    \item \label{case:su} If $p_a$ is stable and $p_b$ is unstable, then $\mu^\nu(u) = -1$.
    \end{enumerate}
    Moreover, in cases (1) and (2), the linearized operator $D_u$ is surjective. In case (3), $D_u$ has a $1$-dimensional cokernel.
\end{prop}

This pair of propositions explains the novel phenomenon of horizontal $J$-holomorphic strips that are rigid in $\Sigma$ but have index other than $1$ with respect to $\Sigma \times \tbcc$; see Figure~\ref{fig:d2}(b,c).

\begin{proof}[Proof of Proposition~\ref{prop:horiz-index}]
    We adapt the computations of \cite[\S5.1]{ipsita:thesis} to the current conventions and assume that $u$ lies in the positive boundary.  Up to homotopy, the fact that the tangle is transverse to $\Sigma \times \partial \tbcc$ means that we may assume that the normal component of the tangent space to the tangle with larger $x$ component is spanned by $\partial_y$ and normal component of the other tangent space is spanned by $\partial_y + \partial_x$.  Further, the transversality condition implies that the normal components of the Lagrangian subspaces in the path $\ell_u$ are never parallel to the horizontal axis.

    In the case that $p_a$ is unstable and $p_b$ is stable, the Maslov index of the path $\ell^\nu_u$ is readily computable from the definition:  $\ell^\nu_0$ contributes a positive rotation of $\pi/4$, $\lambda^\nu_b$ rotates a further $3\pi/4$, and $-\ell^\nu_1$ again contributes a positive rotation of $\pi/4$, the last of which is canceled by $-\lambda^\nu_p$.  In all, the positive rotation of $\pi/2$ yields a Maslov index of $1$.  The other cases, as well as the proof at the negative boundary, follow from similar computations.

    The statements about the dimension of the cokernel of the linearized operator $D_u$ will be proven in Appendix~\ref{sec:trans-coker}.
\end{proof}

% **********
\subsection{Structure of the moduli spaces}
\label{ssec:ms-structure}

In this section, we discuss the compactification of the moduli spaces of holomorphic strips, and especially the boundary of $1$-dimensional moduli spaces. The compactification is achieved by adding familiar objects called ``broken holomorphic strips.'' 

\begin{defn}
\label{defn:broken-strip}
    A \dfn{broken $J$-holomorphic strip} for the tangle $(L_0,L_1)$ is a tuple $(u_1, \dots, u_m)$ of non-constant, finite-energy $J$-holomorphic strips for $(L_0,L_1)$ such that the ending point of $u_j$ coincides with the starting point of $u_{j+1}$ for $j \in \{1, \ldots, m-1\}$. 
\end{defn}

Note that the case $m=1$ is included in the definition of a broken $J$-holomorphic strip; that is, a $J$-holomorphic strip may be also considered as a broken strip. Two broken $J$-holomorphic strips $(u_1, \dots, u_m)$ and $(v_1, \dots, v_n)$ are said to be \dfn{equivalent} (again denoted by $\sim$) if $m=n$ and $u_j \sim v_j$ as $J$-holomorphic strips for each $j \in \{1, \dots, m\}$.  

Broken $J$-holomorphic strips come with additional information.  A broken $J$-holomorphic strip $(u_1, \ldots, u_m)$ yields an \dfn{index profile} $(I_1, \ldots, I_m) \in \nn^m$, where $I_k = \ind D_{u_k}$.  If the components of a broken strip are all horizontal, we may also define a \dfn{boundary index profile} using the indices of the linearized operators $d_{u_k}$.

We gather all such strips together into a moduli space.

\begin{defn}
    The \dfn{space of parametrized broken $J$-holomorphic strips} $\pbms(p_a,p_b;L_0,L_1,J)$ consists of broken $J$-holomorphic strips $(u_1, \ldots, u_m)$ so that $u_1$ starts at $p_a$ and $u_m$ ends at $p_b$. The \dfn{moduli space of broken $J$-holomorphic disks} is the quotient
    \[\bms(p_a,p_b;L_0,L_1,J) = \pbms(p_a,p_b; L_0,L_1,J) / \sim.\]
\end{defn}

We endow $\pbms(p_a,p_b;L_0,L_1,J)$ with the $C^\infty_{\text{loc}}$-topology up to translation, thus inducing a topology on $\bms(p_a,p_b;L_0,L_1,J)$. There is an obvious inclusion of $\ms(p_a,p_b;L_0,L_1,J)$  into $\bms(p_a,p_b;L_0,L_1, J)$.

The key feature of the moduli spaces of broken strips is that they satisfy compactness and gluing properties.  As suggested in the introduction, some of the ends of the moduli spaces are novel in this setting.

\begin{thm}[Compactness] \label{thm:compact}
    Fix  $J \in \pacsstdreg(L_0,L_1)$.  Suppose that the dimension of the moduli space $\ms(p_a,p_d;L_0,L_1,J)$ is either $0$ or $1$.  The moduli space $\bms(p_a,p_d;L_0,L_1,J)$ is a compact manifold with boundary, and $\bms(p_a,p_d;L_0,L_1,J)$ is the closure of $\ms(p_a,p_d;L_0,L_1,J)$.  
    
    In particular, a $0$-dimensional moduli space $\ms(p_a, p_d;L_0,L_1,J)$ is finite and equal to   $\bms(p_a, p_d;L_0,L_1,J)$. If $\ms(p_a,p_d;L_0,L_1,J)$ is $1$-dimensional and is not horizontal, then a broken strip at the boundary must be one of the following types:
    \begin{enumerate}
    \item \label{ind11} $(u_-,u_+)$ with index profile $(1,1)$ where at most one of the constituent disks may be horizontal,
    \item \label{ind2} $(u_0)$ with index profile $(2)$, where $u_0$ must be horizontal, or
    \item \label{ind101} $(u_-,u_0,u_+)$ with index profile $(1,0,1)$, where only $u_0$ is horizontal.
    \end{enumerate}
    If $\ms(p_a,p_d;L_0,L_1,J)$ is horizontal, then a broken strip at the boundary must be of the form $(u_-,u_+)$ with boundary index profile $(1,1)$.
\end{thm}

\begin{proof}
    The compactness claim is a slight modification of \cite[Theorem 4.10]{ipsita:thesis}.  The required changes are that we specialize to $J$-holomorphic strips rather than more general disks, and that the boundary conditions come from a pair of tangles with embedded ends rather than a single tangle with immersed ends; thus, \cite{floer:lagr} replaces the reference to \cite{aj:immersed} in \cite{ipsita:thesis}. Further, there is a straightforward --- essentially word-for-word --- generalization of the proof to higher dimensions and arbitrary $\Sigma$ meeting the standing assumptions.  The finiteness of the $0$-dimensional moduli spaces follows immediately, while the claim about the horizontal moduli spaces is the standard compactness result in the weakly exact case of Floer theory \cite{floer:lagr}.

    Next, consider when $\ms(p_a,p_d)$ has dimension $1$ and is not horizontal. As the moduli space is not horizontal, we must have that $p_a$ is interior or unstable and $p_b$ is interior or stable.  As the indices of the constituent strips of a broken strip in $\bms(p_a,p_d)$ must add up to $2$, such a broken strip can have index profile $(2)$ or $(1,1)$, possibly with some zeros inserted for horizontal strips that start at a stable intersection point and end at an unstable one. 
    
    First, consider such a broken strip $u_0$ with index profile $(2)$. It must be horizontal by \cite[Theorem 6.5(1)]{ipsita:thesis}; this proves (\ref{ind2}). 
    
    Next, consider a broken strip of index profile $(1,1)$. We claim that at most one of the constituents is a horizontal strip. Denote the broken strip by $(u_-, u_+)$, with central node $p_b$. Suppose for the sake of contradiction that both $u_-$ and $u_+$ are horizontal. Since $J$ is  $\partial$-regular, we must have $\mu^\partial(u_\pm) = 1$.  Thus, we obtain $\mu^\nu(u_\pm) = 0$. Since $p_a$ is unstable and $p_d$ is stable, it follows from Proposition \ref{prop:horiz-index}(3) that $p_b$ must be unstable from the perspective of $u_-$, and that $p_b$ must be stable from the perspective of $u_+$; this contradiction proves the claim.

    It remains to understand broken strips that contain an index $0$ component; recall that such strips of index $0$ can exist for boundary regular $J$ but must be horizontal since their boundary index is one higher than their index. Further, by Proposition~\ref{prop:horiz-index}(2), such strips must start at a stable intersection point and end at an unstable one. Since $p_a$ is interior or unstable and $p_d$ is interior or stable, it is not possible to have an index zero horizontal strip at either end of a broken strip, nor can two such horizontal strips appear consecutively.  Thus, the only other possible index profile is $(1,0,1)$.  Denote such a broken disk by $(u_-, u_0, u_+)$ with central nodes $p_b$ and $p_c$.  Suppose for the sake of contradiction that both $u_-$ and $u_0$ are horizontal; the argument is similar if both $u_0$ and $u_+$ are horizontal.  Since $J$ is boundary regular, we must have $\mu^\partial(u_\bullet) = 1$ for $\bullet=-,0$.  Thus, we obtain $\mu^\nu(u_-) = 0$.  It follows from Proposition~\ref{prop:horiz-index} that $p_b$ must be unstable from the perspective of $u_-$, and that $p_b$ must be stable from the perspective of $u_0$; this contradiction proves the claim.
\end{proof}

\begin{rem}
    In the set-up of \cite{ipsita:thesis}, stable disks appearing in the boundary of a moduli space could have smooth nodes, that is, nodes away from self-intersection points of the Lagrangian tangle $(L_0,L_1)$ where the holomorphic disk component does not jump from one leaf of $(L_0,L_1)$ to another. In our setup, this situation does not arise as we restrict to $J$-holomorphic strips. Hence, we can drop the  assumption of ``aligned'' holomorphic disks altogether and extend to general dimensions. There is another point of view in dimension $2+2$: we are allowed to choose the orientations of the Lagrangians $L_0$ and $L_1$ independently of each other. Thus, we can always choose it so that a given horizontal $J$-holomorphic strip is aligned in the sense of \cite[Definition 5.2]{ipsita:thesis}.
\end{rem}

Since the compactness theorem identifies new types of ends of moduli spaces of broken strips, the corresponding gluing theorem needs to take these new ends into account.  We begin by adapting a definition of Kronheimer and Mrowka to capture the behavior of a moduli space near a broken disk with index profile $(1,0,1)$.  The definition in \cite{km:monopole-book} is more general, as it is used to place the structure of a stratified manifold on a moduli space, while we only need to look near the boundary of a $1$-manifold.

\begin{defn}[cf.\ {\cite[Definition 19.5.3]{km:monopole-book}}]\label{defn:codim1delta str}
    Let $N$ be a $1$-manifold with boundary and $M \subset N$ a point in the boundary.  A \dfn{codimension-$1$ $\delta$-structure} for $N$ along $M$ consists of the following data:
    \begin{enumerate}
    \item An open neighborhood $\gnbhd$ of $M$ in $N$,
    \item A space $E$ together with a map $\forget: E \to [r,\infty]^2$,
    \item An embedding $\iota: \gnbhd \to E$, and
    \item A function $\scn : E \to \rr$.
    \end{enumerate}
    The data satisfy the following properties:
    \begin{enumerate}
    \item $\iota(M) = \forget^{-1}(\infty, \infty)$,
    \item $\iota(\gnbhd) = \scn^{-1}(0)$, and
    \item The function $\scn$ obeys
        \begin{enumerate}
        \item $\scn>0$ on the preimage of $\{\infty\} \times [r,\infty)$,
        \item $\scn < 0$ on the preimage of $[r,\infty) \times \{\infty\}$, and
        \item $\scn$ is smooth and transverse to $\{0\}$ on the preimage of $[r,\infty)^2$.
        \end{enumerate}
    \end{enumerate}
\end{defn}

\begin{figure}
\labellist
\small\hair 2pt
 \pinlabel {$r$} [t] at 12 5
 \pinlabel {$\infty$} [t] at 115 5
 \pinlabel {$r$} [r] at 6 13
 \pinlabel {$\infty$} [r] at 6 113
 \pinlabel {$\iota(M) = f^{-1}(\infty,\infty)$} [l] at 120 115
 \pinlabel {$\scn<0$} [ ] at 49 95
 \pinlabel {$\scn>0$} [ ] at 87 33
 \pinlabel {$\iota(\gnbhd)$} [ ] at 49 65
\endlabellist
    \centering
    \includegraphics{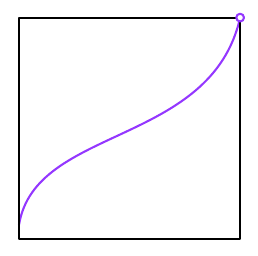}
    \caption{A schematic picture of the space $E$ in a codimension-$1$ $\delta$-structure, with $\iota(\gnbhd) = \scn^{-1}(0)$.}
    \label{fig:gluing}
\end{figure}

See Figure~\ref{fig:gluing} for a schematic picture of the objects in a codimension-$1$ $\delta$-structure.

\begin{thm}[Gluing] \label{thm:gluing}
    Suppose that the moduli space $\bms(p_a,p_d;L_0,L_1,J)$ is non-horizontal and has dimension $1$.  Let $M \subset \bms(p_a,p_d;L_0,L_1,J)$ consist of a broken strip with index profile $(2)$, $(1,1)$, or $(1,0,1)$. In a neighborhood of $M$, $\bms(p_a,p_d;L_0,L_1,J)$ has the structure of a $C^0$-manifold with boundary $M$, with that characterization coming from a codimension-$1$ $\delta$-structure in the case of index profile $(1,0,1)$.
\end{thm}

Again, the proof of this theorem will appear in Appendix~\ref{sec:gluing}.

% *******************
\section{Tangle Complexes}
\label{sec:tangle-alg}

We organize the intersection points of a Lagrangian tangle discussed in Section~\ref{sec:tangle} and the moduli spaces of $J$-holomorphic strips of Section~\ref{sec:moduli-space} into a triple of ``tangle complexes.''  Sections~\ref{ssec:interior-complex} and \ref{ssec:filtered} define the tangle complexes and their filtration, while Section~\ref{ssec:df-comb} analyzes our running examples and Section~\ref{ssec:les} describes how to relate the complexes by a long exact sequence.  Throughout this section, we take inspiration from the structures discussed in \cite{km:monopole-book} (see also \cite{bloom:morse-boundary}), which arise from examining Morse theory on a manifold with boundary on which the gradient vector field is tangent to the boundary.

Throughout this section, we fix $J \in \pacsstdreg(L_0,L_1)$ and a base path $\gamma \in \pspace(L_0,L_1)$ to be a constant path at an intersection point. We assume that $\pspace(L_0,L_1)$ is connected. For convenience, we use $\pipath$ to represent the group $\pi_1(\pspace(L_0,L_1), \gamma)$ and $\rng$ to represent the group ring $\ff_2[\pipath]$.

% **********
\subsection{The Stable, Unstable, and Boundary Complexes}
\label{ssec:interior-complex}

We begin by defining three graded $R$-modules associated to the tangle $(L_0,L_1)$.  Our notation is similar to that of Kronheimer and Mrowka \cite[\S22]{km:monopole-book}. 

We begin by defining some preliminary structures that will be combined to form the tangle complexes.  For each of $\bullet = u,s,\circ$, let $C^\bullet$ be the $R$-module freely generated by $\isxn^\bullet$, with $R$ acting on $C^\bullet$ by concatenation. The pre-differential maps between these spaces are defined using rigid horizontal and non-horizontal moduli spaces.  Define the pre-differentials at the boundary $\bdy^\bullet_\ast: C^\bullet \to C^\ast$, for $\bullet, \ast \in \{u,s\}$,  by
\[\bdy^\bullet_\ast(p_a,[w]) = \sum_{p_b \in \isxn^\ast} \sum_{\substack{[u] \in \msb(p_a,p_b) \\ \dim \msb(p_a,p_b) = 0}} (p_b,[u \# w]).\]
The pre-differentials in the full tangle $\Bdy^\bullet_\ast: C^\bullet \to C^\ast$, for $\bullet \in \{u,\circ\}$ and $\ast \in \{s,\circ\}$, are given by
\[\Bdy^\bullet_\ast(p_a,[w]) = \sum_{p_b \in \isxn^\ast} \sum_{\substack{[u] \in \ms(p_a,p_b) \\ \dim \ms(p_a,p_b) = 0}} (p_b,[u \# w]).\]
These sums are finite due to the compactness of the defining moduli spaces.

The domains and codomains of the pre-differentials are summarized in the following diagram, with the maps coming from horizontal disks represented by dashed lines:
\vspace{-.35in}
\[
\begin{tikzcd}[column sep=3.5em,row sep=3em]
C^u
  \arrow[out=135,in=225,loop,left, dashed,"\bdy^u_u"']
  \arrow[rr, shift left=.7ex, dashed, "\bdy^u_s"]
  \arrow[rr, shift right=.7ex, swap, bend right=30, "\Bdy^u_s"]
  \arrow[dr, bend right=25, "\Bdy^u_\circ"']
&&
C^s
  \arrow[out=45,in=315,loop,right, dashed,"\bdy^s_s"]
  \arrow[ll, shift left=.7ex,dashed, "\bdy^s_u"]
\\
&
C^\circ
  \arrow[out=315,in=225,loop, "\Bdy^\circ_\circ"]
  \arrow[ur, bend right=25, "\Bdy^\circ_s"']
&
\end{tikzcd}
\]

We are now ready to combine the pre-differentials into three boundary maps.

\begin{defn} \label{defn:chain-complexes}
    The \dfn{stable complex} is defined by $\sC(L_0,L_1) = C^\circ \oplus C^s$ with differential
    \[\sdf = \begin{bmatrix} \Bdy^\circ_\circ & \Bdy^u_\circ \bdy^s_u \\ \Bdy^\circ_s & \bdy^s_s + \Bdy^u_s \bdy^s_u \end{bmatrix}.\]
    The \dfn{unstable complex} is defined by $\uC(L_0,L_1) = C^\circ \oplus C^u$ with differential   
    \[\udf = \begin{bmatrix} \Bdy^\circ_\circ & \Bdy^u_\circ \\ \bdy^s_u \Bdy^\circ_s & \bdy^u_u + \bdy^s_u \Bdy^u_s \end{bmatrix}.\]
    Finally, the \dfn{boundary complex} is defined by $\bC(L_0,L_1) = C^s \oplus C^u[1]$ with differential
    \[\bdf = \begin{bmatrix} \bdy^s_s & \bdy^u_s \\ \bdy^s_u & \bdy^u_u \end{bmatrix}.\]
    All of the complexes have the mod $2$ grading $|\cdot|$ defined in Section~\ref{ssec:3-gradings}. We will frequently drop the tangle $(L_0,L_1)$ from the notation when it is clear from the context.
\end{defn}

The boundary complex is simply the sum of the standard Floer complexes of the positive and negative boundaries of the tangle, thought of as Lagrangians in $\Sigma$:
\[\bC \simeq CF(L_0^+,L_1^+) \oplus CF(L_0^-,L_1^-).\]
In the boundary complex, we denote the projections to subspaces by $\check{\pi}: \bC \to \sC$ and $\hat{\pi}: \bC \to \uC$.  

\begin{thm} \label{thm:complexes}
    The maps $\sdf$, $\udf$, and $\bdf$ all square to $0$ and have degree $1$ with respect to the tangle grading. Hence, all of $(\sC,\sdf)$, $(\uC, \udf)$, and $(\bC, \bdf)$ are chain complexes over $R$.
\end{thm}

\begin{rem}\label{rem:KM-comparison-morse}
    Motivated by work of Kronheimer and Mrowka \cite{km:monopole-book} and of Bloom \cite{bloom:morse-boundary}, these complexes are meant to mimic the Morse theory of a function on a manifold $M$ with boundary $\partial M$ where the gradient field is parallel to the boundary.  In particular, parts of the complexes in Definition~\ref{defn:chain-complexes} correspond to ``stable'' critical points on the boundary where the gradient field on the interior flows towards the boundary, the ``unstable'' critical points on the boundary where the gradient field on the interior flows away from the boundary, and the full boundary complex, respectively. The homology of the stable complex computes $H(M)$, the homology of the unstable complex computes $H(M,\partial M)$, and the homology of the boundary complex computes $H(\partial M)$.
\end{rem}

The proof of Theorem~\ref{thm:complexes} relies on an algebraic understanding of the compactness and gluing theorems for moduli spaces of $J$-holomorphic disks.  The algebra of compactness and gluing is more complicated here than in most Morse-Floer theories, as the boundary of a one-dimensional moduli space does not necessarily consist of only pairs of rigid disks.  In fact, as we saw in Section~\ref{sec:moduli-space}, the boundary can also includes single disks and triples.  The following lemma translates the compactness and gluing results of Section~\ref{sec:moduli-space} into algebraic language.

\begin{lem}[Algebraic Compactness and Gluing] \label{lem:compactness-gluing-formula}
    The pre-differential maps satisfy
    \begin{align} 
        \Bdy^\circ_\circ \Bdy^\circ_\circ + \Bdy^u_\circ \bdy^s_u \Bdy^\circ_s &= 0, \label{eq:boo}\\
        \Bdy_s^\circ \Bdy^\circ_\circ + \bdy^s_s \Bdy^\circ_s + \Bdy^u_s \bdy^s_u \Bdy^\circ_s &= 0, \label{eq:bos} \\
        \Bdy^\circ_\circ \Bdy^u_\circ + \Bdy^u_\circ \bdy^u_u + \Bdy^u_\circ \bdy^s_u \Bdy^u_s &= 0, \label{eq:buo} \\
        \bdy^u_s + \bdy^\circ_s \Bdy^u_\circ + \bdy^s_s \Bdy^u_s + \Bdy^u_s \bdy^u_u + \Bdy^u_s \bdy^s_u \Bdy^u_s &= 0. \label{eq:bus}
    \end{align}
\end{lem}

\begin{proof}
    The framework of the proof is standard:  the compactness (Theorem~\ref{thm:compact}) and gluing (Theorem~\ref{thm:gluing}) theorems, when combined with the transversality result (Proposition~\ref{prop:regular-J}), lead us to an analysis of the ends of one-dimensional (index $2$) moduli spaces.  Each term in the formulae \eqref{eq:boo} -- \eqref{eq:bus} corresponds to an end of a one-dimensional moduli space, and these terms are paired up as the boundary of $1$-dimensional manifolds.

    As an initial step, Proposition~\ref{prop:horiz-index} implies that all $J$-holomorphic strips that contribute to a pre-differential map have index $1$ with respect to the full tangle except for the strips that define $\bdy^s_u$ (which have index $0$) and $b^u_s$ (which have index $2$). We also recall from Lemma~\ref{lem:disk-ends} that non-horizontal disks can only start at unstable or interior intersection points and can only end at stable or interior intersection points. 

    We first examine Equation~\eqref{eq:boo}. Consider a $1$-dimensional moduli space $\ms(p_a,p_d)$ with $p_a,p_d \in \isxni$;\footnote{We abuse notation in this proof by referring to elements of $\isxn$ and its subsets solely using intersection points, rather than pairs of intersection points and capping paths. The capping paths and their concatenations with homotopy classes of disks all naturally fall into line.} we consider all possible broken strips at its boundary, following the different index profiles listed in Theorem~\ref{thm:compact}. The fact that the starting and ending points are both interior prevent any broken disks of index profile $(2)$ in the boundary.  Next, consider a boundary point of $\ms(p_a,p_d)$ consisting of a broken strip of the form $(u_-,u_+)$ with index profile $(1,1)$. Since $p_a,p_d \in \isxni$, both strips must be non-horizontal. The strip $u_-$ must end at $p_b \in \isxns \cup \isxni$.  Since $u_+$ cannot start at a stable intersection point, we must have $p_b \in \isxni$.  Thus, we conclude that such a boundary point contributes to $\Bdy^\circ_\circ \Bdy^\circ_\circ$. Conversely, by Theorem~\ref{thm:gluing}, any contribution to $\Bdy^\circ_\circ \Bdy^\circ_\circ$ comes from a broken disk of this form, so we have accounted for the first term in Equation~\eqref{eq:boo}.

    Finally, consider a boundary point of $\ms(p_a,p_d)$ consisting of a broken strip of the form $(u_-,u_0,u_+)$ with index profile $(1,0,1)$.  Since, as noted above, the index $0$ strip $u_0$ must start at $p_b \in \isxns$ and end at $p_c \in \isxnu$, we see that this boundary point contributes to $\Bdy^u_\circ \bdy^s_u \Bdy^\circ_s$.  Again, the converse holds by gluing, so we have accounted for the second, and last, term in Equation~\eqref{eq:boo}.

    Next, we prove that Equation~\eqref{eq:bos} holds. Consider a $1$-dimensional moduli space $\ms(p_a,p_d)$ with $p_a \in \isxni$ and $p_d \in \isxns$.  Again, the nature of the endpoints prevents a boundary point with index profile $(2)$.  For a boundary point $(u_-,u_+)$ of index profile $(1,1)$, there are two possibilities:
    \begin{enumerate}
    \item The disk $u_-$ ends at $p_b \in \isxni$.  It follows that $u_-$ contributes to $\Bdy_\circ^\circ$, while $u_+$ must contribute to $\Bdy_s^\circ$. Thus, we have accounted for the first term in Equation~\eqref{eq:bos}.
    \item The disk $u_-$ ends at $p_c \in \isxns$.  It follows that $u_-$ contributes to $\Bdy_s^\circ$, while $u_+$ must contribute to $\bdy_s^s$, as horizontal disks are the only ones that both begin and end at a stable intersection point. Thus, we have accounted for the second term in Equation~\eqref{eq:bos}.
    \end{enumerate}
    For a boundary point $(u_-,u_0,u_+)$ of index profile $(1,0,1)$, we once again have that $u_0$ must start at $p_c \in \isxns$ and end at $p_d \in \isxnu$.  It follows that $u_-$ must contribute to $\Bdy^\circ_s$.  Since $u_+$ has index $1$, it contributes to $\Bdy^u_s$ rather than $\bdy^u_s$.  In all, this type of boundary point fully accounts for the last term in Equation~\eqref{eq:bos}.  As before, the fact that any contribution to the terms in Equation~\eqref{eq:bos} comes from a boundary point of a $1$-dimensional moduli space holds by gluing.

    The proof of Equation~\eqref{eq:buo} follows from an entirely similar argument.

    Finally, we turn to Equation~\eqref{eq:bus}.  Consider a $1$-dimensional moduli space $\ms(p_a,p_d)$ with $p_a \in \isxnu$ and $p_d \in \isxns$.  This time, a boundary point of index profile $(2)$ is possible, and it must be a horizontal strip from an unstable to a stable intersection point.  Such strips constitute the term $\bdy^u_s$. The description of the other terms in Equation~\eqref{eq:bus} using the ends of $\ms(p_a,p_d)$ follows the same style of argument as in prior cases.
\end{proof}

The formulae in Lemma~\ref{lem:compactness-gluing-formula} correspond to those in Lemma 22.1.5 in \cite{km:monopole-book}.  In fact, with these formulae in hand, the remainder of the algebra in this section follows directly from the work in \cite[\S22]{km:monopole-book}.

\begin{proof}[Proof of Theorem~\ref{thm:complexes}]
    The proof that the boundary differential squares to zero comes from the aforementioned fact that the boundary complex is the standard Floer complex for a pair of weakly exact Lagrangians in $\Sigma$ \cite{floer:lagr}. The proof that the stable and unstable differentials square to zero follows directly from the fact that $\bdf^2=0$, Lemma~\ref{lem:compactness-gluing-formula}, and the algebraic work in the proof of Proposition 22.1.4 in \cite{km:monopole-book}.

    The fact that the differentials have degree $1$ is a well-known argument about orientations along the boundary of a $J$-holomorphic disk.  The precise statement appears in \cite[Corollary 4.13]{robbin-salamon:maslov}:  for a disk $u \in \ms(p_a,p_b)$, the change in the orientation induced by $T_{p_a}L_0 \oplus T_{p_a}L_1$ to that induced by $T_{p_b}L_0 \oplus T_{p_b}L_1$ is given by the Maslov index of $u$ reduced modulo $2$.
\end{proof}

% *********
\subsection{Filtrations}
\label{ssec:filtered}

The complexes defined in the previous section carry an additional structure, namely a filtration by action.  Recall that since we have chosen a base path $\gamma$ for $\pspace(L_0,L_1)$, we obtain a well-defined action $\action$ on the generators of the complexes. In particular, note that if $(p_b,[w \# u])$ is a term in $\df (p_a,[w])$ (for any of the differentials) given by a $J$-holomorphic strip $u$, then 
\begin{equation} \label{eq:action-diff}
    \action(p_a) - \action(p_b) = \int u^*\omega.
\end{equation}

A straightforward way to formalize the filtration requires us to work over a field rather than the ring $\rng$.  We achieve this in one of two ways:  either we ignore the action of $\pipath$ and let the chain complexes be (possibly) infinitely generated over $\ff_2$, or we apply a forgetful map to the complexes that strips out the capping paths from the generators, leaving only intersection points.

Following \cite{usher:boundary-depth}, define a \dfn{filtered chain complex} (of finite type) $(C,\df)$ to be a finite-dimensional chain complex over a field $\ff$ together with a collection of subcomplexes $C^\lambda$ for all $\lambda \in \rr$ so that the following hold:
\begin{enumerate}
\item For any $\lambda < \mu$, $C^\lambda \subset C^\mu$.
\item $\bigcup_{\lambda \in \rr} C^\lambda = C$ and $\bigcap_{\lambda \in \rr} C^\lambda = \emptyset$.
\item For any $\mu \in \rr$, $\df C^\mu \subset \bigcup_{\lambda \leq \mu} C^\lambda$.
\end{enumerate}  

A \dfn{$c$-filtered map} is a map $f: C \to D$ between filtered chain complexes that satisfies $f(C^\lambda) \subset D^{\lambda+c}$. When $c=0$, we simply use the term ``filtered map'' and when $c>0$, we use the term ``strictly filtered map.''  The term filtered map may be applied to chain maps, homotopies, or even for maps like the pre-differentials $b$ and $B$ that do not, by themselves, enjoy nice algebraic properties.  

In this framework, we extend Theorem~\ref{thm:complexes} as follows, using the fact that holomorphic disks have positive symplectic area to show that the pre-differentials are all strictly filtered maps, and hence the same is true for the differentials.

\begin{cor} \label{cor:complexes}
    All of $(\bC, \bdf)$, $(\sC, \sdf)$, and $(\uC, \udf)$ are filtered chain complexes.
\end{cor}

% **********
\subsection{$(2+2)$-Dimensional Computations}
\label{ssec:df-comb}

When $\Sigma$ is a surface, it is possible to compute the boundary complex combinatorially as in \cite{dsrs:lunes} or \cite{seidel:fukaya}.   In particular, we may redefine the differential using immersions of a disk rather than $J$-holomorphic maps on strips.  Let $\dd^+ = \{z \in \cc\;:\; |z| \leq 1, \im z \geq 0\}$.  Define a \dfn{lune} from $x$ to $y$ to be a smooth orientation-preserving immersion $u: \dd^+ \to \Sigma$ with $u(\dd^+ \cap \rr) \subset \partial L_0$, $u(\dd^+ \cap S^1) \subset \partial L_1$, $u(-1) = x$, and $u(1) = y$. Finally, declare two lunes to be equivalent if they differ by an orientation-preserving reparametrization that fixes $\pm 1$, and denote by $\msl(p_a,p_b)$ the set of lunes from $p_a$ to $p_b$ modulo reparametrization.  Da Silva, Robbin, and Salamon prove that $\msl(p_a,p_b)$ may be captured combinatorially \cite[Theorems 6.7, 6.8]{dsrs:lunes} and is bijective with $\msb(p_a,p_b)$ \cite[Theorem 12.1]{dsrs:lunes}.  In particular, the boundary differential $\bdf$ may be computed combinatorially. We further require the maps $i_*: \pi_1(\pspace(L^\pm_0,L^\pm_1), \gamma) \to \pipath$ induced by inclusion at either end to be isomorphisms. We shall use these combinatorics in examples below.

\begin{rem} \label{rem:link-tangle-areas3}
    Recall from Remarks~\ref{rem:link-tangle-areas} and \ref{rem:link-tangle-areas2} that the actions referenced in the computations below actually differ from the areas in the diagrams of $(L_0^\pm, L_1^\pm)$ by an arbitrarily small $\epsilon>0$.  We suppress this difference below, and note that the area inequalities derived remain valid.
\end{rem}

\begin{ex} \label{ex:basic-slice-df}
    Continuing Example~\ref{ex:basic}, we recall from Example~\ref{ex:basic-verify} that  $\pipath$ is trivial.  Thus, each intersection point has a unique capping path up to homotopy, and we suppress capping paths in the notation.
    
    We use the central disks in Figure~\ref{fig:basic-ex} to compute that
    \[\bdf p_a^\pm = p_b^\pm.\]
    It follows that $H(\bC)$ vanishes. From Equation~\eqref{eq:action-diff}, we see, once again, that the action differences are
    \[\action(p^\pm_a) - \action(p^\pm_b) = A^\pm.\]
\end{ex}

\begin{ex} \label{ex:torus-slice-df}
    Continuing Example~\ref{ex:torus-link}, we once again have that $\pipath$ is trivial. The negative slice of the tangle in Figure~\ref{fig:torus-ex}(a) has trivial differential, while the positive slice has differential given by
    \[\bdf p_a^+ = p_b^+ = \bdf p_c^+.\]
    Thus, we have $H(\bC) = \langle [p_a^+ + p_c^+], [p_a^-] \rangle$.
\end{ex}

\begin{ex} \label{ex:exact-df}
    Continuing Example~\ref{ex:exact}, recall that $\pi_1(\pspace(\ell_0,\ell_1), \gamma) \simeq \pipath \simeq \zz$. Since the boundaries in this case are combinatorially identical, we make computations only at the positive end.
    
    Let $p_b^+$ be the base path, and let $w$ be a generator for $\pipath$ that runs counterclockwise.  Choosing a capping path $u_a$ for $p_a^+$ that also runs counterclockwise, we see that the generators of $\bC$ as an $\ff_2$ vector space are $\{(p_a^+, [w^n \# u_a]), (p_b^+, [w^n]) \}_{n \in \zz}$; as an $R$-module, we may simply write the generators as $p_a^+$ and $p_b^+$.
    
    The two disks between the slices yield two terms in the differential of $(p_a^+,[u_a])$:
    \[\bdf(p_a^+,[u_a]) = (1+[w]) \cdot (p_b^+, [\gamma]).\]
    It follows that, as an $R$-module, 
    \[H(\bC) = \langle [p_b^+] \rangle /(1+[w])[p_b^+].\]

    Note that the use of group ring coefficients in this case is essential for later computations; had we restricted ourselves to $\ff_2$ coefficients, we would not have sufficient information to draw interesting geometric conclusions.
\end{ex}

% **********
\subsection{A Long Exact Sequence}
\label{ssec:les}

Given the analogy between the stable, unstable, and boundary complexes with $H(M)$, $H(M,\partial M)$ and $H(\partial M)$, respectively, it is unsurprising that there is a long exact sequence relating the complexes that mirrors the long exact sequence of a pair.

\begin{thm} \label{thm:les}
    There is a long exact sequence 
    \[ \begin{tikzcd}
    \cdots \ar[r] & H_k(\bC,\bdf) \ar[r, "j_*"] & H_k(\sC, \sdf) \ar[r, "k_*"] & H_k(\uC,\udf) \ar[r,"\delta_*"] & \cdots
    \end{tikzcd}.
    \]
    The maps are given at the chain level by
    \[j = \begin{bmatrix}0 & \Bdy^u_\circ \\ \bbid & \Bdy^u_s \end{bmatrix}, \quad k = \begin{bmatrix} \bbid & 0 \\ 0 & \bdy^s_u \end{bmatrix}, \quad \delta = \begin{bmatrix} \Bdy^\circ_s & \Bdy^u_s \\ 0 & \bbid \end{bmatrix}.\]
\end{thm}

The proof is entirely analogous to the proof of Proposition 22.2.1 in \cite{km:monopole-book}, but we sketch the proof here in the case that $C^\circ = 0$ since we will need to refer to some of the maps later when promoting the long exact sequence to persistence modules in Section~\ref{ssec:persistent}.

\begin{proof}[Sketch of Proof of Theorem~\ref{thm:les}]
The idea of the proof is to start with the long exact sequence of the cone of $\delta: \uC \to \bC$, and then to show that the cone is chain homotopy equivalent to $\sC$; the desired long exact sequence is the result.

More precisely, consider the long exact sequence of $\cone(\delta)$:
\begin{equation} \label{eq:les-cone}
\begin{tikzcd}
 \cdots \ar[r] & H(\bC) \ar[r] & H(\cone(\delta)) \ar[r] & H(\uC) \ar[r, "{[1]}"] & \cdots 
\end{tikzcd}.
\end{equation}
We claim that $\cone(\delta) $ is chain homotopy equivalent to $\sC$.  First, writing the underlying chain complex for the cone as $(C^\circ \oplus C^u)[1] \oplus (C^s \oplus C^u)$, we define chain maps $i: \sC \to \cone(\delta)$ and $p:\cone(\delta) \to \sC$ by
\begin{equation} \label{eq:les-ip}
i(x,y) = (x,\bdy^s_u(y),y,0) \quad \quad p(x,y,z,w) = (x-\Bdy^u_\circ (w), z-\Bdy^u_s(w)).
\end{equation}
It is straightforward to verify that $pi = \bbid_{\sC}$, while $ip - \bbid_{\cone(\bbid \oplus \phi)} = K \df + \df K$ for the chain homotopy $K: \cone(\delta) \to \sC$ given by 
\begin{equation} \label{eq:les-H}
    K(x,y,z) = (0,w,0,0).
\end{equation}
Replace $H(\cone(\delta))$ by $H(\sC)$ in the long exact sequence \eqref{eq:les-cone}; the maps claimed in the theorem follow from tracing through the chain homotopy equivalence.
\end{proof}

The long exact sequence in Theorem~\ref{thm:les} may be combined with the combinatorial computations of the boundary complex in Section~\ref{ssec:df-comb} to determine the stable and unstable complexes in the examples introduced above.

\begin{ex} \label{ex:basic-slice-homology}
    We compute the chain complexes for the fundamental example in Figure~\ref{fig:basic-ex}. In this example, we will see how the long exact sequence in Theorem~\ref{thm:les} can turn information at the boundary into information about disks in the cobordism by determining the map $\Bdy^u_s$.
    
    First, recall that Example~\ref{ex:basic-slice-df} shows that $H(\bC)$ vanishes. Thus, since we assume that there are no interior intersection points, Theorem~\ref{thm:les} implies that $\bdy_u^s$ induces an isomorphism $H(\sC) \stackrel{\sim}{\to} H(\uC)$. Recall that $\uC$ is generated by $p_a^+$ and $p_b^-$, while $\sC$ is generated by $p_a^-$ and $p_b^+$.

    Since $\bdy^s_u p_b^+ = 0 = \bdy^s_s p_b^+$, we see that $p_b^+$ is a cycle in $\sC$.  Further, the facts that $\bdy^s_u p_b^+ = 0$ and that $\bdy^s_u$ induces an isomorphism (and, in particular, is injective on homology) imply that $[p_b^+] = 0$ in $H(\sC)$. Thus, we see that 
    \begin{equation} \label{eq:basic-slice-phi-a2}
        p_b^+ = \sdf p_a^- = \Bdy^u_s(p_b^-).
    \end{equation}

    The computation above shows that $H(\sC) = 0$, and hence that $H(\uC) = 0$.  A short computation using Equation~\eqref{eq:basic-slice-phi-a2} shows that $\udf p_b^- = 0$, and hence that 
    \[p_b^- = \udf p_a^+ = \bdy^s_u \Bdy^u_s(p_a^+).\]
    In particular, we see that 
    \begin{equation} \label{eq:basic-slice-phi-a1}
        \Bdy^u_s(p_a^+) = p_a^- + \alpha p_b^+
    \end{equation} 
    for $\alpha \in \ff_2$.

    Since $\Bdy^u_s$ is a strictly filtered map, Equations~\eqref{eq:basic-slice-phi-a2} and \eqref{eq:basic-slice-phi-a1} imply that $\action(p_a^+) > \action(p_a^-)$ and that $\action(p_b^+) < \action(p_b^-)$.  It follows that
    \begin{equation*}
        A^- = \action(p_a^-, p_b^-) < \action(p_a^+, p_b^+) = A^+,
    \end{equation*}
    as claimed in Example~\ref{ex:basic}.
\end{ex}

\begin{rem} \label{rem:basic-disk-exist-from-alg}
    The algebra performed to show that $\Bdy^u_s$ is nontrivial in the example above implies the existence of two holomorphic strips in the Lagrangian tangle link.  In particular, since $\Bdy^u_s(p_a^+)$ contains the term $p_a^-$, there is a holomorphic strip in the tangle link that starts at $p_a^+$ and ends at $p_a^-$.  Further, since $\Bdy^u_s(p_b^-) = p_b^+$, there is a holomorphic strip in the tangle link that starts at $p_b^-$ and ends at $p_b^+$.
\end{rem}

\begin{ex} \label{ex:torus-homology}
    Our next example continues our analysis of the Lagragian cobordism link in Figure~\ref{fig:torus-ex}.  Once again, the long exact sequence in Theorem~\ref{thm:les} will turn information at the boundary into information about disks in the cobordism.  This time an understanding of the morphisms in the long exact sequence will uncover information about the map $\Bdy^u_s$.
    
    Recall from Example~\ref{ex:torus-slice-df} that $H(\bC)$ is generated by $[p_a^+ + p_c^+]$ and $[p_a^-]$.  Note that $\uC$ is generated by $p_c^+$, so  $H(\uC)$ is generated by $[p_c^+]$.  At the chain level, we compute the connecting homomorphism to be 
    \[\delta p_c^+ = p_c^+ + \Bdy^u_s(p_c^+).\]
    Writing $\partial_* [p_c^+] = \alpha[p_a^+ + p_c^+] + \beta[p_a^-]$ in terms of the basis for $H(\bC)$, we see that we must have 
    \[\Bdy^u_s(p_c^+) = p_a^+ + \beta p_a^-.\]
    Since $\Bdy^u_s$ is a strictly filtered map, it follows that
    \begin{equation*}
        B^+ = \action(p_a^+) < \action(p_c^+) = A^+,
    \end{equation*}
    as claimed in Example~\ref{ex:torus-link}.
\end{ex}

\begin{ex} \label{ex:exact-homology}
To finish our examination of Example~\ref{ex:exact}, we use the long exact sequence in a somewhat different way than above by working at the chain level.  For convenience, we suppress the base paths from the notation for generators, but still think of the chain complexes as $\rng$-modules. As noted in Example~\ref{ex:exact-df}, the boundary complex is generated as an $\rng$-module by $p_a^\pm$ and $p_b^\pm$, where $R = \ff_2[w]$.  Further, we have
\begin{align*}
    \uC &= \langle p_a^+, p_b^- \rangle, \\ 
    \sC &= \langle p_a^-, p_b^+ \rangle.
\end{align*}

The key step in this example is to compute the pre-differential $\Bdy^u_s$ on the generators of $\uC$.  To do so, write
\begin{align*}
    \Bdy^u_s(p_a^+) &= \alpha_1 p_a^- + \beta_1 p_b^+, \\
    \Bdy^u_s(p_b^-) &= \alpha_2 p_a^- + \beta_2 p_b^+.
\end{align*}
According to Theorem~\ref{thm:les}, the connecting homomorphism comes from a chain map $\delta: \uC \to \bC$ given by $\delta(x) = x + \Bdy^u_s(x)$. Since $\bdy^u_u = 0$, we see that $\udf = \bdy^s_u\Bdy^u_s$.  Computing $\delta \udf(p_a^+) = \sdf \delta(p_a^+)$ and looking at the coefficient of $p_b^+$ yields the relation
\[\alpha_1 \beta_2 (1+w) = 1+w.\]
Since $\rng$ is an integral domain, we obtain $\alpha_1 \neq 0 \neq \beta_2$.\footnote{We also obtain $\alpha_2=0$ from the coefficient of $p_a^-$, but this is immaterial for the main thrust of the computation.}  It follows that there is a $J$-holomorphic disk from $p_a^+$ to $p_a^-$ and a $J$-holomorphic disk from $p_b^-$ to $p_b^+$.  In particular, we see that $\action(p_a^+) > \action (p_a^-)$ and $\action(p_b^-) > \action(p_b^+)$. As $A^\pm = \action(p_a^\pm) - \action(p_b^\pm)$, we obtain the desired inequality $A^+ > A^-$.
\end{ex}

% *******************
\section{Persistence Modules}
\label{sec:persistent}

To organize geometric information about Lagrangian cobordism links, we need to incorporate action measurements into the algebraic structures defined in the previous section.  Theorem~\ref{thm:complexes} already showed that the tangle complexes are filtered.  In this section, we use the language of persistence modules to capture and apply the filtration data. As we shall see, it is important to work over a field for this theory, so we either assume that $\pipath$ is trivial or that the theory in the previous section has been reworked to ignore base paths, with coefficients reduced from $\rng$ to $\ff_2$.

We begin with a brief recollection of the fundamentals of persistence modules in Section~\ref{ssec:persistent}, followed by a closer examination of long exact sequences in Section~\ref{ssec:persistent-les}.  We then apply these tools to the unlinking energy in Section~\ref{ssec:unlinking-energy}.

% **********
\subsection{Persistence Modules}
\label{ssec:persistent}

Although the initial applications of persistent homology lie in the realm of topological data analysis, the persistence module toolbox is rapidly growing in its applications to Floer theory \cite{prsz:persistence, usher:boundary-depth, uz:persistent-floer}. In this paper, we only need the elementary theory. We follow the presentation and conventions of \cite{prsz:persistence} in this background section. 

% *****
\subsubsection{Persistence Modules}
\label{sssec:persistence-module}

We begin with an abstract definition, but will rapidly make the presentation more concrete. Following \cite{prsz:persistence}, a \dfn{persistence module} (of finite type) is a pair $(V, \iota)$, where $V$ is a collection of finite-dimensional vector spaces $V_t$ over a fixed field $\ff$ for $t \in \rr$ and $\iota$ is a collection of linear maps $\iota_{s,t}: V_s \to V_t$ for $s \leq t$, that satisfy the following:
\begin{description}
\item[Persistence] For any $r \leq s \leq t$, we have $\iota_{s,t} \circ \iota_{r,s} = \iota_{r,t}$.
\item[Finite-Type I] For all but finitely many $t \in \rr$, there is a neighborhood $U$ of $t$ so that for any $r < s$ in $U$, $\iota_{r,s}$ is an isomorphism.
\item[Finite-Type II] There exists an $s_- \in \rr$ so that $V_r = 0$ for all $r \leq s_-$.
\item[Semi-Continuity] For all $t \in \rr$ and for all $s \leq t$ sufficiently close to $t$, $\iota_{s,t}$ is an isomorphism.
\end{description}
Note that the Finite Type I condition yields an analogue of the Finite Type II condition at $+\infty$:  there exists $s_+ \in \rr$ so that if $t \geq s_+$, then $V_t \simeq V_{s_+}$. Define a \dfn{persistence submodule} $(W,\iota')$ of $(V,\iota)$ to be a collection of subspaces $W_t \subset V_t$ and a collection of linear maps with $\iota'_{s,t} = \iota_{s,t}|_{W_s}$, where $\iota_{s,t}|_{W_s}$ has image in $W_t$.  

The fundamental example of a persistence module is the \dfn{interval module} $\ff(a,b]$. For an interval $(a,b]$ with $-\infty < a < b \leq +\infty$, define  $\ff(a,b]$ by 
\[\ff(a,b]_t = \begin{cases} \ff & a < t \leq b \\ 0 & \text{otherwise} \end{cases}, \quad \text{and} \quad \iota_{s,t} = \begin{cases} \bbid & a < s \leq t \leq b \\ 0 & \text{otherwise} \end{cases}.\]

Given a persistence module $(V,\iota)$, we define its \dfn{shift by $\boldsymbol{\delta}$} to be the module $(V[\delta], \iota[\delta])$ with $V[\delta]_t = V_{t+\delta}$ and $\iota[\delta]_{s,t} = \iota_{s+\delta, t+\delta}$. 

Filtered chain complexes naturally yield persistence modules. It is straightforward to check that if $(C, \df)$ is a filtered chain complex, then $(H(C,\df), i)$ is a persistence module with $H(C, \df)_t = H(C^t, \df^t)$ and $i$ the collection of maps induced by inclusion.  We call this the \dfn{homological persistence module} induced from a filtered complex.  

We may conclude from Corollary~\ref{cor:complexes} that the tangle complexes introduced in Section~\ref{sec:tangle-alg} yield persistence modules.

\begin{prop} \label{prop:tangle-persistence}
    Given a cobordism link $(L_0, L_1)$ satisfying the standing assumptions, the tangle complexes induce homological persistence modules
    \[H(\bC, \bdy), H(\sC,\sdf), \text{and } H(\uC, \udf),\]
    with persistence maps induced by inclusion.
\end{prop}

% *****
\subsubsection{Morphisms of Persistence Modules}
\label{sssec:persistence-morphism}

Returning to the abstract setup, we define a \dfn{morphism $\psi: (V,\iota) \to (V', \iota')$ of persistence modules} to be a collection of linear maps $\psi_t: V_t \to V'_t$ for all $t \in \rr$ so that for all $s \leq t$,
\[\psi_t \iota_{s,t} = \iota'_{s,t} \psi_s.\]

It is straightforward to check that a filtered chain map $f: C \to D$ induces a morphism $f_*: H(C) \to H(D)$ on the associated persistence modules. Further, if $f$ is $c$-filtered, the induced map on homology yields a persistence module morphism $f_*: H(C) \to H(D)[c]$. Finally, we state a lemma about filtered chain homotopy equivalences for later use.

\begin{lem} \label{lem:filtered-homotopy}
    Suppose that $f: C \to D$ is a filtered chain map with filtered homotopy inverse $g: D \to C$, where the chain homotopies $H$ between $gf$ and $\bbid_C$ as well as $K$ between $fg$ and $\bbid_D$ are themselves filtered.  There is an isomorphism of persistence modules $f_*: H(C) \to H(D)$ with inverse $g_*$.
\end{lem}

The proof comes down to the fact that if $p_a$ is a cycle in $C^\lambda$, then $gf(p_a)$ differs from $p_a$ by a boundary $\df_CH(p_a)$, which is in $C^\lambda$ since $\df_C$ and $H$ are filtered maps.  An effectively identical proof works in the other direction.

% *****
\subsubsection{Barcodes and Normal Forms}
\label{sssec:barcodes}

A key feature of persistence modules is that they have a unique normal form composed of direct sums of interval persistence modules.  Continuing to follow \cite{prsz:persistence},  we  say that a \dfn{barcode} (of finite type) is a finite multiset of intervals $\bcode = \{(I_k,m_k)\}_{k=1}^N$, with $I_k$ of the form $(a,b]$ or $(a,+\infty]$, $I_k \neq I_l$ for $k \neq l$, and $m_k$ the multiplicity of $I_k$.  

\begin{thm}[Normal Form] \label{thm:normal-form}
    For any persistence module $(V, \iota)$, there exists a unique barcode $\bcode$ so that $(V,\iota)$ is isomorphic to the persistence module
    \[\bigoplus_{k=1}^N \ff(I_k)^{m_k}.\]
\end{thm}

In the setting of filtered complexes, this theorem goes back to Barannikov \cite{barannikov}, who showed that every finitely generated filtered complex has a basis $\{a_i, b_i, c_j\}$ for $i=1, \ldots, m$ and $j=1, \ldots, n$  with $\partial a_i = b_i$ and $\partial c_j = 0$.

There are a variety of measurements of persistence modules that one can make using barcodes.  Of particular interest in this paper is the following: 

\begin{defn}[{\cite[\S4.2]{prsz:persistence}}] \label{defn:boundary-depth}
    The \dfn{boundary depth} $\beta (V, \iota)$ of a persistence module is the length of the longest finite bar in $\bcode(V, \iota)$.  If there are no finite bars in $\bcode(V, \iota)$, we define $\beta(V,\iota) = 0$.
\end{defn}

\begin{rem} \label{rem:bd-defns}
    The definition of the boundary depth in \cite{usher:boundary-depth} is based on filtered complexes rather than persistence modules:
    \[\beta(C,\df) = \inf \bigl\{\alpha \geq 0 \,:\; \forall \lambda, \im \df \cap C^\lambda \subset \df(C^{\lambda+\alpha}) \bigr\}.\]
    That this definition and Definition~\ref{defn:boundary-depth} for the homology persistence module associated to a filtered complex are the same is a straightforward exercise using Barranikov's theorem.
\end{rem}

% **********
\subsection{Long Exact Sequences of Persistence Modules}
\label{ssec:persistent-les}

A morphism $\psi: (V,\iota) \to (V', \iota')$ of persistence modules yields persistence submodules $(\ker \psi, \iota|_{\ker \psi})$ and $(\im \psi, \iota'|_{\im \psi})$, defined as expected. Thus, we may define a sequence of persistence modules and morphisms \[
\begin{tikzcd}
\cdots \ar[r] & (V_1, \iota_1) \ar[r,"\psi_1"] & (V_2, \iota_2) \ar[r, "\psi_2"] &(V_3, \iota_3) \ar[r]& \cdots
\end{tikzcd}.
\] to be \dfn{exact} at $(V_2,\iota_2)$ if $\im \psi_1 = \ker \psi_2$ as persistence modules.

We begin with a generalization of a foundational homological construction of persistence modules. The following lemma is essentially the content of \cite{vpy:persistent-les}, which proved several special cases in a slightly different language.

\begin{lem} \label{lem:persistent-les}
    A short exact sequence of filtered chain complexes induces a long exact sequence of homological persistence modules.
\end{lem}

\begin{proof}
    A short exact sequence of filtered chain complexes
    \[ \begin{tikzcd}
    0 \ar[r] & (A,\df_A) \ar[r, "\alpha"] & (B, \df_B) \ar[r, "\beta"] & (C,\df_C) \ar[r] & 0
    \end{tikzcd}.
    \]
    yields a short exact sequence at every filtration level.   Naturality under inclusion of the associated long exact sequences then yields the following commutative diagram for any $s \leq t$:
    \[ \begin{tikzcd}
    \cdots \ar[r] & H_k(A^s) \ar[r, "\alpha_*"] \ar[d,"i^A_{s,t}"] & H_k(B^s) \ar[r, "\beta_*"] \ar[d,"i^B_{s,t}"] & H_k(C^s) \ar[r, "\df_*"] \ar[d,"i^C_{s,t}"] & \cdots\\
    \cdots \ar[r] & H_k(A^t) \ar[r, "\alpha_*"]  & H_k(B^t) \ar[r, "\beta_*"]  & H_k(C^t)  \ar[r, "\df_*"] & \cdots
    \end{tikzcd}.
    \]
    The commutativity of this diagram is precisely the condition that the maps $\alpha_*$, $\beta_*$, and $\df_*$ are morphisms of homological persistence modules.
\end{proof}

We immediately upgrade Theorem~\ref{thm:les} from a long exact sequence of homology groups to a long exact sequence of persistence modules.

\begin{cor} \label{cor:tangle-persistent-les}
    There is a long exact sequence of persistence modules
    \[ \begin{tikzcd}
    \cdots \ar[r] & H_k(\bC,\bdf) \ar[r, "j_*"] & H_k(\sC, \sdf) \ar[r, "p_*"] & H_k(\uC,\udf) \ar[r,"\partial_*"] & \cdots
    \end{tikzcd}.
    \]
\end{cor}

The proof follows from that of Theorem~\ref{thm:les} after noting that the chain maps in Equation~\eqref{eq:les-ip} and the chain homotopies in Equation~\eqref{eq:les-H} are filtered, and then applying Lemma~\ref{lem:filtered-homotopy} to replace $H(\cone(\delta))$ by $H(\sC)$ as persistence modules in the long exact sequence \eqref{eq:les-cone}.

\begin{ex} \label{ex:basic-slice-ph}
    In Example~\ref{ex:basic-slice-homology}, we computed that 
    \begin{align*}
    \bdf p_a^+ & = p_b^+, &  \udf p_a^+ &= p_b^-, & \sdf p_a^- &= p_b^+, \\
    \bdf p_a^- & = p_b^- .&& &&
    \end{align*}

   If we place the base path at $p_b^+$ and label the area of the disk from $p_a^+$ to $p_a^-$ by $P_a$ and the area of the disk from $p_b^-$ to $p_b^+$ by $P_b$, the calculations above show that, as persistence modules,
    \begin{align*}
        H(\uC) &= \ff_2[P_b, A^+), \\
        H(\bC) &= \ff_2[0,A^+) \oplus \ff_2[P_b, P_b + A^-), \\
        H(\sC) &= \ff_2[0,P_a+ A^-).
    \end{align*}
    See Figure~\ref{fig:basic-barcode}.

    \begin{figure}
\labellist
\small\hair 2pt
 \pinlabel {$H(\uC)$} [t] at 18 10
 \pinlabel {$H(\bC)$} [t] at 123 10
 \pinlabel {$H(\sC)$} [t] at 225 10
 \pinlabel {$A^+$} [r] at 11 91
 \pinlabel {$P_b$} [r] at 11 38
 \pinlabel {$A^+$} [r] at 108 91
 \pinlabel {$0$} [r] at 108 19
 \pinlabel {$P_b+A^-$} [l] at 136 72
 \pinlabel {$P_b$} [l] at 136 38
 \pinlabel {$P_a+A^-$} [l] at 231 62
 \pinlabel {$0$} [l] at 231 19
\endlabellist
    \centerline{\includegraphics{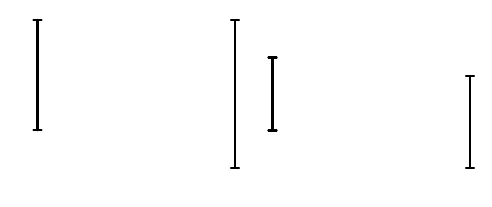}}
    \caption{The barcodes for the persistence modules $H(\uC)$, $H(\bC)$, and $H(\sC)$, respectively, associated to Example~\ref{ex:basic}.}
    \label{fig:basic-barcode}
    \end{figure}

    To see how this fits into the long exact sequence of Corollary~\ref{cor:tangle-persistent-les}, we first claim that the map $H(\sC) \to H(\uC)$ induced by $\bdf^s_u$ is trivial as a persistence module morphism. To see this, note that, at the chain level, we have $\bdf^s_u(p_a^-) = p_b^-$ while $\bdf^s_u(p_b^+) = 0$.  The generator $p_a^-$ never generates a nonzero homology class in $H(\sC)$, as it does not appear at all in levels below $\action(p_a^-)$ and is not a cycle in levels at or above $\action(p_a^-)$, thus proving the claim.

    It follows that the long exact sequence in Corollary~\ref{cor:tangle-persistent-les} is a short exact sequence 
    \[ \begin{tikzcd}
    0 \ar[r] & H(\uC,\udf) \ar[r, "\partial_*"] & H(\bC,\bdf) \ar[r, "j_*"] & H(\sC, \sdf) \ar[r] &  0
    \end{tikzcd}.
    \]
    This, in turn, is identified with a short exact sequence
    \[ \begin{tikzcd}[column sep = small]
    0 \ar[r] &  \ff_2[P_b, A^+) \ar[r] & \ff_2[0,A^+) \oplus \ff_2[P_b, P_b + A^-) \ar[r] & \ff_2[0,P_a+ A^-) \ar[r] &  0
    \end{tikzcd}.
    \]
    Note that this short exact sequence does not split, though it is not difficult to write down the kernel of $j_*$, check that it is isomorphic to the image of $\ff_2[P_b, A^+)$, and check that its quotient is isomorphic to $\ff_2[0,P_a+ A^-)$.
\end{ex}

\begin{ex} \label{ex:torus-ex-ph}
    In Example~\ref{ex:torus-homology}, we computed that
    \begin{align*}
        \bdf p_a^+ &= p_b^+, & \udf p_c^+ &= 0, & \sdf p_a^+ &= p_b^+, \\
        \bdf p_c^+ &= p_b^+, & & & \sdf p_a^- &= 0, \\
        \bdf p_a^- &= 0. &&&&
    \end{align*}

    If we place the base path at $p_b^+$, then the calculations above show that we have the following normal forms for the persistence modules associated to the tangles:
    \begin{align*}
        H(\uC) &= \ff_2[A^+, \infty), \\
        H(\bC) &= \ff_2[0,B^+) \oplus \ff_2[A^+,\infty) \oplus  \ff_2[\action(p_a^-),\infty),  \\
        H(\sC) &= \ff_2[0,B^+) \oplus \ff_2[\action(p_a^-),\infty).     
    \end{align*}
    See Figure~\ref{fig:torus-barcode}.

    \begin{figure}
    \labellist
\small\hair 2pt
 \pinlabel {$H(\uC)$} [t] at 17 10
 \pinlabel {$H(\bC)$} [t] at 118 10
 \pinlabel {$H(\sC)$} [t] at 222 10
 \pinlabel {$A^+$} [r] at 15 64
 \pinlabel {$A^+$} [r] at 108 64
 \pinlabel {$0$} [r] at 115 20
 \pinlabel {$B^+$} [r] at 117 45
 \pinlabel {$\action(a_1^-)$} [l] at 133 55
 \pinlabel {$0$} [r] at 211 20
 \pinlabel {$B^+$} [r] at 213 45
 \pinlabel {$\action(a_1^-)$} [l] at 230 55
\endlabellist
    \centerline{\includegraphics{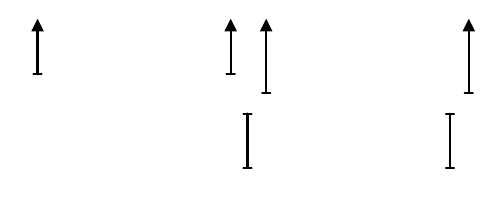}}
    \caption{The barcode for the persistence module associated to Example~\ref{ex:torus-link}. Note that the height of $\action(a_1^-)$ relative to the other measurements is indetermindate.}
    \label{fig:torus-barcode}
    \end{figure}

    Since $\bdf^s_u = 0$ at the chain level, the long exact sequence of Corollary~\ref{cor:tangle-persistent-les} becomes short exact as in the previous example.  This time, however, the short exact sequence splits.
\end{ex}

% *****
\subsection{Unlinking Energy and Boundary Depth}
\label{ssec:unlinking-energy}

We end the main part of the paper by asking how much energy is required to unlink the components of a Lagrangian tangle using a Hamiltonian isotopy.  For a manifold of the form $\Sigma \times \tbcc$, we say that a Hamiltonian function $H: [0,1] \times \Sigma \times \tbcc \to \rr$ is \dfn{boundary preserving} if $\frac{\partial H}{\partial x} = 0 = \frac{\partial H}{\partial y}$ along $\Sigma \times \partial \tbcc$; denote the set of bounded boundary preserving Hamiltonians by $\mathcal{H}(\Sigma \times \tbcc, \Sigma \times \partial \tbcc)$. Let $\Ham(\Sigma \times \tbcc, \Sigma \times \partial \tbcc)$ be the group of time-$1$ Hamiltonian diffeomorphisms generated by $\mathcal{H}(\Sigma \times \tbcc, \Sigma \times \partial \tbcc)$. The conditions on $H \in \mathcal{H}(\Sigma \times \tbcc,\Sigma \times \partial \tbcc)$ at the boundary have two consequences:
\begin{enumerate}
\item The Hamiltonian diffeomorphism $\phi_H^1$ induced by $H$ sends the boundary to itself and, further, preserves the fact that $L^\pm$ has $x$-coordinate zero.  Thus, the map $\phi_H^1$ preserves Lagrangian tangles.

\item The Hamiltonian $H$ restricts to Hamiltonians $h^\pm: [0,1] \times \Sigma^\pm \to \rr$, and hence induces a Hamiltonian isotopy of $L^\pm$, thought of as lying in $\Sigma$.
\end{enumerate}

We next turn to measurements of Hamiltonian diffeomorphisms.  Recall that the \dfn{oscillation} of a time dependent bounded Hamiltonian $H: [0,1] \times W  \to \rr$ is defined to be 
\[ \osc H = \int_0^1 \left(\max_W H(t, \cdot) - \min_W H(t,\cdot) \right)\, dt.\]
Define the \dfn{Hofer norm} of $\Phi \in \Ham(W, \partial W)$ by
\[ \|\Phi\| = \inf \left\{\osc H\,:\, \Phi = \phi_H^1 \right\}.\]

By analogy to the displacement energy of a subset of a symplectic manifold, we measure how much energy it takes to unlink a Lagrangian cobordism link as follows.

\begin{defn} \label{defn:unlinking-energy}
    Given a Lagrangian tangle $(L_0,L_1)$, we say that $\Phi \in \Ham(W, \partial W)$ \dfn{unlinks $L_i$ from $L_j$} if $(\Phi(L_i), L_j)$ is unlinked; let the set of such Hamiltonians be denoted $\mathcal{U}(L_i,L_j)$. The \dfn{unlinking energy} of  $(L_0,L_1)$ is 
    \[\ule(L_0,L_1) = \min \bigl( \inf\{\|\Phi\|: \Phi \in \mathcal{U}(L_0,L_1)\},  \inf\{\|\Phi\|: \Phi \in \mathcal{U}(L_1,L_0)\}  \bigr).\]
\end{defn}

Following Usher \cite{usher:boundary-depth}, we may use the boundary depth to bound below the unlinking energy.

\begin{thm} \label{thm:unlinking}
    The unlinking energy of Lagrangian tangle $(L_0,L_1)$ is bounded below by the boundary depth of the persistence module $H(\bC)$, i.e.\
    \[\beta(H(\bC)) \leq \ule(L_0,L_1).\]
\end{thm}

The theorem follows immediately from two facts.  The first is the trivial  observation that if $L_0$ and $L_1$ are unlinked, then $L_0^\pm \cap L_1^\pm = \emptyset$, and hence $\beta(H(\bC(L_0,L_1))) = 0$.  The second is the inequality
\begin{equation} \label{eq:bd-energy}
    \left| \beta(H(\bC(\phi_H^1(L_0),L_1))) - \beta(H(\bC(L_0,L_1))) \right| \leq \osc H,
\end{equation}
where we assume that $\phi_H^1(L_0)$ is transverse to $L_1$.  Since we are working with the boundary complex, the inequality \eqref{eq:bd-energy} involves only Lagrangian submanifolds in $\Sigma \times \{\ii y_\pm\}$.  Thus, the proof of \eqref{eq:bd-energy} is essentially contained in that of \cite[Theorem 1.7]{usher:boundary-depth}.  The only difference is that in Usher's setup, the Lagrangian submanifolds in question are both Hamiltonian isotopic to a fixed Lagrangian.  The proof of \cite[Theorem 1.7]{usher:boundary-depth}, however, does not rely on that assumption.  Usher splits the proof into two parts:
\begin{enumerate}
\item An algebraic proposition \cite[Proposition 3.8]{usher:boundary-depth} that says that if two filtered complexes are $c$-quasi-equivalent, then their boundary depths differ by at most $c$.  This proposition applies equally to our setting.
\item An analytic estimate \cite[Proposition 6.1]{usher:boundary-depth} that says, in our situation, that $\bC(\phi_H^1(L_0),L_1)$ and $\bC(L_0,L_1)$ are ($\osc H$)-quasi-equivalent.  Usher cites \cite[\S5]{fooo:polydisk}, where the setting does not require the Lagragians to be Hamiltonian isotopic, i.e.\ the setting  in \cite[\S5]{fooo:polydisk} works for this paper.
\end{enumerate}
Thus, \cite[Theorem 1.7]{usher:boundary-depth} applies here, and the inequality \eqref{eq:bd-energy} --- and hence Theorem~\ref{thm:unlinking} --- holds.

\begin{ex}
    The calculations in Example~\ref{ex:basic-slice-ph} show that for the Lagrangian tangle associated to the Lagrangian cobordism link in Figure~\ref{fig:basic-ex}, we have, modulo Remark~\ref{rem:link-tangle-areas3}, 
    \[\beta(H(\bC)) = A^+,\]
    and hence the unlinking energy of the cobordism link is at least the area of the lune bounded by the slices at the positive end.
\end{ex}

\begin{ex}
    The Lagrangian tangle in Figure~\ref{fig:torus-ex} cannot be unlinked by a Hamiltonian isotopy, as the geometric intersection number of the projections of the slices to the surface is nonzero.  The existence of infinite intervals in the bar code (see Example~\ref{ex:torus-ex-ph}) is an artifact of the inability to unlink the cobordism.
\end{ex}

%%%%%%%%%%%%%%%%%%%%%%%%%%%%%%%%%%%%%%%%%%%%%%%%%
\appendix
% ********************
\section{Transversality and Cokernels}
\label{sec:trans-coker}

The appendices address some of the more technical analytic ideas required in the construction of the  Floer theory. In the first appendix, we discuss transversality and the dimension of the cokernel of the linearized $\delbar_J$ operator.

% **********
\subsection{A Riemann-Hilbert Problem}
\label{ssec:rh}

We begin by introducing a Riemann-Hilbert problem that will be useful both in the proof of Proposition~\ref{prop:horiz-index} and in the proof of the gluing theorem.
 
Suppose $\ell: S^1 \to \rr\pp^1$ is a loop in the Lagrangian Grassmanian of $\cc$, with $\ell(\theta)$ spanned by $\ell_x(\theta) + i\ell_y(\theta)$.  The Riemann-Hilbert problem can then be stated as asking for a function $\Phi = \Phi_x + \ii\Phi_y: \dd \to \cc$ such that
\begin{equation} \label{eq:rh}
    \begin{split}
    \partial_s \Phi + \ii\partial_t \Phi &= 0  \text{\quad \quad on $\dd$,}\\
    \Phi_x(\theta) \ell_y(\theta) - \Phi_y(\theta) \ell_x(\theta) &= 0  \text{\quad \quad on $\partial\dd$.}
    \end{split}
\end{equation}

Putting this in the language of \cite[Ch.\ 7]{af:complex}, we are looking for holomorphic functions $\Phi^+$ on $\dd$ (resp.\ $\Phi^-$ on $\cc \setminus \dd$) that satisfy
\[
    \Phi^+(\theta) = g(\theta)\Phi^-(\theta)
\]
on $\partial \dd$, where
\[    g = -\frac{\ell_y+\ii\,\ell_x}{\ell_y-\ii\, \ell_x} =  \frac{(\ell_y + \ii\,\ell_x)^2}{\ell_y^2+\ell_x^2}.\]
The degree $\kappa$ of $g$ is given by $\kappa(g) = \mu(\ell)$.

Following \S7.3.1 and \S7.4.1(a) of \cite{af:complex}, we have:

\begin{lem} \label{lem:rh-sol}
The solution space of the Riemann Hilbert problem \eqref{eq:rh} has dimension $\kappa(g) = \mu(\ell)$ if $\mu(\ell)>0$, and that there are no nontrivial solutions if $\mu(\ell)\leq 0$.
\end{lem}

% **********
\subsection{Proof of Proposition~\ref{prop:horiz-index}}
\label{ssec:prop-horiz-index-proof}

In this section, we complete the proof of Proposition~\ref{prop:horiz-index}. Recall that we are in the setting where $J \in \pacsstdreg(L_0,L_1)$ and $u \in \pms_\partial(p_a,p_b;L_0,L_1,J)$ is a horizontal disk.  It remains to show that if $\mu^\nu(u)=0$ or $1$, then the linearized operator $D_u$ is surjective, while if $\mu^\nu(u)=-1$, then $D_u$ has a $1$-dimensional cokernel.  The idea of the proof is to reduce the analysis of the linearized operator $D_u$ to solving the Riemann-Hilbert problem described in the previous subsection.  

Assume that $u:S \to \Sigma \times \{\ii y_-\}$ is a horizontal strip in the negative boundary that has total index $\mu(u)$; a similar proof works along the positive boundary. For notational compactness, we set $W = \Sigma \times \tbcc$. We work with H\"{o}lder regularity $k,p$ for some integer $k\geq 2$ and some real number $p >2$. The linearized  operator at $u$ is given by
\begin{align*}
    D_u: W^{k,p}(S, u^* TW; u^* TL_0, u^* TL_1) &\to W^{k-1, p} (S, u^* TW; u^* TL_0, u^* TL_1),\\
    \psi &\mapsto \partial_s \psi + J \partial_t \psi.
\end{align*}
The formal dual of $D_u$ is given by
\begin{align*}
    D_u^*: W^{k-1,p}(S, u^* TW; u^* TL_0, u^* TL_1) &\to W^{k-2, p} (S, u^* TW; u^* TL_0, u^* TL_1),\\
    \psi &\mapsto -\partial_s \psi + J \partial_t \psi.
\end{align*}
Here we again identify an element $\tau$ of the dual of $W^{k-2, p} (S, u_0^* TW)$ with $\tau(\partial_s)$ where $\partial_s$ denotes the constant vector field $\partial_s$ on $S$. The idea is that we can analyze $\coker D_u$ using $\ker D_u^*$. Note that the elements in $\coker D_u$ or $\ker D_u^*$ will be smooth thanks to standard elliptic bootstrapping.

We next reduce the problem to the normal component of $D^*_u$.  To do so, first note that the bundle $u^* TW$ splits into a direct sum of almost-complex bundles
\begin{align}
    u^* TW = u^* T\Sigma \oplus u^*N,
\end{align}
where $N$ is the normal bundle to $T\Sigma$ in $TW$. We can canonically identify the normal bundle with the trivial complex line bundle, $u_0^* N \equiv \cc$, as our complex structure is $j \oplus \ii$ in a neighborhood of the boundary $\partial W$. Denote by $\sigma_\Sigma$ and $\sigma_N$ the $u^* T\Sigma$ and $u^*\cc$ components of a section $\sigma$ of $u^* TW$.  Since we assume that the tangential component $d_u$ of the linearized operator is surjective, we must have that the tangential component of any $\sigma \in \ker D_u^*$ vanishes. Thus, the section $\sigma$ is in $\ker D_u^*$ if and only if
\begin{align}\label{eqn:pde version 1}
    \sigma_\Sigma \equiv 0, \quad -\partial_s \sigma_N + \ii \partial_t \sigma_N = 0.
\end{align}

To solve \eqref{eqn:pde version 1}, we transport the PDE to the Riemann-Hilbert problem described in Section~\ref{ssec:rh}. First, apply a biholomorphism $\varphi: S \to \dd \setminus \{\pm 1\}$ so that $\lim_{s \to \pm \infty} \phi(s,t) = \pm 1$.  The boundary condition can be translated to $\partial \dd$ by pulling back the bundles $TL_k$, $k=0,1$. This yields a line bundle on $\partial \dd \setminus \{\pm 1\}$, which cannot be directly extended over all of $\partial \dd$. We deform the line bundle as in 
Section~\ref{ssec:index} to get a continuous assignment $\ell: \partial \dd \to \rr \pp^1$. Thus, finding an element of $\ker D_u^*$ is equivalent to solving for $\sigma: \dd \to \cc$ satisfying
\begin{equation}\label{eqn:pde version 2}
\begin{split}
    -\partial_s \sigma + i\, \partial_t \sigma &= 0 \\ \sigma(\theta) &\in \ell(\theta). 
\end{split}
\end{equation}
This is almost the Riemann-Hilbert problem in \eqref{eq:rh}; to finish the translation, we take complex conjugates.  That is, we have reduced to finding elements of $\ker D_u^*$ to solving the Riemann-Hilbert problem \eqref{eq:rh} with $\Phi = \bar{\sigma}$ and boundary conditions $\bar{\ell}$.  This means that the index $\kappa$ is the negative of the Maslov index of $\ell$, i.e.\ that 
\[\kappa = -\mu^\nu(u).\]
When $\mu^\nu(u) = -1$, Lemma~\ref{lem:rh-sol} shows that $\ker D_u^*$ --- and hence $\coker D_u$ --- is one-dimensional.  Similarly, when $\mu^\nu(u) \geq 0$, Lemma~\ref{lem:rh-sol} shows that $D_u$ is surjective.  This completes the proof of Proposition~\ref{prop:horiz-index}.

% *******************
\section{Gluing}
\label{sec:gluing}

This appendix is dedicated to proving Theorem~\ref{thm:gluing}, the gluing theorem.  We begin with proofs of gluing for index profiles $(2)$ and $(1,1)$, which mostly rely on known results. For the index profile $(1,0,1)$, the strategy is to adapt the obstruction bundle gluing that Hutchings and Taubes~\cite{ht:gluing-1, ht:gluing-2} used for embedded contact homology to the present situation, though we used the language of Kronheimer and Mrowka \cite{km:monopole-book} to state the theorem.  The majority of the appendix is occupied by the proof of the index profile $(1,0,1)$ case.

The common setup is a moduli space $\bms(p_a,p_d;L_0,L_1,J)$ that is non-horizontal and has dimension $1$.  Let $M \subset \bms(p_a,p_d;L_0,L_1,J)$ consist of a broken strip with index profile $(2)$, $(1,1)$, or $(1,0,1)$. In each case, we want to prove that in a neighborhood of $M$, $\bms(p_a,p_d;L_0,L_1,J)$ has the structure of a $C^0$-manifold with boundary $M$. As $L_0$, $L_1$, and $J$ will be fixed for the remainder of the paper, we henceforth drop them from the notation for moduli spaces.

% **********
\subsection{Index Profile $(2)$}
\label{ssec:index-profile-2}

Suppose $M$ consists of a horizontal strip with index profile $(2)$, that is, $M$ is a single (unbroken) strip with total index $2$. First suppose that $M$ is a horizontal disk.  In this case, Theorem 6.5(1) of \cite{ipsita:thesis} implies that $M$ is a boundary point of a $1$-dimensional manifold. Note that, even though \cite[Theorem 6.5(1)]{ipsita:thesis} is stated for the ambient manifold $\rr^2 \times \tbcc$, the arguments hold in the present setup.

If $M$ is not a horizontal disk, the same theorem implies that $M$ is an interior point of the $1$-dimensional moduli space.  This case follows from standard arguments for transversely cut out moduli spaces of positive index (see, for example, \cite{floer:lagr}) and our assumption that $J$ is $\partial$-regular.

% **********
\subsection{Index Profile $(1,1)$}
\label{ssec:index-profile-11}

Suppose that $M$ consists of a broken holomorphic strip of index profile $(1,1)$, which we denote by
\[[u_-, u_+] \in \ms(p_a, p_b) \times \ms(p_b, p_d).\]
We claim that the broken strip $[u_-, u_+]$ is a boundary point of the moduli space $\bms(p_a, p_d)$. That is, there is a unique $1$-parameter family of holomorphic strips in $\bms(p_a, p_d)$ that converges to $[u_-, u_+]$.

The claim essentially follows from standard gluing arguments as in \cite{floer:lagr}. To apply Floer's gluing, we first extend the tangles $L_i$ to Lagrangians $\tilde{L}_i$  so that \[L_0 \cap L_1 = \tilde{L}_0 \cap \tilde{L}_1.\] After the extension, the intersection points are all in the interiors of the $\tilde{L}_i$. For a tangle coming from a Lagrangian cobordism link, this extension can be achieved by constructing collars as in the proof of Lemma~\ref{lem:cobordism-to-tangle} by using Hamiltonians of the form $-\beta(t)\tilde{f}(x)$ for $\tilde{f}$ as in the same proof, and attaching it to the tangle. For a tangle with no a priori connection to a Lagrangian cobordism link, we can achieve the same by using the height function (i.e.\ $x$-coordinate values) at a slice $L\cap \{y = y_\pm \mp \epsilon\}$ for any small $\epsilon$.

With these boundary conditions, the strip $[u_-, u_+]$ of index profile $(1,1)$ can now be glued to produce a unique $1$-parameter family $\{[u]_\nu\}_{\nu > R}$ that converges to $[u_-, u_+]$. The Hopf maximum principle for the harmonic functions $\pi_{y}\circ u_\nu$, where $\pi_{y}$ denotes the projection to the imaginary part of the $\cc$ coordinate, implies that $y_- < \pi_y \circ \nu < y_+$ for all sufficiently large $\nu$. Thus, $[u_-, u_+]$ is a limit point for a unique $1$-parameter family of strips in $\ms(p_a, p_d)$.

% **********
\subsection{Index Profile $(1,0,1)$:  An Overview}
\label{ssec:index-profile-101}

The proof of Theorem~\ref{thm:gluing} in the case of index profile $(1,0,1)$ will span the rest of the appendix. 

Before we outline the proof, let us fix notation. We denote the broken strip by $[u_-, u_0, u_+]$. We name the endpoints such that
\begin{align*}
    u_- \in \pms(p_a,p_b),\quad u_0 \in \pms(p_b, p_c), \quad u_+ \in \pms(p_c, p_d).
\end{align*}
This means that $p_b$ corresponds to a stable generator and $p_c$ to an unstable one. We use the notation $u_\bullet$ to refer to any of the three holomorphic strips, and $p_\diamond$ for the intersection points. We assume that the component of index $0$ lies in the negative boundary $\im u_0 \subset \Sigma \times \{\ii y_-\}$. The proof for the case $\im u_0 \subset \Sigma \times \times \{\ii y_+\}$ is analogous.

The following lemma is sufficient to complete the proof of Theorem~\ref{thm:gluing}.

\begin{lem}\label{lem:existence of codim1delta str}
    There exists a codimension-$1$ $\delta$-structure for the $1$-dimensional moduli space $\bms(p_a, p_d)$ along $M = \{[u_-, u_0, u_+]\}$. In particular, we may define:
    \begin{enumerate}
        \item an open neighborhood $\gnbhd_\epsilon$ of $M$ in $\bms(p_a, p_d)$,
        \item a space $E$ together with a map $\forget: E \to [r,\infty]^2$,
        \item an embedding $\iota: \gnbhd_\epsilon \to E$, and
        \item a function $\scn:E \to \rr$,
    \end{enumerate}
    satisfying the properties in Definition~\ref{defn:codim1delta str}.
\end{lem}

After discussing local coordinates near the $p_\diamond$'s and the asymptotics of the broken strip in Section~\ref{ssec:asymptotics}, we complete the proof into two steps:
\begin{enumerate}
    \item Define a family of pre-gluings for the triple of maps $(u_+,u_0,u_-)$, and use the pre-gluing procedure to define the obstruction bundle over the space of pre-gluing parameters; see Section~\ref{ssec:define-obstruction-bundle}.
    \item Organize the pre-gluings into a codimension-$1$ $\delta$-structure; see Section~\ref{ssec:delta-structure}.
\end{enumerate}

%------------------------------
\subsection{Asymptotics of Strips}
\label{ssec:asymptotics}

Before beginning the main steps of the proof of Lemma~\ref{lem:existence of codim1delta str}, we do some groundwork. We fix notation for neighborhoods of the components of the broken strip $[u_-,u_0,u_+]$ and describe their asymptotic behavior of the maps $u_\bullet$. 

Let $U_\diamond$ denote small neighborhoods around the intersection points $p_\diamond$ for $\diamond = a,b,c,d$. Recalling that we are using $W$ to denote $\Sigma \times \tbcc$, we will use the exponential map arising from the metric $g(\cdot, \cdot) = \omega(\cdot, J\cdot)$,
\begin{align*}
    \exp_{p_\diamond}: T_{p_\diamond} W \to W,
\end{align*}
restricted appropriately to an open neighborhood of $0$ to be the respective charts around $p_\diamond$. Note that the exponential map splits across $\Sigma \times \tbcc$. Fix parametrizations $u_- \in \pms(p_a, p_b)$, $u_0 \in \pms(p_b, p_c)$, and $u_+ \in \pms(p_c, p_d)$. Let $s_0 \gg 0$ be so that
\begin{align*}
    u_-(s_0+ s,t) &\in U_b, \quad u_0(-s_0-s, t) \in U_b,\\
    u_0(s_0+ s,t) &\in U_c,\quad u_+(-s_0-s, t) \in U_c,
\end{align*}
for all $s > 0$ and $t \in [0,1]$.

At a positive end of a $J$-holomorphic strip $u$ approaching an intersection point $p \in L_0 \cap L_1$, we define the \dfn{asymptotic vector field} for $u$ to be the smooth map $\eta: S_+ := [s_0,\infty) \times [0,1] \to T_pW$ satisfying
\[u(s,t) = \exp_p \eta(s,t).\]
Notice that $\lim_{s \to \infty} \eta(s,t) = 0$.  We  make a similar definition at a negative end, where $\eta$ has domain $S_- := (-\infty,-s_0] \times [0,1]$.  We denote the asymptotic vector field to $u_\bullet$ at its end $p_\diamond$ by $\eta^\diamond_\bullet$.

% *****
\subsubsection{Asypmtotics of $J$-holomorphic Strips}

We are now ready to specify the asymptotic behavior of the strips $u_\bullet$. We rely on the following characterization of the asymptotic vector fields.

\begin{prop}[{\cite[Theorem B]{robbin-salamon:hol}}] \label{prop:rs-asymptotics}
    Near an end $p$ of a $J$-holomorphic strip $u$, 
    there exist $\lambda \in \rr$ and functions $v: [0,1] \to \rr$ and $w: S_\pm \to T_pW$ so that for $s \in S_\pm$, $u(s,t) = \exp_p \eta(s,t)$ where
\begin{align}\label{eqn:asymptotes of u}\eta(s,t) = -\frac{1}{\lambda} e^{-\lambda s} v(t) + w(s,t).\end{align}
    The data satisfy
    \[J_p\partial_t v = \lambda v\]
    and 
    \[\|w\|_{C^k} \leq c_k e^{-\lambda+\delta}\]
    for positive constants $\delta$ and $c_k$ for $k \in \nn$. That is, the function $v$ is an eigenfunction of the operator $J_p \partial_t$ and $\lambda$ is the corresponding eigenvalue.
\end{prop}

At a positive end of $u$, $\lambda>0$, while at a negative end of $u$, $\lambda<0$.  We denote the data coming from Proposition~\ref{prop:rs-asymptotics} for $u_\bullet$ near $p_\diamond$ by $\lambda^\diamond_\bullet$, $v^\diamond_\bullet$, and $w^\diamond_\bullet$.

% *****
\subsubsection{Asymptotics of Cokernel Elements}

By Proposition~\ref{prop:horiz-index}, $\coker D_{u_0}$ is $1$-dimensional. Let $0 \neq \sigma_0 \in \coker D_{u_0}$. We now analyze the asymptotics of $\sigma_0$ and compare them to those of $u_\pm$.  As above, near an end of $\sigma_0$ at an intersection point $p$, we write
\[\sigma_0(s,t) = \exp_{p} \eta_\sigma(s,t)\]
for a smooth map $\eta_\sigma: S_\pm \to T_{p} W$.

Applying Proposition~\ref{prop:rs-asymptotics} to $\sigma_0$, which is holomorphic with respect to the almost complex structure $-J$, we obtain $\lambda^\diamond_\sigma \in \rr$, $v^\diamond_\sigma: [0,1] \to T_{p_\diamond}W$, and $w^\diamond_\sigma: S_\pm \to T_{p_\diamond}W$ for $\diamond=b,c$ so that for $s \in S_\pm$, $t\in [0,1]$,
\begin{align}\label{eqn:asymptotes of sigma}
\eta^\diamond_\sigma(s,t) = -\frac{1}{\lambda^\diamond_\sigma} e^{-\lambda^\diamond_\sigma s}v^\diamond_\sigma(t) + w^\diamond_\sigma(s,t).\end{align}
In this case, $\lambda^\diamond_\sigma$ is an eigenvalue of the operator $-J_p \partial_t$, with $v^\diamond_\sigma$ the corresponding eigenfunction. Again, $\lambda^\diamond_\sigma <0$ at the negative end and $\lambda^\diamond_\sigma>0$ at the positive end. The function $w^\diamond_\sigma$ is bounded as in Proposition~\ref{prop:rs-asymptotics}.

As the gluing construction will involve interactions between the section $\sigma_0$ and the curves $u_\pm$, it will be important to understand the relationship between their end behaviors.  

\begin{lem}\label{lem:eigenvalues match}
    The eigenvalues of the ends of $\sigma_0$ and $u_\pm$ are related as follows:
    \begin{equation}\label{eqn:lambda equalities}
    \lambda_-^b = -\lambda_\sigma^b, \quad \lambda_+^c = -\lambda_\sigma^c.
\end{equation}
\end{lem}

Even though a priori the vectors $\eta_\sigma^\diamond$ are in the tangent space of $W$, they have no component along $\Sigma$. Hence, $\pi_\cc(\eta_\sigma^\diamond) = \eta_\sigma^\diamond$. Thus, as noted after the statement of Theorem B in \cite{robbin-salamon:hol}, we are able to refine Proposition~\ref{prop:rs-asymptotics} using 
\begin{equation} \label{eq:refined-v}
    v(t) = ce^{-\ii\lambda t}.
\end{equation}

\begin{proof}
The idea of the proof is to project to the $\cc$ component and use the refinement of Proposition~\ref{prop:rs-asymptotics} to compare the asymptotic data of $\sigma_0$ to that of $u_\pm$. We will carry out the proof at $p_b$; the details at $p_c$ are entirely similar.

At $p_b$, Proposition~\ref{prop:rs-asymptotics} applied to $\pi_\cc \circ u_-$ with boundary conditions $\pi_\cc(L_i)$ yields $c_- \in \cc$ so that $\pi_\cc \circ u_-(z)$ is asymptotic to $c_-e^{-\lambda^b_- z}$.\footnote{We may work directly with $\pi_\cc \circ u_-$ since the metric on $\cc$ is standard and, as noted above, the exponential map near the boundary splits along $\Sigma \times \tbcc$.}  In particular, we get $c_- \in \pi_\cc^*T_{p_b}L_0$ and $c_- e^{-\ii\lambda^b_-} \in \pi_\cc^*T_{p_b}L_1$.

Similarly, Proposition~\ref{prop:rs-asymptotics} applied to $\sigma_0$ with boundary conditions $\pi_\cc(L_i)$ and the complex structure $-\ii$ yields $c_\sigma \in \cc$ so that $\sigma_0(z)$ is asymptotic to $c_\sigma e^{-\lambda^b_\sigma \bar{z}}$.  Further, taking care with the complex conjugate, we obtain $c_\sigma \in \pi_\cc^*T_{p_b}L_0$ and $c_\sigma e^{\ii\lambda^b_\sigma} \in \pi_\cc^*T_{p_b}L_1$.  

Since the pulled-back tangent spaces of the Lagrangians are fixed and $1$-dimensional, we obtain $\lambda_-^b = -\lambda_\sigma^b$, as required.
\end{proof}

\begin{rem}\label{rem:eigenfns_of_same_operator}
    The preceding lemma, along with a quick tracking of signs, actually shows that $\pi_\cc v_-^b$ and $v_\sigma^b$ are eigenfunctions of the same operator $\ii \partial_t$ with the same eigenvalue $\lambda_-^b = -\lambda_\sigma^b$.
\end{rem}

%--------------------------------------

% ********************
\subsection{Pregluing and the Obstruction Bundle}
\label{ssec:define-obstruction-bundle}

We are now ready to proceed with the proof of Lemma~\ref{lem:existence of codim1delta str}. As mentioned above, we follow the obstruction bundle gluing scheme of Hutchings and Taubes~\cite{ht:gluing-1, ht:gluing-2}, citing some of the details to their papers. 

As a first step, we define a pre-glued strip using perturbations of $u_-$, $u_0$, and $u_+$; we seek to find genuine $J$-holomorphic strips among the preglued strips near the broken strip $(u_-, u_0, u_+)$.  After setting up the appropriate Banach spaces and examining the linearized $\delbar$ operator using those spaces, we then define the obstruction bundle, which will collate the pre-gluings for further analysis.

%-------------------------------
\subsubsection{Perturbed Pre-Gluing}
\label{sssec:perturbed-pregling}

In order to define the pre-glued map $\tilde{u}_\#$, we begin by setting notation for the parameters involved. Fix the maps $u_-$, $u_0$, and $u_+$. Let $\lambda$ be the smallest absolute value of the eigenvalues of the operators $J_{p_b}\partial_t$ and $J_{p_c}\partial_t$, and $\Lambda$ the largest. Fix positive constants, which depend only on  $u_-, u_0$, and $u_+$, as follows:
\[5 < A,\quad 1/2 < h < \frac{\lambda}{4\Lambda} \quad \text{and} \quad 0< \gamma \ll 1.\] 
These specific choices will become clear later in the proof.  Next, fix the \dfn{pre-gluing parameters} 
\[\br = (R_-, R_+) \in [r, \infty)^2 \subset \rr^2\] 
for a sufficiently large $r$ to be specified later.

For convenience of exposition, let us
split the real line $\rr$ into seven intervals depending on the gluing parameters and the fixed constants:
\begin{align*}
    \mathbf{I} &:= \left(-\infty, -s_0 - (1+\gamma)h\left(1 + \frac{1}{A}\right)R_-\right],\\
    \mathbf{II} & := \left[-s_0 - (1+\gamma)h\left(1 + \frac{1}{A}\right)R_-, -s_0 - (1+\gamma)hR_-\right],\\
    \mathbf{III} & := \left[ -s_0 -(1+\gamma)hR_-, -s_0\right],\\
    \mathbf{IV} & := \left[-s_0, s_0\right],\\
    \mathbf{V} &:= \left[ s_0, s_0 + (1+\gamma)hR_+\right],\\
    \mathbf{VI} & := \left[s_0 + (1+\gamma)hR_+,  s_0 + (1+\gamma)h\left(1 + \frac{1}{A}\right)R_+\right],\\
    \mathbf{VII} &:= \left[s_0 + (1+\gamma)h\left(1 + \frac{1}{A}\right)R_+, \infty\right).
\end{align*}
Here $s_0$ is large enough so that all the $u_\bullet$'s and $\sigma_0$ have asymptotic form as in \eqref{eqn:asymptotes of u} and \eqref{eqn:asymptotes of sigma} for $s > s_0$ and $s<-s_0$.

\begin{figure}
    \centering
    \includegraphics[width=\linewidth]{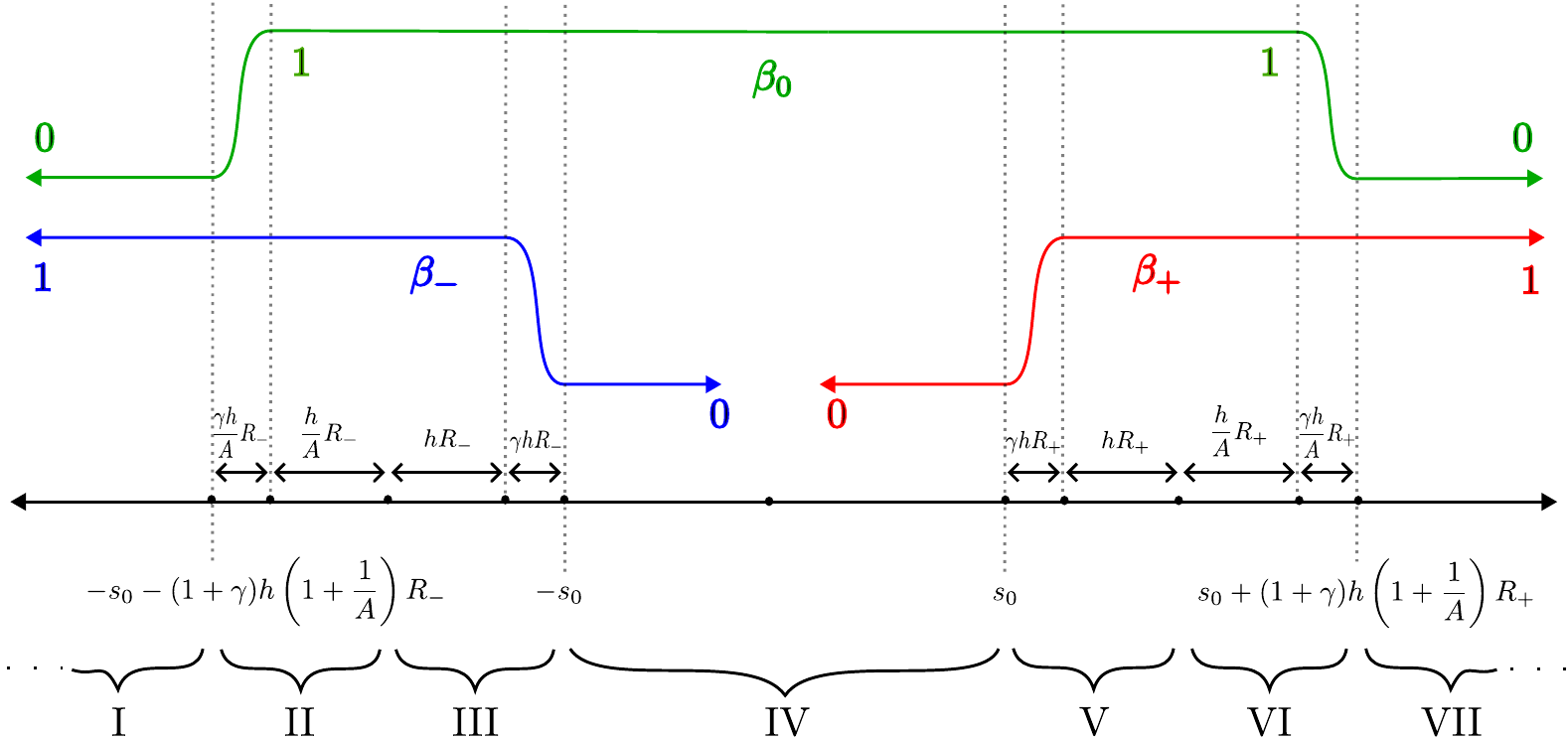}
    \caption{Representation of three cutoff functions $\beta_-$, $\beta_0$, and $\beta_+$, and their overlapping supports.} 
    \label{fig:cutoff functions}
\end{figure}

To preglue, we use three cutoff functions that depend on the gluing parameters $\br$, though we suppress $\br$ in the notation. Fix a smooth function $\beta: \rr \to [0,1]$
which is non-decreasing, equal to $0$ on $(-\infty, 0]$, and equal to $1$ on $[1, \infty)$. Define the three cutoff functions as follows (see Figure~\ref{fig:cutoff functions}):
\begin{align*}
    \beta_-(s) & := \beta\left(\frac{-s -s_0}{h \gamma  R_-}\right),\\
    \\
    %%%%%%%%%%%%%%%%%%%%%%%%%%%
    \beta_0(s) & := \begin{cases}
        \beta\left(\frac{A \left(s-\left(-s_0 - h(1+\gamma)\left(1 + \frac{1}{A}\right)R_-\right)\right)}{h \gamma  R_-}\right) & \text{ for }s < 0,\\
        \\
        \beta\left(\frac{A \left(-s + \left(s_0 +  h(1 + \gamma)\left(1 + \frac{1}{A}\right)R_+\right)\right)}{h\gamma  R_+}\right) & \text{ for } s \geq 0 ,
    \end{cases}\\
    \\
    %%%%%%%%%%%%%%%%%%%%%%%%%%%
     \beta_+(s) & := \beta\left( \frac{s - s_0}{h \gamma  R_+}\right).
   %%%%%%%%%%%%%%%%%%%%%%%%%%%%%
\end{align*} 

A crucial property of these cutoff functions is that the supports of $\beta_-$ and $\beta_0$ overlap in $II$ and $III$, and so do those of $\beta_+$ and $\beta_0$ in $V$ and $VI$. Additionally, there are subintervals of these intervals where the pairs take value $1$ simultaneously. The second property of note is that 
\begin{equation} \label{eq:cutoff-deriv}
    \beta_0'\beta_\pm = \beta_0' \quad \text{and} \quad \beta_\pm' \beta_0 = \beta_\pm',
\end{equation}
where $\beta'_\bullet$ denotes the $s$-derivative $\beta_\bullet$.

The next step in defining the preglued map $\tilde{u}_\#$ is to translate $u_\pm$ away from $u_0$ in their domains. Namely, let
\begin{align*}
u_-^{R_-} (s) &:= u_-\left(s  + \left( 2s_0 + \left(1 + \frac{1}{A}\right)R_- \right)\right),\\ 
\quad u_+^{R_+} (s)&:= u_+\left(s -\left( 2s_0 + \left(1 + \frac{1}{A}\right)R_+\right)\right).
\end{align*}
We will denote the analogous translates of the asymptotic vector fields $\eta_\bullet^\diamond$ by
$(\eta_-^\diamond)^{R_-}$ and $(\eta_+^\diamond)^{R_+}$.

We now have sufficient notation to define the preglued map $\tilde{u}_\#$. Again, the goal is to look at strips near the broken strip $(u_-, u_0, u_+)$ and determine which of them are $J$-holomorphic. Given sections $\psi_\bullet$ of $u_\bullet^* TW$ --- which we refer to as the perburbations of the $J$-holomorphic strips $u_\bullet$ --- the perturbed pregluing $\tilde{u}_\# := \tilde{u}_\#(\psi_-, \psi_0, \psi_+)$ is given by 
\begin{align}\label{eqn:perturbed pregluing}
\tilde{u}_\#(s,t) &= \exp_{u_-^{R_-}}\psi_-^{R_-}(s,t) & \text{on $I$}, \\
%============
\tilde{u}_\#(s,t) &= \exp_{p_b} \bigg[ \beta_-(s)\left((\eta^b_-)^{R_-}(s,t) + (\pt_{p_b}^{u_-(s,t)}\psi_-(s,t))^{R_-}\right) \nonumber\\ & \quad +\beta_0(s) \left((\eta^b_0)(s,t)+ \pt_{p_b}^{u_0(s,t)}\psi_0(s,t)\right)\bigg] &\text{on $II \cup III$}, \nonumber\\
%============
\tilde{u}_\#(s,t) &= \exp_{u_0}\psi_0(s,t) &\text{in $IV$}, \nonumber\\
%============
\tilde{u}_\# &= \exp_{p_b} \bigg[\beta_0(s) \left((\eta^c_0)(s,t)+ \pt_{p_c}^{u_0(s,t)}\psi_0(s,t)\right) \nonumber \\ & \quad + \beta_+(s)\left((\eta^c_+)^{R_+}(s,t) + (\pt_{p_c}^{u_+(s,t)}\psi_+(s,t))^{R_+}\right)\bigg] &\text{on $V \cup VI$}, \nonumber\\
%============
\tilde{u}_\#(s,t) &= \exp_{u_+^\tau}\psi_+^\tau(s,t) &\text{on $VII$}.\nonumber
\end{align}

By $\exp_{u_\bullet}$, we mean the pointwise exponentiation $\exp_{u_\bullet(s,t)}$ for $(s,t) \in S$. Additionally, $\pt^{u_\bullet(s,t)}_{p_\diamond} : T_{u_\bullet(s,t)}W \to T_{p_\diamond}W$ is the parallel transport with respect to the metric $g$. Note that $\tilde{u}_\#$ depends on both the parameters $\br$ as well as on the perturbations $\boldsymbol{\psi} = (\psi_-, \psi_0, \psi_+)$.

\begin{rem}\label{rem:pregluing}
    In more standard gluing setups, often one first preglues the unperturbed $u_-, u_0, u_+$ to get $u_\#(R_-, R_+): S \to W$.
Then one perturbs the preglued functions using a vector field along the preglued $u_\#$. Instead, we follow \cite{ht:gluing-2} and preglue the perturbed $u_\bullet$'s. 
\end{rem}

%-----------------------------
\subsubsection{Banach space setup}
We continue by selecting appropriate Banach spaces in which to analyze the preglued map, following \cite[\S5.5]{ht:gluing-2}. We begin by considering the pullback bundle $u_\bullet^* TW \to S$ of a map $u_\bullet: S \to W$. On the boundary of $S$, we only pull back the tangent bundle of the Lagrangians, that is, we let $u_\bullet^* TW|_{\partial_i S} = u_\bullet^* TL_i$ for $i=0,1$. We continue to denote this as $u_\bullet^* TW$ for brevity of notation. The map $u_\bullet$ can be perturbed by a section of this pullback bundle. As we consider holomorphic strips only up to translation in $\rr$, it is sufficient, and, in fact, useful, for us to consider perturbations only in the normal bundle. Denote the normal bundle of $u$ as $u_\bullet^*N_\bullet = u_\bullet^* (TW/du_\bullet(TS))$. Note that on the boundaries of $S$, $u_\bullet^*N_\bullet$ is restricted to the tangent bundle of the Lagrangians.

Let $\mathcal{H}_0(S_\bullet)$ denote the Banach space obtained by completing the space $u_\bullet^* N_\bullet  \otimes T^{0,1}S$ using the norm $\|\cdot \|$ defined by
\begin{align*}
    \|\eta\| := \left(\int_S|\eta|^2\right)^{1/2} + \left(\sup_{z\in S} \sup_{\rho \in (0,1]}\int_{\mathrm{dist}(z,\cdot)<\rho}\rho^{-1/2}|\eta|^2\right)^{1/2}.
\end{align*}
Here we use the standard Euclidean metric on the strip $S$.

Let $\mathcal{H}_1(S_\bullet)$ denote the space obtained by completing the space of compactly supported sections of $u_\bullet^* N_\bullet$ using the norm $\|\cdot\|_*$ defined by
\begin{align*}
    \|\eta\|_* := \|\nabla \eta\| + \|\eta\|.
\end{align*}
We denote the restriction of the norm to a subdomain $B \subset \rr$ by $\|\cdot\|_{B}$.  Note that this norm yields a different regularity than the one used earlier in Section~\ref{sec:moduli-space}. This does not pose a problem as the $J$-holomorphic strips and elements of the cokernel of the linearized $\delbar$ operator are all smooth, and therefore exist in both spaces.

Next, we define translated spaces $\mathcal{H}_0(S_\bullet^{R_\bullet})$ and $\mathcal{H}_1(S_\bullet^{R_\bullet})$ analogously by using the pullback bundles $(u_\bullet^{R_\bullet})^* N_\bullet$. Further, given a preglued $\tilde{u}_\#$ as in Remark~\ref{rem:pregluing}, we can define $\mathcal{H}_0(S_\#)$ and $\mathcal{H}_1(S_\#)$ using the pullback of the tangent bundle by $u_\#$. Note that only in this case, we use the tangent bundle instead of the normal bundle.

For the sake of notational convenience, we denote $D_{u_\bullet}$ by $D_\bullet$. The linearized operator $D_\bullet: C^\infty(u_\bullet^* N_\bullet) \to C^\infty( u_\bullet^* N_\bullet)$ extends as a bounded operator from $W^{1,2}(u_\bullet^* N_\bullet)$ to $L^2(u_\bullet^* N_\bullet \otimes T^{0,1}S)$, and also as a bounded operator from $\mathcal{H}_1(S_\bullet)$ to $\mathcal{H}_0(S_\bullet)$. The proofs are analogous to those of \cite[Lemmas 5.3 and 5.4]{ht:gluing-2}.

%------------------------------
\subsubsection{A Characterization of $J$-Holomorphic Perturbations}

The goal of this subsection is to understand when a perturbation of a $J$-holomorphic strip is again $J$-holomorphic, following \cite[\S5.4]{ht:gluing-2}. 

For this, we need to define two types of quadratic operators.  Let $X \to S$ be a bundle.

\begin{defn}[{\cite[Definition~5.1]{ht:gluing-2}}]
    A $\br$-dependent function
    \begin{align*}
        F: C^\infty(S, X) \to C^\infty(S, X\otimes_\cc T^{0,1} S)
    \end{align*}
    is \dfn{type $1$ quadratic} if it can be written in the form
    \begin{align}
        F(\psi) = P(\psi) + Q(\psi) \cdot \nabla \psi,
    \end{align}
    where $P$ and $Q$ are (nonlinear) bundle maps with uniformly bounded derivatives to any given order in the fiber direction.    The bundle maps obey the following bounds, where $|\cdot|$ denotes a pointwise comparison:
    \begin{align*}
        |P(\psi)| < c_P|\psi|^2 \quad \text{and} \quad |Q(\psi)| < c_Q|\psi|
    \end{align*}
    for some positive constants $c_P$ and $c_Q$.
    
    A $\br$-dependent function
    \begin{align*}
        Z: C^\infty(S, X) \times C^\infty(S, X) \to C^\infty(S, X\otimes_\cc T^{0,1} S)
    \end{align*}
    is \dfn{type $2$ quadratic} if it can be written as
    \begin{align}
        Z(\psi_1, \psi_2) = a(\psi_1, \psi_2) + b_1(\psi_1, \psi_2)\cdot\nabla \psi_2 + b_2(\psi_1, \psi_2)\cdot\nabla \psi_1,
    \end{align}
    where $a, b_1, b_2$ are (nonlinear) bundle maps with uniformly bounded derivatives to any given order in the fiber direction, obeying 
    \begin{align*}
        |a(\psi_1, \psi_2)|<c_a|\psi_1||\psi_2|, |b_1(\psi_1, \psi_2)| <c_{b_1}|\psi_1|, \text{ and } |b_2(\psi_1, \psi_2)| <c_{b_2}|\psi_2|
    \end{align*}
    for some positive constants $c_*$. 
\end{defn}

These types of functions may be used to characterize $J$-holomorphic perturbations.  The statement of the following lemma appears in \cite[\S5.4]{ht:gluing-2}.

\begin{lem}\label{lem:form of J for perturbed map}
There exists $\epsilon_0 > 0$ such that, for $\psi \in C^\infty(S, u^* N)$ with $\|\psi\|_*<\epsilon_0$, the expression $\delbar_J \exp_u \psi$ may be rewritten as 
$D_u \psi + F_u(\psi)$, where $F_u$ is type $1$ quadratic.
\end{lem}

\begin{proof}
    For this proof, we use $\nabla_x A$ to mean the $x$-derivative of $A$.  The goal of the proof is to show that 
    \begin{align*}
        \delbar_J(\exp_u \psi) = D_u \psi + F_u \psi
    \end{align*}
    for some type $1$ quadratic $F_u$.
    To find $F_u$, we write:
    \begin{align*}
        F_u(\psi) & = \delbar_J(\exp_u \psi) - \delbar_J u - (\nabla_u\delbar_J)(\psi)
        \\
        %%%%%%%%%%%%%%%
        & = \int_0^1 \left(\frac{d}{d\tau}\delbar_J\exp_u(\tau \psi)\bigg|_{\tau = \sigma} - (\nabla_u\delbar_J)\psi \right)d\sigma
    \end{align*}
    We use the fact that $\delbar_J u =0$ to obtain the last line.  This rewriting is motivated by the Taylor expansion of $\delbar(\exp_u \psi)$ around the vector field $\psi = 0$.
    
    To estimate the integrand, let us expand the first term using the chain rule:
    \begin{align*}
        \frac{d}{d\tau}\left(\delbar_J\exp_u(\tau \psi)\right)\bigg|_{\tau = \sigma} = \nabla_{\exp_u(\sigma \psi)}(\delbar_J) \circ \nabla_{\sigma\psi}(\exp_u) \circ \psi.
    \end{align*}
    This give us that the integrand can be rewritten as
    \begin{align}\label{eqn:expansion type 1 quad}
        &\frac{d}{d\tau}\left(\delbar_J\exp_u(\tau \psi)\right)\bigg|_{\tau = \sigma} - (\nabla_u\delbar_J)\psi\\ &\quad = \nabla_{\exp_u(\sigma \psi)}(\delbar_J) \circ \nabla_{\sigma\psi}(\exp_u) \circ \psi - \nabla_{\exp_u(\sigma\psi)}\delbar_J \circ \psi \nonumber\\
        & \quad\quad + \nabla_{\exp_u(\sigma\psi)}\delbar_J \circ \psi - \nabla_u \delbar_J \circ \psi.\nonumber
    \end{align}
  The first two terms of the right hand side of Equation~\eqref{eqn:expansion type 1 quad} 
  satisfy the pointwise estimate
    \begin{align*}
        & |\nabla_{\exp_u(\sigma \psi)}(\delbar_J) \circ \nabla_{\sigma\psi}(\exp_u) \circ \psi - \nabla_{\exp_u(\sigma\psi)}\delbar_J \circ \psi | \\ & \quad \leq |\nabla_{\exp_u(\sigma \psi)}(\delbar_J) |\,| \nabla_{\sigma\psi}(\exp_u)  - 1| \,| \psi|. 
    \end{align*}
    Using the explicit form of the linearization of the $\delbar_J$ operator, we can see that the first term is bounded above by a constant (depending on $u$) and $|\nabla \psi|$. The second term is bounded by $|\psi|$ thanks to the smoothness of the exponential map. Hence, we find that the first two terms of the right hand side of Equation~\eqref{eqn:expansion type 1 quad} are  bounded above by $c|\nabla \psi|\,|\psi|^2$.

    The second pair of terms of Equation~\eqref{eqn:expansion type 1 quad} are bounded above by constant times $|\psi|\,|\nabla\psi|$, again by using the explicit form of the linearization of the delbar operator.
    
    Altogether, since cubics are dominated by quadratics for sufficiently small values and the $\|\cdot\|_*$-norm dominates the pointwise norm of $\psi$,
    the estimates above imply that  $F_u$ is type 1 quadratic for $\|\psi\|_* < \epsilon_0$ for small enough $\epsilon_0 >0$. 
\end{proof}

%------------------------------
\subsubsection{Equation for the pregluing to be $J$-holomorphic}

We continue to follow \cite[\S5.4]{ht:gluing-2}.  The $J$-holomorphic equation that the pregluing has to satisfy can be viewed as the operator
\begin{align}\label{eqn:J-hol operator}
    \mathcal{F}: \mathcal{H}_1(S_-) \times \mathcal{H}_1(S_0)\times \mathcal{H}_1(S_+) &\to \mathcal{H}_0(S_\#),\nonumber\\
    (\psi_-, \psi_0, \psi_+) &\mapsto \delbar_J \tilde u_\# (\psi_-, \psi_0, \psi_+).
\end{align}
We will restrict $\mathcal{F}$ to $\epsilon$-balls $\mathcal{B}_\bullet^\epsilon \subset \mathcal{H}_1(S_\bullet)$ around the $0$-section.
The zeroes of this operator give us solutions to the $\delbar_J$ equation near $(u_-, u_0, u_+)$. 

We want to rewrite $\mathcal F$ as
\begin{align*}
    \mathcal{F}(\psi_-, \psi_0, \psi_+) = \beta_- \Theta_-(\psi_-, \psi_0) + \beta_0 \Theta_0(\psi_-, \psi_0, \psi_+) + \beta_+ \Theta_+(\psi_0, \psi_+),
\end{align*}
where $\beta_\bullet$ are the cutoff functions defined in Section~\ref{sssec:perturbed-pregling} and 
\begin{align*}
   \Theta_-&: \mathcal{H}_1(S_-) \times \mathcal{H}_1(S_0) \to \mathcal{H}_0(S_-^{R_-}), \\
    \Theta_0&: \mathcal{H}_1(S_-) \times \mathcal{H}_1(S_0)\times \mathcal{H}_1(S_+) \to \mathcal{H}_0(S_0),\\
     \Theta_+&: \mathcal{H}_1(S_0)\times \mathcal{H}_1(S_+) \to \mathcal{H}_0(S_+^{R_+}).
\end{align*}
Then, our strategy for finding zeroes of $\mathcal{F}$ is to solve the three equations
\begin{align}
    \label{eqn:Theta minus equal to zero} \Theta_-(\psi_-, \psi_0) & = 0 \quad \text{on $I \cup II$},\\ 
     \label{eqn:Theta zero equal to zero} \Theta_0(\psi_-, \psi_0, \psi_+) & = 0 \quad \text{on $III \cup IV \cup V$}, \\ 
      \label{eqn:Theta plus equal to zero} \Theta(\psi_+, \psi_0) & = 0 \quad \text{on $VI \cup VII$}.
\end{align}

Using Lemma~\ref{lem:form of J for perturbed map}, we can write down the schematic form of $\Theta_\bullet$. The operator $\Theta_-$ has the form
\begin{align}\label{eqn:Theta minus}
        \Theta_-(\psi_-, \psi_0) & = D_- \psi_- + F_-(\psi_-) + \mathfrak{q}_- \cdot \psi_- + \tilde{\mathfrak{q}}_- \cdot \nabla \psi_- \\ \nonumber
        & \quad + \mathfrak{p}^b_0(\eta_0^b) + \frac{1}{2}\frac{\partial \beta_0}{\partial s} (\eta_0^b + \psi_0).
\end{align}
Here $F_-$ is type $1$ quadratic. The term $\mathfrak{p}_0^b$ is type $1$ quadratic and is supported on $\supp \beta'_0 \cap I_-$. The maps $\mathfrak{q}_-$ and $\tilde{\mathfrak{q}}_-$ are bundle maps supported on $\supp \beta_- \cap I_-$ that satisfy $|\mathfrak{q}_-|, |\tilde{\mathfrak{q}}_-| < c|\eta_-^{R_-}|$.

Likewise, the operator $\Theta_+$ has the form
\begin{align}\label{eqn:Theta plus}
        \Theta_+(\psi_0, \psi_+) & = D_+ \psi_+ + F_+(\psi_+) + \mathfrak{q}_+ \cdot \psi_+ + \tilde{\mathfrak{q}}_+ \cdot \nabla \psi_+ \\ \nonumber
        & \quad + \mathfrak{p}_0(\eta_0^c) + \frac{1}{2}\frac{\partial \beta_0}{\partial s} (\eta_0^c + \psi_0).
\end{align}
The terms in \eqref{eqn:Theta plus} satisfy analogous conditions to those in \eqref{eqn:Theta minus}.

Finally, the operator $\Theta_0$ has the form
\begin{align}\label{eqn:Theta zero}
        \Theta_0(\psi_-, \psi_0, \psi_+) & = D_0 \psi_0 + F_0(\psi_0) + \mathfrak{q}_0 \cdot \psi_0 + \tilde{\mathfrak{q}}_0 \cdot \nabla \psi_0 \\ \nonumber
        & \quad + \mathfrak{p}_-(\eta_-^b) + \frac{1}{2}\frac{\partial \beta_-}{\partial s} (\eta_-^b + \psi_-)\\
        \nonumber
        & \quad + \mathfrak{p}_+(\eta_+^c) + \frac{1}{2}\frac{\partial \beta_+}{\partial s} (\eta_+^c + \psi_+).
\end{align}
Here, $F_0$ is type $1$ quadratic. The terms $\mathfrak{p}_-$ and $\mathfrak{p}_+$ are type $1$ quadratic; $\mathfrak{p}_-$ is supported on $\supp \beta'_-$ and $\mathfrak{p}_+$ is supported on $\supp \beta'_+$. Finally, $\mathfrak{q}_0$ and $\tilde{\mathfrak{q}}_0$ are bundle maps that can be written as $\mathfrak{q}_0 = \mathfrak{q}_{0-} + \mathfrak{q}_{0+}$ and $\tilde{\mathfrak{q}}_0 = \tilde{\mathfrak{q}}_{0-} + \tilde{\mathfrak{q}}_{0+}$ where $\mathfrak{q}_{0\pm}$ and $\tilde{\mathfrak{q}}_{0\pm}$ are supported on $\supp \beta_\pm \cap I_0$; they satisfy $|\mathfrak{q}_0|, |\tilde{\mathfrak{q}}_0| < c|\eta_0|$.

We formulate the above as a lemma. The proof of this lemma is analogous to that of \cite[Lemma~5.2]{ht:gluing-2} using Lemma~\ref{lem:form of J for perturbed map}.
\begin{lem}
    There exist operators $\Theta_-$, $\Theta_0$, and $\Theta_+$, of the form \eqref{eqn:Theta minus}, \eqref{eqn:Theta zero}, and \eqref{eqn:Theta plus} respectively, such that the pre-glued map $\tilde{u}_{\#}$ as in \eqref{eqn:perturbed pregluing} is $J$-holomorphic if and only if 
    \begin{align}\label{eqn:theta eq}
        \beta_- \Theta_-(\psi_-, \psi_0) + \beta_0 \Theta_0(\psi_-, \psi_0, \psi_+) + \beta_+ \Theta_+(\psi_0, \psi_+) = 0.
    \end{align}
\end{lem}

%---------------------------
\subsubsection{Solve the equations $\Theta_\pm$ to get $\psi_\pm = \psi_\pm(\psi_0)$}
Fixing a $ \psi_0$, we first solve \eqref{eqn:Theta minus equal to zero} and \eqref{eqn:Theta plus equal to zero} for $\psi_-$ and $\psi_+$, respectively, as functions of the given $\psi_0$. Later, we will plug in the results into \eqref{eqn:Theta zero equal to zero} in order to view \eqref{eqn:Theta zero equal to zero} as an equation of $\psi_0$ alone.
    \begin{prop}\label{prop:psi pm as solutions to Theta pm}
       There exist $\epsilon > 0$ small enough and $r > 0$ large enough such that for $R_\pm > r$ the following hold.
       \begin{enumerate}
           \item Given $\psi_0 \in \cB_0^\epsilon$, there exist unique $\psi_\pm(\psi_0) \in \cB_\pm^\epsilon$ such that
           \begin{align*}
               \Theta_\pm(\psi_\pm(\psi_0), \psi_0) = 0.
           \end{align*}
           \item The sections $\psi_\pm$ depend smoothly on $\br$.
           \item These sections satisfy
            \begin{equation*}
                \|\psi_\pm\|_* \leq a_\pm R_\pm^{-1}\left(\|\psi_0\|_{*\supp \beta'_0 \cap \supp \beta_\pm} + \|u_0\|_{*\supp \beta'_0 \cap \supp \beta_\pm} \right)
            \end{equation*}
            for a positive constant $a_\pm$ depending on $u_\bullet$ and $\psi_0$.
            \item Treating $\psi_\pm$ as functions of $\psi_0$ on $\cB_0^\epsilon$, we consider the derivative $\nabla_{\psi_0}\psi_\pm: \cH_0 \to \cH_\pm$ of $\psi_\pm$ with respect to $\psi_0$. Then $\nabla_{\psi_0}\psi_\pm$ are bounded linear functionals satisfying
            \begin{equation*}
                \|\left(\nabla_{\psi_0}\psi_\pm \right)\eta\|_* \leq b_\pm R_\pm^{-1}\|\eta\|_* \text{ for all } \eta \in \cH_0
            \end{equation*}
            for a positive constant $b_\pm$ depending on $u_\bullet$ and $\psi_0$.
       \end{enumerate}
    \end{prop}
    The proof of this proposition is analogous to that of \cite[Proposition~5.6]{ht:gluing-2}. The main idea is that, since $D_\pm$ are surjective, we are in the standard gluing setup. As $D_\pm$ are surjective, we can pick right inverses and define smooth maps
    \begin{align*}
       \mathcal{I}_\pm(\psi_\pm) = - D_\pm^{-1} \left(F_\pm(\psi_-) + \frac{1}{2}\frac{\partial \beta_0}{\partial s}(\eta_0^\diamond + \psi_0) + \mathcal{F}_\pm(\psi_\pm, \psi_0)\right)  
    \end{align*}
    from  $B_0^\epsilon \subset \mathcal{H}_\pm$ to $\mathcal{H}_\pm$, 
    where $\mathcal{F}_\pm$ denotes all the remaining terms in \eqref{eqn:Theta minus} or \eqref{eqn:Theta plus}. For sufficiently large $r$ and sufficiently small $\epsilon > 0$, the map $\mathcal{I}_\pm$ sends the $\epsilon$-ball in $\mathcal{H}_\pm$ to itself as a contraction map. So, the contraction mapping theorem gives us part (1). The remaining parts follow from norm estimates analogous to those in \cite[Proposition~5.6]{ht:gluing-2}, using the properties of the components of $\mathcal{F}_\pm$. 
\subsubsection{Define the Obstruction Bundle}\label{ssec:defn ob}

We now shift our attention to Equation \eqref{eqn:Theta zero equal to zero}. We use Proposition~\ref{prop:psi pm as solutions to Theta pm} to view $\psi_\pm$ as functions of $\psi_0$ and, in turn, $\Theta_0$ as a function of only $\psi_0$. We continue to follow \cite[\S5]{ht:gluing-2}.

We cannot treat \eqref{eqn:Theta zero equal to zero} the same way as \eqref{eqn:Theta minus equal to zero} or \eqref{eqn:Theta plus equal to zero} since the operator $D_0$ is not surjective. To deal with this issue, we choose an $L^2$-orthogonal projection
\[\Pi: \mathcal{H}_0(S_0) \to \coker D_0.\]
We then split \eqref{eqn:Theta zero equal to zero} into two parts, that is, solving \eqref{eqn:Theta zero equal to zero} is equivalent to solving the following two equations simultaneously:
    \begin{align}
        \Pi \mathcal{F}_0 & = 0, \label{eqn:split theta 0 cokernel part}\\
       (1-\Pi)\Theta_0 =  D_0 \psi_0 + (1-\Pi)\mathcal{F}_0(\psi_0) &=0.\label{eqn:split theta 0 image part}
    \end{align}
    Here, as above, $\mathcal{F}_0(\psi_0)$ denotes all the terms in \eqref{eqn:Theta zero} except $D_0(\psi_0)$.
    
    Notice that $(1-\Pi)$ is a projection onto the image of $D_0$ and $D_0$ is surjective onto its image. Therefore, the second equation \eqref{eqn:split theta 0 image part} can be solved as we solved $\Theta_\pm$, giving us the following lemma.
    
    \begin{prop}\label{prop:psi0 as a solution to (1-pi)Theta0}
        There exists $\epsilon > 0$ small enough and $r> 0 $ large enough such that for $R_\pm > r$ the following hold.
        \begin{enumerate}
            \item There exists a unique $(\psi_-, \psi_0, \psi_+) \in \mathcal{B}^\epsilon_- \times \mathcal{B}^\epsilon_0 \times \mathcal{B}^\epsilon_+$ such that
            \begin{align*}
        \Theta_\pm(\psi_\pm, \psi_0) = 0, \quad (1-\Pi)\Theta_0(\psi_-, \psi_0, \psi_+) = 0.
            \end{align*}
            \item $\psi_0$ and $\psi_\pm$ are smooth sections of the respective bundles.
            \item The section $\psi_0$ depends smoothly on $\br$.
            \item This $\psi_0$ satisfies
            \begin{align*}
                \|\psi_0\|_* & \leq c_1 R_-^{-1}\left(\|u_-^{R_-}\|_{\supp \beta'_-\cap\supp \beta_0} + \|\psi_-^{R_-}\|_{*\supp \beta'_- \cap \supp \beta_0}\right) \\
                & \quad + c_1 R_+^{-1}\left(\|u_+^{R_+}\|_{\supp \beta'_+\cap\supp \beta_0} + \|\psi_+^{R_+}\|_{*\supp \beta'_+ \cap \supp \beta_0}\right)
            \end{align*}
        \end{enumerate}
    \end{prop}
    This proposition is analogous to \cite[Proposition~5.6]{ht:gluing-2}. As above, the proof of part (1) comes from applying the contraction mapping theorem to the operator
    \begin{align*}
        \mathcal{I}_0(\psi_0) = -D_0^{-1} (1-\Pi)\mathcal{F}_0(\psi_0).
    \end{align*}
    The norm estimates are similar to those in the case of Proposition~\ref{prop:psi pm as solutions to Theta pm}. The additional smoothness in (2) comes from elliptic bootstrapping applied alternatingly to $\psi_0$ and $\psi_\pm$.
%------------------------------

We are left to solve Equation \eqref{eqn:split theta 0 cokernel part}. We can input the section $\psi_0$ obtained in Proposition~\ref{prop:psi0 as a solution to (1-pi)Theta0} and view $\Pi \mathcal{F}_0(\psi_0) \in \coker D_0$ as a function that assigns to the gluing parameters $\br$ an element of the cokernel of $D_0$. If this element vanishes, then the perturbed pregluing $\tilde{u}_\#$ corresponding to $(\br, \bpsi)$ is a genuine gluing. That is, $\tilde{u}_\#$ satisfies the $\delbar_J$ equation. So, we view the quantity $\Pi \mathcal{F}_0(\psi_0)$ as an ``obstruction'' to gluing.  We now formalize this idea. Let $r$ be as in Proposition~\ref{prop:psi0 as a solution to (1-pi)Theta0}. 

\begin{defn}\label{defn: obstruction bundle and section}
    The \dfn{obstruction bundle} $\ob$ over the base $[r,\infty)^2$ is the trivial bundle with fiber $\hom(\coker D_0, \rr)$.
        
    Define a section $\os: [r,\infty)^2 \to \ob$ as follows: If $\sigma \in \coker(D_0)$, then
    \begin{align}
        \os(\br)(\sigma) = \langle \sigma, \Pi\mathcal{F}_0(\psi_0)\rangle,
    \end{align}
    where $\psi_0$ is given by Proposition~\ref{prop:psi0 as a solution to (1-pi)Theta0} for the gluing parameters $\br$.
\end{defn}

Note that, for $\mathcal{F}_0(\psi_0)$ as in Equation \eqref{eqn:split theta 0 cokernel part}, by identifying $\os(\br)$ with $ \Pi\mathcal{F}_0(\psi_0)$ using the $L^2$-inner product, we see that 
the pre-glued map $\tilde{u}_\#(\br, \bpsi)$ is $J$-holomorphic if and only if $\os(\br) = 0$.   

%------------------------------
\subsection{Definition of the Codimension-$1$ $\delta$-Structure}
\label{ssec:delta-structure}

We now have all of the technical ingredients necessary to define a codimension-$1$ $\delta$-structure for the compactified moduli space $\bms(p_a, p_d)$ near a broken disk $[u_-,u_0,u_+]$ of index profile $(1,0,1)$.  As stated in Lemma~\ref{lem:existence of codim1delta str}, we need to produce:
\begin{itemize}
\item a space $E$, which will consist of pre-gluings, together with a map to the pregluing parameters in $[r,\infty]^2$,
\item a function $\delta: E \to \rr$ whose zero set picks out genuine gluings, and
\item an open neighborhood $\gnbhd_\epsilon$ of the broken disk in the compactified moduli space, together with an embedding into $E$ that coincides with the zero set of $\delta$.
\end{itemize}
The first two of these structures will be defined in Section~\ref{sssec:ew}, while the last will be defined in Section~\ref{sssec:ms-nbhd}. We will also prove that these objects satisfy the properties of Definition~\ref{defn:codim1delta str}.

%------------------------------
\subsubsection{The Space $E$ and the Function $\delta$}
\label{sssec:ew}

The first object needed to define the codimension-$1$ $\delta$-structure for $M = \{[u_-, u_0, u_+]\} \subset \bms(p_a, p_d)$ is the space $E$, which will consist of pre-gluings. Here, and below, we follow \cite[\S6]{ht:gluing-2}.

Proposition~\ref{prop:psi0 as a solution to (1-pi)Theta0} yields a unique $\bpsi$ for each choice of $\br \in [r,\infty)^2$, and we let  $\tilde{u}_\#(\br)$ denote the pre-gluing $\tilde{u}_\#(\br, \bpsi)$ for that unique $\bpsi$.  

To define the space $E$, we need to extend the pre-gluing procedure to infinite gluing parameters.  Consider a point $\br = (\infty, R_+)$ for $R_+ \in [r,\infty)$.  Let $\bpsi = (0, \psi_0, \psi_+)$ be the perturbation that solves Equation~\eqref{eqn:split theta 0 cokernel part} as obtained from Proposition~\ref{prop:psi0 as a solution to (1-pi)Theta0}. Such a triple of perturbations makes sense because, when we solve for $\psi_+$ as a function of $\psi_0$ in Proposition~\ref{prop:psi pm as solutions to Theta pm}, the $R_-$ value is irrelevant.  From these parameters, we obtain a pre-glued broken strip $\tilde{u}_\#(\infty, R_+, 0, \psi_0, \psi_+)$, which consists of the strips $u_-$ and $\tilde{u}_\#(R_+)$, which follows Equation~\eqref{eqn:perturbed pregluing} with the formula on intervals $I, II$, and $III$ all equaling $\exp_{u_0}\psi_0(s,t)$ as on $IV$. With these conventions, the vector $(0, \psi_0, \psi_+)$ is uniquely defined by $R_+$ and so we are justified to denote the pre-glued strip by $(u_-, \tilde{u}_\#(R_+))$. We can define $(\tilde{u}_\#(R_-), u_+)$ corresponding to the parameters $(R-_, \infty, \psi_-, \psi_0, 0)$ analogously.

\begin{defn} \label{defn:ew}
Define the space $E$ to be the set 
\begin{align*}
     E  = &\big\{[\tilde{u}_\#(\br)] \,:\, \br \in [r,\infty)^2\big\} \cup \big\{[u_-, u_0, u_+]\big\} \\ &\cup \{[u_-, \tilde{u}_\#(R_+)]\,:\, R_+ \in [r,\infty) \big\} \cup \big\{[\tilde{u}_\#(R_-), u_+]\,:\, R_- \in [r,\infty) \big\}.
\end{align*}
and endow it with the topology coming from $C^\infty_{\mathrm{loc}}$-convergence.
\end{defn}

On the space $E$, we define the forgetful map $\forget: E \to [r, \infty]^2$ by
\[ \forget: \quad \begin{aligned} \relax [\tilde{u}_\#(\br)] &\mapsto \br \\ 
[u_-, \tilde{u}_\#(R_+)] &\mapsto (\infty, R_+)\\
[\tilde{u}_\#(R_-), u_+] &\mapsto (R_-, \infty)\\
[u_-, u_0, u_+] &\mapsto (\infty, \infty) \end{aligned}\quad. \]

\begin{lem} \label{lem:forgetful-properties}
    The forgetful map $f$ is invertible and continuous.
\end{lem}

The proof of the lemma begins with the norm estimates in Propositions~\ref{prop:psi pm as solutions to Theta pm} and \ref{prop:psi0 as a solution to (1-pi)Theta0}, which imply that $\bpsi$ varies smoothly with $\br$. Additionally, the pre-gluing construction depends smoothly on $\bpsi$ and $\br$ as the translations, exponentials, and products do. The uniqueness in Proposition~\ref{prop:psi0 as a solution to (1-pi)Theta0} and the definition of $\tilde{u}_\#(\br)$ imply that $f$ is invertible. 

We now have enough material to define the map $\scn$.

\begin{defn} \label{defn:delta}
The function $\scn: E \to \rr$ is defined as 
\begin{itemize}
    \item the composition \begin{align}\label{eqn:defn of scn}
    \scn =\operatorname{ev}_{\sigma_0} \circ \os \circ \forget \quad\text{ on }\quad E|_{[r, \infty)^2};
\end{align}
\item the limits 
\begin{align*}
    \lim_{R_\pm \to \infty} \scn(\br) \quad\text{ on }\quad  \{\infty\}\times [r, \infty) \cup [r, \infty) \times \{\infty\}; 
\end{align*} and
\item $\scn([u_-, u_0, u_+]) = 0$.
\end{itemize}
 The map $\operatorname{ev}_{\sigma_0}$ is the evaluation at $\sigma_0 \in \coker D_0$ that we  fixed in Subsection~\ref{ssec:asymptotics}.
\end{defn}

More explicitly, we have the formula $\scn(\tilde{u}_\# (\br)) =  \langle \sigma_0, \Pi \mathcal{F}_0(\psi_0)\rangle$ for the section $\psi_0$ corresponding to $\br \in [r,\infty)^2$ in Proposition~\ref{prop:psi0 as a solution to (1-pi)Theta0}.   

%------------------------------
\subsubsection{A Neighborhood of the Broken Disk}
\label{sssec:ms-nbhd}

In this step, we identify a neighborhood $\gnbhd_\epsilon$ of $[u_-, u_0, u_+]$ in $\bms(p_a, p_d)$. Roughly speaking, the set $\gnbhd_\epsilon$ is the set of index $2$ $J$-holomorphic strips in $\ms(p_a, p_d)$ that are close to breaking into $(u_-, u_0, u_+)$. 

\begin{defn} \label{defn:smooth-nbhd}
    For $\epsilon > 0$, define $\widetilde{\mathcal{G}}^\star_\epsilon$ to be the set of immersed strips in $W$ that can be decomposed into $F_- \cup F_0 \cup F_+$, where each $F_\bullet$ is the image under the exponential map $\exp_{u_\bullet}$ of a translation of a section $\psi_\bullet$ of $u_\bullet^*N_\bullet$ with pointwise norm bounded by $\epsilon$.  The sections $\psi_\pm$ are translated by $\tau_\pm = \mp \left(2s_0 + \left(1 + \frac{1}{A}\right)R_\pm\right)$ for some real numbers $R_\pm$, and we only consider the parts of the sections with $s \leq -\frac{1}{\epsilon}$ for $\psi_-$, $s \geq \frac{1}{\epsilon}$ for $\psi_+$, and $-\frac{1}{\epsilon} \leq s \leq \frac{1}{\epsilon}$ for $\psi_0$.
    
    Let $\dgnbhd$ denote the set of index $2$ $J$-holomorphic strips in 
    $\bms(p_a, p_d) \cap \widetilde{\mathcal{G}}^\star_\epsilon.
   $
    Note that even though we have defined $\dgnbhd$ to lie in $\bms(p_a, p_d)$, all its elements consist of genuine strips and so lie in $\ms(p_a, p_d)$.
\end{defn}

By definition, $\dgnbhd$ is a deleted neighborhood of $[u_-, u_0, u_+]$ in $\bms(p_a, p_d)$. Upon adding in the point $[u_-, u_0, u_+]$, we get the neighborhood $\gnbhd := \dgnbhd \sqcup \{[u_-, u_0, u_+]\}$ of $[u_-, u_0, u_+]$ in $\bms(p_a, p_d)$, which we will show to be the required neighborhood in the codimension-$1$ $\delta$-structure. Similarly, $\widetilde{\gnbhd}_\epsilon := \widetilde{\dgnbhd} \sqcup \{[u_-, u_0, u_+]\}$ is a neighborhood of $[u_-, u_0, u_+]$ in $E$. What is left to show is that there is an embedding of $\gnbhd_\epsilon$ into $E$ and that the image of $\gnbhd_\epsilon$ under that embedding matches the zero set $\scn^{-1}(0)$. Both these statements are covered in the following proposition.

\begin{prop}
    Define a map $\iota: \widetilde{\gnbhd}_\epsilon \to E$ by sending a (broken) strip $u$ to itself.
     If $r$ is sufficiently large with respect to $\epsilon$, then
    \begin{enumerate}[label=(\alph*)]
        \item All pre-gluings are close to breaking, that is,
        $$f^{-1}\left([r, \infty)^2\right) \subset \iota(\widetilde{\mathcal{G}}^\star_\epsilon);$$
        \item 
        The restricted embedding 
    \begin{equation*}\label{eqn:defn gluing homeo}
            \iota|_{\gnbhd_\epsilon}: \gnbhd_\epsilon \to \scn^{-1}(0)
        \end{equation*}
        is a homeomorphism.
    \end{enumerate}
\end{prop}

The proof of this proposition is analogous to that of \cite[Theorem~7.3]{ht:gluing-2}. Part (a) follows from the smooth dependencies of $\bpsi$ on $\br$ from Propositions~\ref{prop:psi pm as solutions to Theta pm}(2) and \ref{prop:psi0 as a solution to (1-pi)Theta0}(3). For part (b), the argument that the restricted gluing map $\iota$ is a bijection is similar to the argument showing that the analogous ``gluing'' map $G$ in \cite[Section~7]{ht:gluing-2} is a bijection. The continuity of the map $\iota$ and its inverse again follow from the smooth dependency and norm estimates in Propositions~\ref{prop:psi pm as solutions to Theta pm} and \ref{prop:psi0 as a solution to (1-pi)Theta0}.

%------------------------------
\subsubsection{Properties of $\delta$}
\label{sssec:delta}

It remains to  prove Property~(3) of Definition~\ref{defn:codim1delta str} for the map $\scn$ defined in \eqref{eqn:defn of scn}. To accomplish this we define a map $\scn_0:[r,\infty)^2 \to \rr$ that we refer to as the ``linearized $\scn$-map.'' Note that this is not a true linearization; rather, it is the sum of the leading order terms of the map $\scn$ and hence behaves like a linear approximation. Our strategy is to show that Properties~(3a,b) hold for $\scn_0$ and that the linearized $\scn$-map $\scn_0$ is $C^0$-close to $\scn$, and thus conclude that Properties~(3a,b) also hold for $\scn$.  

Recall from Proposition~\ref{prop:rs-asymptotics} that near an intersection point $p_\diamond$, for $s\in S_\pm$, $u_\bullet(s,t) = \exp_{p_\diamond}\eta_\bullet^\diamond$ where
\begin{equation*}
    \eta_\bullet^\diamond(s,t) = -\frac{1}{\lambda_\bullet^\diamond}e^{-\lambda_\bullet^\diamond}v_\bullet^\diamond (t) + w_\bullet^\diamond(s,t),
\end{equation*}
where $w_\bullet^\diamond$ has higher order decay compared to the first term. Similarly, near $p_\diamond$, $\sigma_0 = \exp_{p_\diamond}\eta_\sigma^\diamond$ where
\begin{equation*}
    \eta_\sigma^\diamond(s,t) = -\frac{1}{\lambda_\sigma^\diamond}e^{-\lambda_\sigma^\diamond}v_\sigma^\diamond (t) + w_\sigma^\diamond(s,t).
\end{equation*}
Recall also that $\lambda_-^b > 0$ and $\lambda_+^c <0$ (Proposition~\ref{prop:rs-asymptotics}).  Finally, recall that the eigenvalues are related as follows (Lemma~\ref{lem:eigenvalues match}):
\begin{equation*}
    \lambda_-^b = -\lambda_\sigma^b, \quad \lambda_+^c = -\lambda_\sigma^c.
\end{equation*}

\begin{defn}\label{defn:linearized obs sec}
    The \dfn{linearized $\delta$-map} $\scn_0 : [r,\infty)^2 \to \rr$  is given by
    \begin{align}\label{eqn:defn of os_0}
        \scn_0 (R_-, R_+) & = C_-\big\langle v_\sigma^b, v_-^b \big\rangle e^{-\lambda_-^b\tau_-}R_- + C_+ \big\langle v_\sigma^c, v_+^c \big\rangle e^{\lambda_+^c\tau_+} R_+ \quad\text{on}\quad [r,\infty)^2    \end{align}
    for $\tau_\pm$ as in Definition~\ref{defn:smooth-nbhd} and 
    \begin{equation*}
    C_\pm = \mp\frac{1}{(\lambda_\pm^b)^2}(1+\gamma)h,
    \end{equation*}
    where 
    $\langle \cdot,\cdot\rangle$ denotes the pairing of vector fields using the metric coming from $\omega$ and $J$ on $W$. 

    We extend to $[r,\infty]^2$ by taking the relevant limits as $R_\pm \to \infty $.
\end{defn}

\begin{rem}
    We note two facts about this definition:
    \begin{enumerate}
        \item The factor $\mp 1$ in the definition of $C_\pm$ arises from the fact that $\beta_-$ (resp.\ $\beta_+$) is a non-decreasing (resp.\ non-increasing) function that takes on values $0$ and $1$ outside of a compact set.  Hence, the Fundamental Theorem of Calculus tells us that  $\pm 1 = \int \frac{\partial\beta_\pm}{\partial s}ds$; this is the true source of the numerator in the definition of $C_\pm$.
    \item Both of the summands of $\scn_0$ decay exponentially.
    \end{enumerate}
\end{rem}

We now begin to investigate the properties of the linearized $\delta$ map.

\begin{lem}
 The linearized $\delta$ map satisfies Properties~(3a) and (3b):  
 \begin{enumerate}
        \item $\scn_0>0$ on the preimage $\forget^{-1}(\{\infty\} \times [r,\infty))$, and
        \item $\scn_0 < 0$ on the preimage $f^{-1}([r,\infty) \times \{\infty\})$.
        \end{enumerate}
\end{lem}

\begin{proof}
First, note that the preimage $\forget^{-1}(\{\infty\} \times [r,\infty))$ is given by the limit $\lim_{R_- \to \infty} \scn_0 (R_-, R_+)$ for all $R_+ \in [r, \infty)$. The preimage $f^{-1}([r,\infty) \times \{\infty\})$ is analogous. The proof consists of an analysis of the signs of these limits.

Observe that, 
for a fixed $0<R_+ < \infty$, the limit
\begin{equation*}
    \lim_{R_- \to \infty} \scn_0 (R_-, R_+) = C_+\langle v_\sigma^c, v_+^c \rangle e^{\lambda_+^c\tau_+}R_+
\end{equation*}
has the opposite sign as $\langle v_\sigma^c, v_+^c \rangle$. Similarly, for a fixed $0<R_- < \infty$, the limit
\begin{equation*}
    \lim_{R_+ \to \infty} \scn_0 (R_-, R_+) = C_-\langle v_\sigma^b, v_-^b \rangle e^{-\lambda_-^b\tau_-}R_- 
\end{equation*}
has the same sign as $\langle v_\sigma^b, v_-^b \rangle$. We now show that these limits have the desired signs.

As the tangle $(L_0, L_1)$ lies completely in $\{y \geq y_-\}$, the asymptotic vectors of $u_-$ at $b$ and $u_+$ at $c$ must satisfy
\begin{align}\label{eqn:sign of vpm}
    \langle v_-^b (t), \partial_y \rangle < 0, \quad \langle v_+^c (t), \partial_y \rangle > 0, \quad \text{for all} \quad t \in [0,1].
\end{align}

Recall from Lemma~\ref{lem:eigenvalues match} that $\pi_\cc v_-^b$ and $v_\sigma^b$ are both eigenfunctions of the  operator $\ii \partial_t$ with the same eigenvalue. We next claim that $v_-^b$ and $v_\sigma^b$ must be real multiples of one another.  Using the the explicit form of eigenfunctions given in \cite[Theorem~C]{robbin-salamon:hol}, as in Remark~\ref{rem:eigenfns_of_same_operator}, we see that the claim holds so long as both vector fields complete the shortest counterclockwise rotation from $T_{p_b}L_0$ to $T_{p_b}L_1$; this follows from the fact that the Maslov indices of $u_\pm$ and of $\sigma_0$ are all $1$ (see Proposition~\ref{prop:horiz-index}). The other possible eigenfunctions all complete more rotations, and therefore would have higher Maslov indices.

Similarly, $v_+^c$ and $v_\sigma^c$ must also be real multiples of each other and complete the shortest counterclockwise rotation from $T_{p_c}L_0$ to $T_{p_c}L_1$.

Next, we compare $v_\sigma^b$ to $v_\sigma^c$. As we are free to choose $\sigma_0$  in the definition of $\delta_0$, let us assume $\langle v_\sigma^c(t), \partial_y\rangle < 0$ for $t \in [0,1]$. If we were to find $\langle v_\sigma^b(t), \partial_y\rangle < 0$ for $t\in [0,1]$, then $\sigma_0|_{\partial \dd}$ could not rotate by $\pi$, which would violate the fact that the Maslov index of $\sigma_0$ is $1$. Therefore, $\langle v_\sigma^b(t), \partial_y\rangle > 0$ for $t \in [0,1]$. Together, we get
\begin{align}
    \langle v_\sigma^c(t) ,v_+^c(t) \rangle < 0, \quad \langle v_\sigma^b(t) ,v_-^b (t)\rangle < 0 \text{ for all } t \in [0,1] 
\end{align}
When combined with the signs for $C_\pm$ discussed above, we obtain the desired results for the limits of $\scn_0$.
\end{proof}

The linearized $\delta$ map appears as part of the original section $\scn$ as follows. We can rewrite the definition of $\scn$ to be
\begin{align*}
    \scn(\br) = c_1\langle \eta_\sigma^{\mathrm{lead}}, \eta_\pm^{\mathrm{lead}}\rangle + \mathcal{R}(\psi_0)
\end{align*}
where
\begin{align*}
\eta_\sigma^{\mathrm{lead}} &= \frac{\partial \beta_-}{\partial s}\frac{1}{\lambda_-^b}e^{\lambda_-^bs}v_\sigma^b(t) + \frac{\partial \beta_+}{\partial s}\frac{1}{\lambda_+^c}e^{\lambda_+^cs}v_\sigma^c(t),\\
%%%%%%%%%%%%%%%%%
    \eta_\pm^{\mathrm{lead}} &= \frac{1}{2}\left(-\frac{\partial \beta_-}{\partial s}\frac{1}{\lambda_-^b}e^{-\lambda_-^b(s+\tau_-)}v_-^b(t) - \frac{\partial\beta_+}{\partial s}\frac{1}{\lambda_+^c}e^{-\lambda_+^c(s-\tau_+)}v_+^c(t) \right),
\end{align*}
and $\mathcal{R}(\psi_0)$ contains all the terms in $\scn$ that correspond to the higher order terms of either $\sigma_0$ or of $\os$.

Let $\lambda$ denote the smallest value of $\lambda_\bullet^\diamond$ and $\Lambda$ the largest. Let \[\nu := \min \{\lambda_-^b(s_0 + \tau_-), |\lambda_+^c|(s_0-\tau_+)\}.\]

\begin{lem}\label{lem:nonlinear estimate}
    The error term $\mathcal{R}(\psi_0)$ satisfies
    \begin{align*}
        \|\mathcal{R}(\psi_0)\|\leq c_1e^{-\nu-\lambda r/2}.
    \end{align*}
\end{lem}
The proof of this bound is analogous to that of \cite[Lemma~8.7]{ht:gluing-2}. The main idea is that Proposition~\ref{prop:rs-asymptotics} applied to $u_\pm$ and $\sigma_0$ give higher order decay than $e^{-\nu}$ to all terms in the asymptotic expansions of $u_\pm$ and $\sigma_0$ that are not captured by the respective $\eta^{\mathrm{lead}}$'s. This implies that $\mathcal{R}(\psi_0)$ is the inner product of terms where at least one of the vectors decays faster than $e^{-\nu}$, giving $\|\mathcal{R}(\psi_0)\|$ the desired decay. We use the fact that $h<\lambda/4\Lambda$ here.

Lemma~\ref{lem:nonlinear estimate} implies that $\scn$ and $\scn_0$ are $C^0$-close, and therefore $\scn$ satisfies Properties~(3a,b) of the Definition~\ref{defn:codim1delta str}. 

We state Property~3(c) as the following lemma. The proof has two parts. The proof of smoothness is analogous to \cite[Lemma~6.3]{ht:gluing-2}.
Our assumptions on $J$ imply that $\delta|_{\{R_- + R_+ =R\}}$ is transverse to the $0$-section for each $R$ large enough, and therefore $\scn$ is transverse to the $0$-section. This transversality is analogous to that of the obstruction section in \cite[Section~10]{ht:gluing-2}.
\begin{lem}
    The restricted map
    \begin{align*}
        \scn|_{\forget^{-1} ([r, \infty)^2)} : \forget^{-1} ([r, \infty)^2) \to \rr
    \end{align*}
    is smooth and transverse to $\{0\}$.
\end{lem}

With this lemma, we have completed the verification that codimension-$1$ $\delta$-structure defined at the beginning of this subsection does, indeed, satisfy the requirements of Definition~\ref{defn:codim1delta str}.  We have met the requirements of Lemma~\ref{lem:existence of codim1delta str}, thus completing the proof of the gluing theorem, Theorem~\ref{thm:gluing}.

% **********************
\bibliographystyle{amsplain}
\bibliography{main}

\def\cprime{$'$} \def\polhk#1{\setbox0=\hbox{#1}{\ooalign{\hidewidth
  \lower1.5ex\hbox{`}\hidewidth\crcr\unhbox0}}}
\providecommand{\bysame}{\leavevmode\hbox to3em{\hrulefill}\thinspace}
\providecommand{\MR}{\relax\ifhmode\unskip\space\fi MR }
% \MRhref is called by the amsart/book/proc definition of \MR.
\providecommand{\MRhref}[2]{%
  \href{http://www.ams.org/mathscinet-getitem?mr=#1}{#2}
}
\providecommand{\href}[2]{#2}
\begin{thebibliography}{10}

\bibitem{af:complex}
Mark~J. Ablowitz and Athanassios~S. Fokas, \emph{Complex variables:
  introduction and applications}, second ed., Cambridge Texts in Applied
  Mathematics, Cambridge University Press, Cambridge, 2003. \MR{1989049}

\bibitem{aj:immersed}
Manabu Akaho and Dominic Joyce, \emph{Immersed {L}agrangian {F}loer theory}, J.
  Differential Geom. \textbf{86} (2010), no.~3, 381--500. \MR{2785840}

\bibitem{arnold:cobordism-1}
Vladimir~I. Arnol'd, \emph{Lagrange and {L}egendre cobordisms. {I}},
  Funktsional. Anal. i Prilozhen. \textbf{14} (1980), no.~3, 1--13, 96.

\bibitem{arnold:cobordism-2}
\bysame, \emph{Lagrange and {L}egendre cobordisms. {II}}, Funktsional. Anal. i
  Prilozhen. \textbf{14} (1980), no.~4, 8--17, 95.

\bibitem{auroux:fukaya-intro}
Denis Auroux, \emph{A beginner's introduction to {F}ukaya categories}, Contact
  and symplectic topology, Bolyai Soc. Math. Stud., vol.~26, J\'anos Bolyai
  Math. Soc., Budapest, 2014, pp.~85--136. \MR{3220941}

\bibitem{barannikov}
Serguei~A. Barannikov, \emph{The framed {M}orse complex and its invariants},
  Singularities and bifurcations, Adv. Soviet Math., vol.~21, Amer. Math. Soc.,
  Providence, RI, 1994, pp.~93--115.

\bibitem{bc:cobordism-1}
Paul Biran and Octav Cornea, \emph{Lagrangian cobordism. {I}}, J. Amer. Math.
  Soc. \textbf{26} (2013), no.~2, 295--340. \MR{3011416}

\bibitem{bcs:shadows}
Paul Biran, Octav Cornea, and Egor Shelukhin, \emph{Lagrangian shadows and
  triangulated categories}, Ast\'erisque (2021), no.~426, 128. \MR{4340068}

\bibitem{bloom:morse-boundary}
Jonathan~M. Bloom, \emph{The combinatorics of {M}orse theory with boundary},
  Proceedings of the {G}\"okova {G}eometry-{T}opology {C}onference 2012, Int.
  Press, Somerville, MA, 2013, pp.~43--88. \MR{3203357}

\bibitem{bghnw:virtual}
Hans~U. Boden, Robin Gaudreau, Eric Harper, Andrew~J. Nicas, and Lindsay White,
  \emph{Virtual knot groups and almost classical knots}, Fund. Math.
  \textbf{238} (2017), no.~2, 101--142. \MR{3640614}

\bibitem{chantraine}
Baptiste Chantraine, \emph{On {L}agrangian concordance of {L}egendrian knots},
  Algebr. Geom. Topol. \textbf{10} (2010), 63--85.

\bibitem{ct:linking}
David Cimasoni and Vladimir Turaev, \emph{A generalization of several classical
  invariants of links}, Osaka J. Math. \textbf{44} (2007), no.~3, 531--561.
  \MR{2360939}

\bibitem{cs:cobordism-metric}
Octav Cornea and Egor Shelukhin, \emph{Lagrangian cobordism and metric
  invariants}, J. Differential Geom. \textbf{112} (2019), no.~1, 1--45.
  \MR{3948226}

\bibitem{ipsita:thesis}
Ipsita Datta, \emph{Lagrangian cobordisms between enriched knot diagrams}, J.
  Symplectic Geom. \textbf{21} (2023), no.~1, 159--234. \MR{4629045}

\bibitem{dsrs:lunes}
Vin de~Silva, Joel~W. Robbin, and Dietmar~A. Salamon, \emph{Combinatorial
  {F}loer homology}, Mem. Amer. Math. Soc. \textbf{230} (2014), no.~1080,
  v+114. \MR{3205426}

\bibitem{drs:capacity}
Georgios Dimitroglou~Rizell and Michael~G. Sullivan, \emph{An energy-capacity
  inequality for {L}egendrian submanifolds}, J. Topol. Anal. \textbf{12}
  (2020), no.~3, 547--623. \MR{4139208}

\bibitem{drs:persistence1}
\bysame, \emph{The persistence of the {C}hekanov-{E}liashberg algebra}, Selecta
  Math. (N.S.) \textbf{26} (2020), no.~5, Paper No. 69, 32. \MR{4160947}

\bibitem{drs:persistence2}
\bysame, \emph{The persistence of a relative {R}abinowitz-{F}loer complex},
  Geom. Topol. \textbf{28} (2024), no.~5, 2145--2206. \MR{4793639}

\bibitem{arnold-paper}
Philip Eiseman, Jon Lima, Joshua~M.. Sabloff, and Lisa Traynor, \emph{A partial
  ordering on slices of planar {L}agrangians}, J. Fixed Point Theory Appl.
  \textbf{3} (2008), no.~2, 431--447.

\bibitem{ehk:leg-knot-lagr-cob}
Tobias Ekholm, Ko~Honda, and Tamas K\'alm\'an, \emph{Legendrian knots and exact
  {L}agrangian cobordisms}, J. Eur. Math. Soc. (JEMS) \textbf{18} (2016),
  no.~11, 2627--2689.

\bibitem{egh}
Yakov Eliashberg, Alexader Givental, and Helmut Hofer, \emph{Introduction to
  symplectic field theory}, 2000, GAFA 2000 (Tel Aviv, 1999), pp.~560--673.
  \MR{1826267}

\bibitem{floer:lagr}
Andreas Floer, \emph{Morse theory for {L}agrangian intersections}, J. Diff.
  Geom. \textbf{28} (1988), 513--547.

\bibitem{floer:morse-index}
\bysame, \emph{A relative {M}orse index for the symplectic action}, Comm. Pure
  Appl. Math. \textbf{41} (1988), no.~4, 393--407. \MR{933228}

\bibitem{fooo1}
Kenji Fukaya, Yong-Geun Oh, Hiroshi Ohta, and Kaoru Ono, \emph{Lagrangian
  intersection {F}loer theory: anomaly and obstruction. {P}art {I}}, AMS/IP
  Studies in Advanced Mathematics, vol. 46.1, American Mathematical Society,
  Providence, RI; International Press, Somerville, MA, 2009. \MR{2553465}

\bibitem{fooo:polydisk}
\bysame, \emph{Displacement of polydisks and {L}agrangian {F}loer theory}, J.
  Symplectic Geom. \textbf{11} (2013), no.~2, 231--268. \MR{3046491}

\bibitem{guadagni_2026}
Roberta Guadagni, \emph{Non-decomposable cobordisms via {L}agrangian moves},
  2026, Preprint available as arXiv:2609.35048.

\bibitem{hls:auto-transv}
Helmut Hofer, V\'eronique Lizan, and Jean-Claude Sikorav, \emph{On genericity
  for holomorphic curves in four-dimensional almost-complex manifolds}, J.
  Geom. Anal. \textbf{7} (1997), no.~1, 149--159. \MR{1630789}

\bibitem{hs:novikov}
Helmut Hofer and Dietmar~A. Salamon, \emph{Floer homology and {N}ovikov rings},
  The {F}loer memorial volume, Progr. Math., vol. 133, Birkh\"auser, Basel,
  1995, pp.~483--524. \MR{1362838}

\bibitem{ht:gluing-1}
Michael Hutchings and Clifford~Henry Taubes, \emph{Gluing pseudoholomorphic
  curves along branched covered cylinders. {I}}, J. Symplectic Geom. \textbf{5}
  (2007), no.~1, 43--137. \MR{2371184}

\bibitem{ht:gluing-2}
\bysame, \emph{Gluing pseudoholomorphic curves along branched covered
  cylinders. {II}}, J. Symplectic Geom. \textbf{7} (2009), no.~1, 29--133.
  \MR{2491716}

\bibitem{km:monopole-book}
Peter Kronheimer and Tomasz Mrowka, \emph{Monopoles and three-manifolds}, New
  Mathematical Monographs, vol.~10, Cambridge University Press, Cambridge,
  2007. \MR{2388043}

\bibitem{lin:lagr-cap}
Francesco Lin, \emph{Exact {L}agrangian caps of {L}egendrian knots}, J.
  Symplectic Geom. \textbf{14} (2016), no.~1, 269--295. \MR{3523257}

\bibitem{oh:floer-book-1}
Yong-Geun Oh, \emph{Symplectic topology and {F}loer homology. {V}ol. 1}, New
  Mathematical Monographs, vol.~28, Cambridge University Press, Cambridge,
  2015, Symplectic geometry and pseudoholomorphic curves. \MR{3443239}

\bibitem{oh:floer-book-2}
\bysame, \emph{Symplectic topology and {F}loer homology. {V}ol. 2}, New
  Mathematical Monographs, vol.~29, Cambridge University Press, Cambridge,
  2015, Floer homology and its applications. \MR{3524783}

\bibitem{prsz:persistence}
Leonid Polterovich, Daniel Rosen, Karina Samvelyan, and Jun Zhang,
  \emph{Topological persistence in geometry and analysis}, University Lecture
  Series, vol.~74, American Mathematical Society, Providence, RI, 2020.
  \MR{4249570}

\bibitem{robbin-salamon:maslov}
Joel~W. Robbin and Dietmar~A. Salamon, \emph{The {M}aslov index for paths},
  Topology \textbf{32} (1993), 827--844.

\bibitem{robbin-salamon:hol}
\bysame, \emph{Asymptotic behavior of holomorphic strips}, Ann. Inst. H.
  Poincar\'e Anal. Non Lin\'eaire \textbf{18} (2001), 573--612.

\bibitem{josh-lisa:cap}
Joshua~M. Sabloff and Lisa Traynor, \emph{Obstructions to the existence and
  squeezing of {L}agrangian cobordisms}, J. Topol. Anal. \textbf{2} (2010),
  no.~2, 203--232.

\bibitem{josh-lisa:cob-length}
\bysame, \emph{The minimal length of a {L}agrangian cobordism between
  {L}egendrians}, Selecta Math. (N.S.) \textbf{23} (2017), no.~2, 1419--1448.

\bibitem{josh-lisa:rel-gr-width}
\bysame, \emph{The relative {G}romov width of {L}agrangian cobordisms between
  {L}egendrians}, J. Symplectic Geom. \textbf{18} (2020), no.~1, 217--250.
  \MR{4088752}

\bibitem{seidel:fukaya}
Paul Seidel, \emph{Fukaya categories and {P}icard-{L}efschetz theory}, Zurich
  Lectures in Advanced Mathematics, European Mathematical Society (EMS),
  Z\"urich, 2008. \MR{2441780 (2009f:53143)}

\bibitem{usher:boundary-depth}
Michael Usher, \emph{{H}ofer's metrics and boundary depth}, Ann. Sci. \'Ec.
  Norm. Sup\'er. (4) \textbf{46} (2013), no.~1, 57--128. \MR{3087390}

\bibitem{uz:persistent-floer}
Michael Usher and Jun Zhang, \emph{Persistent homology and {F}loer-{N}ovikov
  theory}, Geom. Topol. \textbf{20} (2016), no.~6, 3333--3430. \MR{3590354}

\bibitem{vpy:persistent-les}
Hanife Varl\i, Mehmetcik Pamuk, and Ya\u~gmur Yilmaz, \emph{Homological
  properties of persistent homology}, J. Algebra Appl. \textbf{25} (2026),
  no.~6, Paper No. 2650037, 15. \MR{5021812}

\bibitem{wendl_2014_lecturesholomorphiccurvessymplectic}
Chris Wendl, \emph{Lectures on holomorphic curves in symplectic and contact
  geometry}, Available at
  https://www2.mathematik.hu-berlin.de/~wendl/publications.html, 2014.

\end{thebibliography}

\end{document}